\documentclass[11pt,a4paper,reqno]{amsart}

\ifdefined\pdftexversion
  \usepackage[utf8]{inputenc}
\fi
\usepackage[T1]{fontenc}
\usepackage{lmodern}

\usepackage{microtype}
\usepackage{etoolbox}
\usepackage{float}

\usepackage[
  a4paper,
  left=23mm,
  right=23mm,
  top=24mm,
  bottom=24mm,
  headheight=14pt,
  headsep=7mm,
  footskip=12mm
]{geometry}

\usepackage{amsthm,amsmath,amsfonts,amssymb}
\usepackage{mathtools,bm,mathrsfs}
\DeclareFontFamily{U}{rsfs}{}
\DeclareFontShape{U}{rsfs}{m}{n}{<-6.5>rsfs5 <6.5-8>rsfs7 <8->rsfs10}{}

\usepackage{xcolor}
\usepackage{enumitem}

\usepackage{
  booktabs,
  longtable,
  array,
  tabularx,
  pdflscape
}

\usepackage{graphicx}

\usepackage{tikz}
\usetikzlibrary{
  arrows.meta,
  positioning,
  shapes.geometric
}

\usepackage{fancyhdr}

\usepackage[
  unicode,
  colorlinks=true
]{hyperref}

\definecolor{RefBlue}{RGB}{0,70,160}
\definecolor{CiteRed}{RGB}{190,30,40}
\definecolor{CorrectionRed}{RGB}{185,28,28}
\definecolor{StatusGreen}{RGB}{30,125,65}

\hypersetup{
  linkcolor=RefBlue,
  citecolor=CiteRed,
  urlcolor=RefBlue,
  filecolor=RefBlue,
  pdfborder={0 0 0},
  bookmarksnumbered=true,
  pdfstartview=FitH
}

\allowdisplaybreaks[2]
\setlist{
  itemsep=0.3em,
  topsep=0.5em
}

\newcolumntype{P}[1]{%
  >{\raggedright\arraybackslash}p{#1}%
}

\newtheoremstyle{cnplain}
  {0.65\baselineskip}   
  {0.45\baselineskip}   
  {\normalfont}         
  {0pt}                 
  {\bfseries}           
  {.}                   
  {0.5em}               
  {}                    

\theoremstyle{cnplain}

\newtheorem{theorem}{Theorem}[section]
\newtheorem{lemma}[theorem]{Lemma}
\newtheorem{proposition}[theorem]{Proposition}
\newtheorem{corollary}[theorem]{Corollary}

\newtheorem{remark}[theorem]{Remark}

\numberwithin{equation}{section}

\makeatletter

\patchcmd{\@setauthors}
{\MakeUppercase{\authors}}
{\authors}
{}{}

\patchcmd{\@setaddresses}
{\scshape}
{\normalfont}
{}{}

\def\@settitle{%
  \begin{center}
    {%
      \normalfont
      \fontsize{15}{20}\selectfont
      \bfseries
      \@title\par
    }%
  \end{center}%
}

\renewcommand\section{%
  \@startsection{section}{1}{\z@}
    {1.45\linespacing\@plus.6\linespacing}
    {.85\linespacing}
    {%
      \normalfont
      \fontsize{15}{20}\selectfont
      \bfseries
      \centering
    }%
}

\renewcommand\subsection{%
  \@startsection{subsection}{2}{\z@}
    {1.05\linespacing\@plus.4\linespacing}
    {.45\linespacing}
    {%
      \normalfont
      \fontsize{13}{18}\selectfont
      \bfseries
    }%
}

\renewcommand{\l@subsection}{%
  \@tocline{2}{0pt}{2.5em}{4.5em}{}%
}

\makeatother

\fancypagestyle{plain}{%
  \fancyhf{}
  \fancyfoot[C]{\small\thepage}
  
}

\fancypagestyle{firstpage}{%
  \fancyhf{}
  \fancyfoot[C]{\small\thepage}
  
}

\newcommand{\R}{\mathbb R}

\newcommand{\Z}{\mathbb Z}

\newcommand{\ls}{\lesssim}
\newcommand{\abs}[1]{\left|#1\right|}

\newcommand{\la}[1]{\left\langle #1\right\rangle}

\newcommand{\p}{\partial}

\newcommand{\dd}{\,\mathrm d}

\newcommand{\cA}{\mathcal A}
\newcommand{\cB}{\mathcal B}
\newcommand{\cC}{\mathcal C}

\newcommand{\cH}{\mathcal H}

\newcommand{\cL}{\mathcal L}

\newcommand{\cN}{\mathcal N}

\newcommand{\cR}{\mathcal R}
\newcommand{\cS}{\mathcal S}
\newcommand{\cT}{\mathcal T}
\newcommand{\cU}{\mathcal U}

\newcommand{\cW}{\mathcal W}
\newcommand{\cX}{\mathcal X}

\newcommand{\norm}[1]{\left\lVert #1\right\rVert}

\newcommand{\inner}[2]{\left(#1,#2\right)_{L^2}}

\DeclareMathOperator{\supp}{supp}

\DeclareMathOperator{\Rea}{Re}
\renewcommand{\Im}{\operatorname{Im}}
\newcommand{\ii}{\mathrm{i}}

\patchcmd{\abstract}{\scshape}{\normalfont}{}{}

\hypersetup{pdftitle={Global Solutions to Semilinear Wave Equations with Space-Time Weights},pdfauthor={Zheke Zhou, Yu Lu}}
\title[Semilinear Wave Equations with Space-Time Weights]{Global Solutions to Semilinear Wave Equations with Space-Time Weights}
\date{}
\author{Zheke Zhou$^1$\quad Yu Lu$^{2,\,*}$\\[10pt]
\microtypesetup{protrusion=false}%
\makebox[\linewidth][l]{\small 1. School of Mathematical Sciences, Nanjing Normal University, Nanjing 210023, China}\\
\makebox[\linewidth][l]{\small 2. School of Mathematics and Statistics, Shandong University of Technology, Zibo 255049, China}}
\thanks{%
  \microtypesetup{protrusion=false}%
  \frenchspacing
  \setlength{\baselineskip}{12pt}%
  \setbox\strutbox=\hbox{\vrule width 0pt height .7\baselineskip depth .3\baselineskip}%
  \setlength{\hangindent}{0.7em}%
  \hangafter=1\relax
  \kern-\parindent\relax
  \makebox[\hangindent][l]{\textsuperscript{*}}Corresponding author.\newline
  Zheke Zhou (\texttt{zhouzk426@163.com}) and Yu Lu (\texttt{luyumath@163.com}) are supported by the NSFC (No.~12501285, No.~12671259),
  the project (No.~ZR2025QC40) supported by the Shandong Provincial Natural Science Foundation,
  and the Science and Technology Start-up Foundation of Shandong University of Technology (No.~425051).}
\begin{document}
\raggedbottom
\begin{abstract}
We study the semilinear wave equation $\square u=\langle x\rangle^{-a}(1+t)^{-b}|u|^p$ on $\mathbb R^d$ with initial data $\varepsilon(f,g)$, where $a,b\ge0$ and $f,g\in C_0^\infty(\mathbb R^d)$ are arbitrary fixed real-valued functions. Let $S=a+b$ and denote by $p_c(d,S)$ the positive root of $(d-1)p^2-(d+1-2S)p-2=0$. For $3\le d\le10$ and $p>\max\limits\{1,p_c(d,S)\}$, we prove the existence of a global energy solution with finite propagation speed for all sufficiently small $\varepsilon>0$. For $d\ge11$, the same conclusion holds under the additional restriction $p\le\frac{d+1}{d-3}$. Combined with the blow-up result of Zhou, Li, and Chen \cite{ZhouLiChen2027} for nonnegative initial data, our result identifies the critical exponent in dimensions three through ten. In these dimensions, if $S\ge2$, small-data global existence holds for every $p>1$. At and below the conformal exponent, we derive the existence condition in terms of $a+b$ by estimating radial integrals of the spherical harmonic kernel and Lebesgue norms of the transformed coefficient on hyperboloids. In dimension ten, for $2<p\le3$, we localize real-power estimates along coordinate lines to control the fractional derivatives of the nonlinearity even when $u$ changes sign.
\end{abstract}
\maketitle
\thispagestyle{firstpage}
\smallskip
\begingroup
\Small
\leftskip=3pc
\rightskip=3pc
\noindent\textbf{Keywords.}\enspace Semilinear wave equation, separable space-time weight, small-data global existence, critical exponent.\par
\par
\endgroup
\begingroup
\linespread{1.00}\fontsize{10}{11.5}\selectfont
\tableofcontents
\endgroup
\section{Introduction}\label{sec:paper-intro}
\subsection{Main results and remarks}\label{subsec:mainresults}
Consider the Cauchy problem on $\R^d$

\begin{equation}\label{eq:problem}
\square u=\frac{|u|^p}{\langle x\rangle^a(1+t)^b},\quad
u(0,x)=\varepsilon f(x),\quad \partial_tu(0,x)=\varepsilon g(x),
\end{equation}

where $\square=\partial_t^2-\Delta$, $\langle x\rangle=(1+|x|^2)^{\frac{1}{2}}$, $d\ge3$, $a,b\ge0$, and $p>1$. Throughout, the data $f,g\in C_0^\infty(\R^d)$ are real-valued and fixed, and $\varepsilon>0$ is sufficiently small. We take $t\ge0$ and set $S=a+b$ and $r=|x|$. For $x\ne0$, write $x=r\omega$ with $\omega\in\mathbb S^{d-1}$.

In the unweighted case $a=b=0$, the Strauss conjecture identifies a dimension-dependent exponent separating small-data global existence from finite-time blow-up \cite{Strauss1981}. The coefficient of the nonlinearity in \eqref{eq:problem} is of order $t^{-S}$ for $r\sim t\gg1$ and equals $(1+t)^{-b}$ at $x=0$. Thus, even for fixed $a+b$, the decay rate in the interior of the light cone can depend on how the weight is split between space and time. We ask whether this dependence affects the critical exponent for general real-valued data.

Set
\begin{equation}\label{eq:gamma}
\Gamma_{d,S}(p)=-(d-1)p^2+(d+1-2S)p+2,
\end{equation}
and define
\begin{equation}\label{eq:pc}
p_c(d,S)=\frac{d+1-2S+\sqrt{(d+1-2S)^2+8(d-1)}}{2(d-1)},\quad
p_{\mathrm{conf}}=\frac{d+3}{d-1}.
\end{equation}

Since $\Gamma_{d,S}(1)=2(2-S)$ and the roots have opposite signs, $\Gamma_{d,S}(p)<0$ is equivalent to $p>p_c(d,S)$ for $p>1$. In particular, $p_c(d,S)>1$ if $S<2$, and $p_c(d,S)\le1$ if $S\ge2$. Set $\sigma=\frac{d-1}{2}$ and $p_{\mathrm{low}}=\frac{d+1}{d-1}$. For $d\ge4$, set $p_d=\frac{d+1}{d-3}$. Denote by $B_\rho$ the open ball of radius $\rho$ centered at the origin and by $\overline B_\rho$ its closure.

The following theorem combines our global existence result with the blow-up result of Zhou, Li, and Chen for nonnegative initial data, which establishes sharpness.

\begin{theorem}[Global solutions and energy regularity]\label{thm:paper-critical}
Let $d\ge3$, $a,b\ge0$, and $S=a+b$, and let $f,g\in C_0^\infty(\R^d)$ be real-valued. Choose $R_0\ge1$ so that $\supp f\cup\supp g\subset B_{R_0}$.
\begin{enumerate}[label=\textup{(\roman*)}]
\item \textbf{Global existence.} Assume $p>1$ and
\begin{equation}\label{eq:main-assumption}
\Gamma_{d,S}(p)<0.
\end{equation}
For $3\le d\le10$, there is no further restriction on $p$. For $d\ge11$, assume also that $p\le p_d$.
There exists $\varepsilon_0>0$ such that for every $0<\varepsilon\le\varepsilon_0$, problem \eqref{eq:problem} admits a global solution $u$ with $\operatorname{supp}u(t)\subset\overline B_{t+R_0}$ for all $t\ge0$. For every finite $T>0$,
\begin{equation}\label{eq:main-reg}
u\in C([0,T];H^1(\R^d))\cap C^1([0,T];L^2(\R^d)).
\end{equation}
The equation holds in the sense of distributions, and the initial data are attained as traces by the time continuity in \eqref{eq:main-reg}. Remark \ref{rmk:main-uniqueness} specifies the solution classes for uniqueness. If $S\ge2$, then \eqref{eq:main-assumption} holds for every $p>1$.

\item \textbf{Finite-time blow-up.} Assume $S<2$, $1<p\le p_c(d,S)$, and $f,g\ge0$ with $g\not\equiv0$. For sufficiently small $\varepsilon>0$, any energy solution with $\operatorname{supp}u(t)\subset\overline B_{R_0+t}$ blows up in finite time. The subcritical case and the critical endpoint are covered by \cite[Theorem~1.1, Case~1, and Theorem~1.2\,\textup{(i)}, respectively]{ZhouLiChen2027}.
\end{enumerate}
In particular, for $3\le d\le10$ and $S<2$, the critical exponent for small-data global existence is $p_c(d,S)$.
\end{theorem}

For $3\le d\le10$, Theorem \ref{thm:paper-critical} gives the threshold over the full range $p>1$. For the three-dimensional quadratic equation, direct computation yields $\Gamma_{3,S}(2)=2-4S$. If $a+b>\frac{1}{2}$, general smooth compactly supported small data yield a global solution. If $a+b\le\frac{1}{2}$, there are arbitrarily small nonnegative data for which the solution blows up. Zhang \cite{QidiZhang2020} treated the three-dimensional quadratic case with $b=0$. For general $a,b\ge0$, the threshold for the sum of the decay exponents is $\frac{1}{2}$. When $d\ge11$, the main theorem covers the interval from just above the critical exponent up to $p_d$. For $p>p_d$, global solutions also exist for exponents satisfying \eqref{eq:integer-spacetime-range}, including all positive even integers. The energy regularity in \eqref{eq:main-reg} holds on every finite time interval.

\begin{remark}[Solution classes for uniqueness]\phantomsection\label{rmk:main-uniqueness}
\begin{enumerate}[label=\textup{(\arabic*)}]
\item \textbf{Dimension three.} If $1<p\le3$, uniqueness holds in the class of continuous energy solutions. If $p>3$, uniqueness holds among continuous energy solutions that also belong to $L^\infty([0,T]\times\R^3)$ on every finite interval $[0,T]$. See Theorem \ref{thm:3d-global}.
\item \textbf{Low exponents in dimensions four and higher.} If $1<p<p_{\mathrm{low}}$, uniqueness holds in the class of continuous energy solutions without any additional angular norm condition. See Theorem \ref{thm:all-dimensional-low-power}.
\item \textbf{Intermediate exponents in dimensions four and higher.} Let $p_{\mathrm{low}}\le p\le p_{\mathrm{conf}}$. If $p\le \frac{d}{d-2}$, uniqueness holds among continuous energy solutions with finite propagation speed. If $p>\frac{d}{d-2}$, uniqueness holds in the small ball used in the hyperbolic fixed-point argument. See Proposition \ref{prop:first-derivative-energy}.
\item \textbf{Superconformal exponents in dimensions four and higher.} If $p>p_{\mathrm{conf}}$ and the conditions on $d$ and $p$ in Theorem \ref{thm:super-global} hold, uniqueness holds in the solution class specified there.
\end{enumerate}
\end{remark}

Section \ref{subsec:three-dimensional} gives the pointwise estimates in dimension three. In dimensions $d\ge4$, the estimates underlying Theorem \ref{thm:paper-critical} fall into three ranges of $p$. By Remark \ref{rmk:hyperbolic-kato-range}, the exponent condition in the intermediate range is equivalent to $p>p_c(d,S)$.

\begin{theorem}[Global existence for low exponents]\label{thm:all-dimensional-low-power}
Let $d\ge4$ and $a,b\ge0$. Assume that
\begin{equation*}
1<p<\frac{d+1}{d-1},\quad \Gamma_{d,a+b}(p)<0.
\end{equation*}
For arbitrary real-valued data $f,g\in C_0^\infty(\R^d)$ in \eqref{eq:problem}, choose $R_0\ge1$ so that $\supp f\cup\supp g\subset B_{R_0}$, and set $R=R_0+2$. There exists $\varepsilon_0>0$ such that every $0<\varepsilon\le\varepsilon_0$ yields a unique global energy solution. For every finite $T$, the solution belongs to $C([0,T];H^1(\R^d))\cap C^1([0,T];L^2(\R^d))$, and for all $t\ge0$ it satisfies $\operatorname{supp}u(t)\subset\overline B_{t+R_0}$. One may choose
\begin{equation*}
\begin{gathered}
\frac{1}{p}<k<\min\limits\{1,\sigma(p-1)+a+b-1\},\quad q=p+1,\\
\|u(t,r\,\cdot)\|_{W^{1,q}(\mathbb S^{d-1})}
\le\frac{C\varepsilon r^{1-\sigma}}{(t+r+R)(t-r+R)^k}
\quad(0<r\le t+R_0).
\end{gathered}
\end{equation*}
The decay estimate holds for almost every $(t,r)$. Uniqueness holds in the class of continuous energy solutions without any additional angular norm condition.
\end{theorem}

\begin{theorem}[Global existence criterion in hyperbolic coordinates]\label{thm:hyperbolic-criterion}
Let $d\ge4$, $a,b\ge0$, and $p_{\mathrm{low}}=\frac{d+1}{d-1}\le p\le p_{\mathrm{conf}}=\frac{d+3}{d-1}$. Let $f,g\in C_0^\infty(\R^d)$ be real-valued and choose $R_0\ge1$ so that $\supp f\cup\supp g\subset B_{R_0}$. Suppose that there exist
\begin{equation*}
p+1\le q\le\frac{2(d+1)}{d-1},\quad
\theta=1-\frac{p+1}{q}\ge0,\quad
\mu=(d-1)\left(\frac{1}{2}-\frac{1}{q}\right),
\end{equation*}
satisfying the following additional conditions. If $\theta>0$, require $\theta<\frac{a+b}{d-1}$ and set $\kappa=\min\limits\{a,d\theta\}$. If $\theta=0$, set $\kappa=0$ and impose no finite-exponent integrability condition on the coefficient. In both cases assume that
\begin{equation}\label{eq:hyperbolic-criterion}
2-b-\kappa-(p-1)\left(\frac{d-1}{2}+\mu\right)<0.
\end{equation}
Then, for all sufficiently small $\varepsilon>0$, problem \eqref{eq:problem} admits a global energy solution $u$ attaining the prescribed data and satisfying $\operatorname{supp}u(t)\subset\overline B_{t+R_0}$ for all $t\ge0$. For every finite $T>0$,
\begin{equation*}
u\in C([0,T];H^1(\R^d))\cap C^1([0,T];L^2(\R^d)).
\end{equation*}
Its hyperbolic transform $v$ (see Section \ref{subsec:hyperbolic-propagation}) satisfies
\begin{equation*}
\operatorname*{ess\,sup}_{\tau\ge0}(1+\tau)^{-\frac{2}{q}}e^{\mu\tau}
\|v(\tau)\|_{L^q(\mathbb H^d)}\le C\varepsilon,
\end{equation*}
Uniqueness holds in the small ball defined by the preceding hyperbolic norm. If $p\le \frac{d}{d-2}$, it also holds among continuous energy solutions with finite propagation speed.
\end{theorem}

\begin{theorem}[Global solutions in the superconformal range]\label{thm:super-global}
Let $d\ge4$, $a,b\ge0$, and $p>p_{\mathrm{conf}}$. For $d\ge11$, assume also that $p\le p_d$. Let $f,g\in C_0^\infty(\R^d)$ be arbitrary real-valued functions, and choose $R_0\ge1$ so that $\supp f\cup\supp g\subset B_{R_0}$.
There exists $\varepsilon_0>0$ such that for every $0<\varepsilon\le\varepsilon_0$, problem \eqref{eq:problem} admits a global energy solution $u$ satisfying
\begin{equation*}
\begin{gathered}
\operatorname{supp}u(t)\subset\overline B_{t+R_0}\quad(t\ge0),\\
u\in C([0,T];H^1(\R^d))\cap C^1([0,T];L^2(\R^d))
\quad\text{for every finite $T>0$}.
\end{gathered}
\end{equation*}
The estimates and solution classes for uniqueness are as follows.
\begin{enumerate}[label=\textup{(\roman*)}]
\item If $p_{\mathrm{conf}}<p\le p_d$, the solution satisfies the integer-order space-time estimate \eqref{eq:integer-spacetime-global-bound} with $k=1$. Uniqueness holds among energy solutions with finite propagation speed that satisfy the Duhamel formula and belong to $W^{1,q_*}([0,T]\times\R^d)$ on each finite interval $[0,T]$, where $q_*=\frac{2(d+1)}{d-1}$.
\item If $4\le d\le9$ and $p>p_d$, or if $d=10$ and $p_d<p<2$, the solution satisfies $\norm{u}_{L^q([0,\infty);L^r(\R^d))}\le C\varepsilon$. Uniqueness holds among energy solutions with finite propagation speed that satisfy the Duhamel formula and belong to $L^q([0,T];L^r(\R^d))$ on each finite interval $[0,T]$, where $(q,r)$ is given by \eqref{eq:besov-weighted-qr}.
\item If $d=10$ and $p\ge2$, the localized real-power estimate yields \eqref{eq:localized-global-bound}. Uniqueness holds among energy solutions with finite propagation speed that satisfy the Duhamel formula and belong to $L^p([0,T];L^r(\R^d))$ on each finite interval $[0,T]$, where $r$ is given by \eqref{eq:localized-global-range}.
\end{enumerate}
\end{theorem}

\begin{remark}[Hyperbolic estimates and the critical exponent]\label{rmk:hyperbolic-kato-range}
Let $d\ge3$, $a,b\ge0$, $S=a+b$, and $\frac{d+1}{d-1}\le p\le\frac{d+3}{d-1}$. Set
\begin{equation*}
q_*=\frac{2(d+1)}{d-1},\quad \theta_*(p)=1-\frac{p+1}{q_*}.
\end{equation*}
Then the following two conditions are equivalent.
\begin{enumerate}[label=\textup{(\roman*)}]
\item $\Gamma_{d,S}(p)<0$;
\item There exists $\theta\in[0,\theta_*(p)]$. If $\theta>0$, require $(d-1)\theta<S$. Set $\kappa=\min\limits\{a,d\theta\}$, $q=\frac{p+1}{1-\theta}$, and $\mu=(d-1)(\frac{1}{2}-\frac{1}{q})$. Then
\begin{equation*}
2-b-\kappa-(p-1)\Big(\frac{d-1}{2}+\mu\Big)<0 .
\end{equation*}
\end{enumerate}
For $d\ge4$, condition (ii) is precisely the exponent hypothesis of Theorem \ref{thm:hyperbolic-criterion}. Under these equivalent conditions, general smooth compactly supported small data yield a global energy solution as specified in that theorem. If $S\ge(d-1)\theta_*(p)$, both \textup{(i)} and \textup{(ii)} hold except at $p=p_{\mathrm{low}}$, $S=\frac{d-1}{d+1}$. At that point, $\Gamma_{d,S}(p)=0$. See Section \ref{subsec:mid-fix} for the proof of the equivalence.
\end{remark}

\subsection{Previous results}\label{subsec:background}
We first recall results for the unweighted equation $\square u=|u|^p$. In dimension three, John \cite{John1979} proved global existence for $p>1+\sqrt2$ and finite-time blow-up for $1<p<1+\sqrt2$. The critical exponent $p_s(d)=p_c(d,0)$ proposed by Strauss \cite{Strauss1981} in higher dimensions equals $1+\sqrt2$ in dimension three. The small-data problem in dimension two was studied by Glassey \cite{Glassey1981b,Glassey1981}. Sideris \cite{Sideris1984} proved subcritical blow-up in higher dimensions. At $p=p_s(d)$, Schaeffer \cite{Schaeffer1985} treated dimensions two and three, and Yordanov and Zhang \cite{YordanovZhang2006} and Yi Zhou \cite{Zhou2007} both proved critical blow-up for $d\ge4$. At this endpoint, Takamura and Wakasa \cite[Theorem~1.1]{TakamuraWakasa2011} obtained an exponential upper bound on the lifespan. Zhou and Han \cite{ZhouHan2014} gave another proof using test functions. Wakasa and Yordanov \cite[Theorem~1.1]{WakasaYordanov2019} also established critical blow-up and a lifespan upper bound for equations whose principal spatial operator is an exponentially decaying perturbation of the Laplacian.

In dimension four, Yi Zhou \cite{Zhou1995} proved global existence for $\square u=|u|^p$ with smooth, compactly supported small data when $p>2$. Georgiev, Lindblad, and Sogge \cite[Theorem~1.1]{GLS1997} used weighted Strichartz estimates to prove global existence for general small data when $d\ge3$ and $p_s(d)<p\le p_{\mathrm{conf}}$. Lindblad and Sogge \cite{LindbladSogge1995} studied the required Sobolev regularity of the initial data. In exterior domains of dimensions three and four, Hidano et al.~\cite[Theorem~1.1]{HidanoEtAl2010} obtained small-data global solutions for $p_s(d)<p<p_{\mathrm{conf}}$ under their local energy decay hypothesis. Tataru \cite{Tataru2001} studied the Strauss conjecture using propagation estimates on hyperbolic space. Sire, Sogge, and Wang \cite{SSW2019} obtained dispersive estimates for the shifted wave equation. In the energy-supercritical range $p>\frac{d+2}{d-2}$, Shao and Wang \cite[Theorem~1.1]{ShaoWang2025} obtained global weak solutions for $4\le d\le9$. For $d\ge10$, they additionally assume $p>s_c-\bar s_0$, where

\begin{equation*}
s_c=\frac{d}{2}-\frac{2}{p-1},\quad
\bar s_0=\frac{1}{2}+\frac{d-3}{2\max\limits\{d-1-p,d-3\}}.
\end{equation*}
In dimension ten with $p\ge2$, one has $\bar s_0=1$, so this strict inequality reduces to $(p-2)(p-3)>0$. This criterion therefore does not cover the range $2\le p\le3$. For real-valued solutions and $p=2$, $|u|^2=u^2$, and the global existence theorem of Nakamura and Ozawa \cite[Definition~1.1 and Theorem~1.1]{NakamuraOzawa1999} applies to polynomial nonlinearities. For $2<p\le3$, the power map has only finite smoothness at zero. An example of Bourdaud \cite[Theorem~1]{Bourdaud2004} shows that, for exponents other than even integers, $|v|^p$ may fail to belong to $H^{p+\frac{1}{2}}$ even for smooth compactly supported $v$. The estimates in Section~\ref{subsec:source-index-power} use regularity strictly below this endpoint. Table~\ref{tab:strauss-unweighted} compares previous results with those obtained here by setting $a=b=0$. In the table, blow-up means finite-time blow-up for some arbitrarily small nonnegative smooth compactly supported data.

\begingroup
\setlength{\intextsep}{6pt plus 2pt minus 2pt}

\begin{table}[!htb]
\caption{The unweighted Strauss conjecture}\label{tab:strauss-unweighted}
\centering\small
\renewcommand{\arraystretch}{1.06}
\begin{tabular*}{\linewidth}{@{\extracolsep{\fill}}llll@{}}
\toprule
Dimension & Exponent range & Conclusion & Reference\\
\midrule
$d\ge2$ & $1<p<p_s(d)$ & Finite-time blow-up & \cite{Glassey1981b,John1979,Sideris1984}\\
$d\ge2$ & $p=p_s(d)$ & Finite-time blow-up & \cite{Schaeffer1985,YordanovZhang2006}\\
\addlinespace[2pt]
$2\le d\le9$ & $p>p_s(d)$ & Global existence & \cite{Glassey1981,John1979,GLS1997,ShaoWang2025}\\
$d\ge10$ & $p_s(d)<p\le\frac{d+2}{d-2}$ & Global existence & \cite{GLS1997,LindbladSogge1995,ShaoWang2025}\\
$d\ge10$ & $p>\frac{d+2}{d-2},\ p>s_c-\bar s_0$ & Global weak solutions & \cite[Theorem~1.1]{ShaoWang2025}\\
$d\ge10$ & $p=2,4,6,\ldots$ & Global existence & \cite[Theorem~1.1]{NakamuraOzawa1999}\\
\midrule
$d=10$ & $p>p_s(10)$ & Global energy solutions & Theorem~\ref{thm:paper-critical}\\
$d\ge11$ & $p_s(d)<p\le\frac{d+1}{d-3}$ & Global energy solutions &
\begin{tabular}[c]{@{}l@{}}Theorem~\ref{thm:paper-critical}, \cite{GLS1997,NakamuraOzawa2002}\end{tabular}\\
\bottomrule
\end{tabular*}
\end{table}

For the equation with a spatial weight, Qidi Zhang \cite[Introduction]{QidiZhang2020} conjectured a Strauss critical exponent depending on $d,a$ and studied small-data global existence and lifespan for $d=3$, $p=2$. In our notation this is the case $b=0$. An example of a purely temporal weight comes from the scale-invariant damped wave equation. D'Abbicco, Lucente, and Reissig \cite[Eq.~(5) and Theorem~3]{DLR2015} reduced it to $\square u=(1+t)^{-(p-1)}|u|^p$ and obtained global existence for small radial data in dimension three when $p>p_s(5)$. Substituting $d=3$, $a=0$, and $b=p-1$ into \eqref{eq:gamma} gives $\Gamma_{3,p-1}(p)=-4p^2+6p+2$, whose positive root is $p_s(5)$. Galaktionov and Pohozaev \cite{GP2003} used test functions to study blow-up and critical exponents for nonlinear hyperbolic equations. For the product weight considered here, Yuanfei Li \cite[(1.1)--(1.2)]{Li2023} studied blow-up conditions and lifespan upper bounds when $0\le a+b<2$. For the effects of spatial and characteristic weights on lifespan in one-dimensional wave equations, see \cite{KMT2022,KTW2023,Takamura2023}.

For the weight in \eqref{eq:problem}, Zhou, Li, and Chen \cite[Theorem~1.1, Case~1, and Theorem~1.2\textup{(i)}]{ZhouLiChen2027} showed that if $S<2$, $f,g\ge0$, and $g\not\equiv0$, then energy solutions with finite propagation speed blow up in finite time for $1<p\le p_c(d,S)$. Table~\ref{tab:strauss-weighted} compares their blow-up result with our global existence results for arbitrary fixed real-valued smooth compactly supported data.

\begin{table}[!htb]
\caption{The Strauss conjecture with space-time weights}\label{tab:strauss-weighted}
\centering\small
\renewcommand{\arraystretch}{1.06}
\begin{tabular*}{\linewidth}{@{\extracolsep{\fill}}llll@{}}
\toprule
Total decay $S=a+b$ & Dimension & Blow-up at and below $p_c$ & Global energy solution range\\
\midrule
$0<S<2$ & $3\le d\le10$ & $1<p\le p_c(d,S)$ & $p>p_c(d,S)$\\
$0<S<2$ & $d\ge11$ & $1<p\le p_c(d,S)$ & $p_c(d,S)<p\le\frac{d+1}{d-3}$\\
\addlinespace[2pt]
$S\ge2$ & $3\le d\le10$ & Empty $(p_c(d,S)\le1)$ & $p>1$\\
$S\ge2$ & $d\ge11$ & Empty $(p_c(d,S)\le1)$ & $1<p\le\frac{d+1}{d-3}$\\
\bottomrule
\end{tabular*}
\end{table}
The two tables give the continuous ranges covered by the main theorem. For $d\ge11$ and $p>p_d$, see Theorem \ref{thm:integer-spacetime-global} for the exponents satisfying \eqref{eq:integer-spacetime-range}.
\endgroup

\subsection{Outline of the proof}\label{subsec:strategy}
The proof of Theorem \ref{thm:paper-critical}\textup{(i)} addresses two difficulties. At and below the conformal exponent, closing the iteration for $p$ arbitrarily close to $p_c(d,S)$ requires retaining the decay of the spatial weight in the Duhamel integral. Above the conformal exponent, the higher-dimensional space-time estimates require fractional derivatives of $|u|^p$, whose order is limited by the smoothness of the power map at zero.

\smallskip\noindent\textbf{Weighted estimates on the light cone.}
In dimension three, the kernel in Kirchhoff's formula is nonnegative. We may therefore take the supremum over the angular variable of the source while retaining the factor $\rho\langle\rho\rangle^{-a}(1+\tau)^{-b}$ in the radial integral. Set $R=R_0+2$ and use the weight $W=(t+r+R)(t-r+R)^k$ to measure pointwise decay. If $1<p<3$, take $m=p$. If $p\ge3$, choose $1<m<3$ so that $m\le p$ and $\Gamma_{3,S}(m)<0$. Since $W>1$ in the propagation cone and $m\le p$, we use $W^{-p}\le W^{-m}$ in the Duhamel integral. Evaluating the integral in the two characteristic coordinates yields the following conditions on $k$:
\begin{equation*}
\frac{1}{m}<k<1,\quad m-2\le k\le m+S-2.
\end{equation*}
The identity $m+S-2-\frac{1}{m}=-\frac{\Gamma_{3,S}(m)}{2m}>0$ ensures that such a $k$ exists. The resulting weighted bounds yield \eqref{eq:3d-map} and \eqref{eq:3d-diff} for data that may depend on the angular variable.

For $d\ge4$ and $1<p<p_{\mathrm{low}}$, we expand the propagator in spherical harmonics. Set $q=p+1$ and $q'=\frac{q}{q-1}$. Lemma \ref{lem:legendre-lp-gain} gives a bound from $W^{j,q'}(\mathbb S^{d-1})$ to $W^{j,q}(\mathbb S^{d-1})$ for $j=0,1$. In the remaining radial integral, integrability along a characteristic direction requires $kp>1$. Allocating the decay between the spatial and temporal factors requires $k<\sigma(p-1)+S-1$. The difference between these two bounds is
\begin{equation*}
\sigma(p-1)+S-1-\frac{1}{p}=-\frac{\Gamma_{d,S}(p)}{2p}.
\end{equation*}
If $\Gamma_{d,S}(p)<0$, we may choose $k<1$ as in \eqref{eq:sph-k} and apply Lemma \ref{lem:critical-kernel-beta}. Since $1<p<2$, the first derivative of the power map is only Hölder continuous at zero. We bound the iterates with $j=1$ and their differences with $j=0$ to avoid a Lipschitz requirement on the derivative. Interpolation on the sphere and \eqref{eq:low-L2p} place the source in $L^1_tL^2_x$ on each finite time interval. The linear energy estimate then yields \eqref{eq:main-reg}.

\smallskip\noindent\textbf{Space-time weights on hyperboloids.}
For $p_{\mathrm{low}}\le p\le p_{\mathrm{conf}}$ and $d\ge4$, set $R=R_0+2$ and write $t+R=e^\tau\cosh z$, $r=e^\tau\sinh z$, and $v=e^{\sigma\tau}u$. For $t\ge0$, after factoring $e^{-b\tau}$ out of the temporal weight, it remains to estimate $\varpi_{a,b}=\langle e^\tau\sinh z\rangle^{-a}(\cosh z)^{-b}$. For $\theta>0$, the hyperbolic volume density grows like $e^{(d-1)z}$ as $z\to\infty$, so $\varpi_{a,b}\in L^{\frac{1}{\theta}}(\mathbb H^d)$ requires $(d-1)\theta<S$. Near $z=0$, changing the integration variable to $e^\tau z$ gives decay of order $e^{-\min\limits\{a,d\theta\}\tau}$, with an additional factor $(1+\tau)^\theta$ when $a=d\theta$. See Lemma \ref{lem:hyperbolic-coefficient}.

Combining the coefficient bound with the $L^{q'}$-to-$L^q$ estimate for the hyperbolic propagator, we take $\theta=1-\frac{p+1}{q}$. The left-hand side of \eqref{eq:hyperbolic-criterion} is the time exponent $A(\theta)$. Evaluating it at the integrability boundary yields
\begin{equation*}
 A(\theta)=2-b-\min\limits\{a,d\theta\}
              -\frac{(p-1)(d-1)(p+\theta)}{p+1},
 \quad
 (p+1)A\!\left(\frac{S}{d-1}\right)=\Gamma_{d,S}(p).
\end{equation*}
The boundary value is used to compare exponents. In the time integral, choose an admissible $q$ and a $\theta$ satisfying $A(\theta)<0$. If $\frac{S}{d-1}$ reaches or exceeds the upper bound on $\theta$ imposed by the propagation estimate, use \eqref{eq:kato-case2} and \eqref{eq:kato-B} to choose $\theta$. For $\theta=0$, use $\|\varpi_{a,b}\|_\infty\le1$ directly. Remark \ref{rmk:hyperbolic-kato-range} gives the necessary and sufficient condition for these exponents to exist. Proposition \ref{prop:first-derivative-energy} yields energy regularity in the original variables by estimating first-order spatial derivatives.

\smallskip\noindent\textbf{Superconformal exponents and real-power estimates in dimension ten.}
Let $d\ge4$ and $p>p_{\mathrm{conf}}$. Then $\Gamma_{d,S}(p)<0$ automatically. If $p\le p_d$, the inequality $\frac{d-1}{2}-\frac{2}{p-1}\le1$ permits us to close the iteration with one space-time derivative, by Theorem \ref{thm:integer-spacetime-global}. For $p>p_d$, the homogeneous Besov estimate in Theorem \ref{thm:besov-weighted-global} applies in dimensions four through nine. In dimension ten it also covers $p_d<p<2$ and $p>3$.

In dimension ten, the homogeneous Besov criterion leaves the range $2\le p\le3$ untreated. We use the same localized real-power estimate for all $p\ge2$. We first restrict the real-valued function $u$ to lines parallel to the coordinate axes and apply scalar real-power estimates on subintervals of each line \cite{Kateb2003,BrauerKarp2015}. When summing over these subintervals and integrating over the remaining coordinates, we use H\"older's inequality to estimate the two factors separately, namely the lower-order norm raised to the power $p-1$ and the factor involving differences of order $s$. Taking $\frac{1}{2}=\frac{p-1}{r}+\frac{1}{r_0}$, from Lemma~\ref{lem:source-index-power} we obtain 
\begin{equation*}
 \big\||u|^p\big\|_{H^s}
 \le C\|u\|_{B^\alpha_{r,2}}^{p-1}\|u\|_{B^s_{r_0,2}},
 \quad \alpha>\frac{1}{r},\quad 0<s<p+\frac{1}{2} .
\end{equation*}
The space-time estimate requires $s=s_c-1+\alpha$. It thus suffices to verify $s_c-1+\frac{1}{r}<p+\frac{1}{2}$, where $r=\frac{dp(p-1)}{p+1}$. In dimension ten, this inequality holds for every $p\ge2$, including the quadratic case. Combining \eqref{eq:localized-global-linear} and \eqref{eq:localized-global-source} yields the $L^1_t H^s_x$ source estimate needed to close the global iteration. The argument applies to sign-changing $u$ and yields the energy solution in Theorem \ref{thm:paper-critical} for dimension ten.

\section{Preliminaries}\label{sec:paper-basic}
We derive the propagation estimates for the spherical harmonic and hyperbolic coordinate arguments and prove a weighted integral bound for the spherical harmonic kernel. Section \ref{sec:super-est} treats the space-time estimates in the superconformal range.

\subsection{Linear wave estimates}\label{subsec:linear}
Both arguments use the Duhamel formula in the original variables.

Let $u^0$ be the free wave with initial data $(f,g)$ and set $u_{\mathrm{free}}=\varepsilon u^0$.
Define
\begin{equation*}
 \cL_d(h)=\frac{\sin(h\sqrt{-\Delta})}{\sqrt{-\Delta}},\quad
 (\cT H)(t)=\int_0^t\cL_d(t-\tau)H(\tau)\dd\tau,\quad h\ge0.
\end{equation*}
The operator $\cL_d(h)$ propagates the initial velocity, and $\cT H$ is the retarded solution with source $H$ and zero initial data.
In the original variables, the iteration in each construction takes the form
\begin{equation}\label{eq:first-derivative-iteration}
 u_0=u_{\mathrm{free}},\quad
 u_{n+1}=u_{\mathrm{free}}+\cT[\la{x}^{-a}(1+t)^{-b}|u_n|^p].
\end{equation}

\subsubsection{Spherical harmonic decomposition and radial propagation estimates}\label{subsec:spherical-propagation}
To bound the Duhamel term in the low-exponent range, we first state the decay estimate for free waves with compactly supported data, then expand the propagator in spherical harmonics.

\begin{lemma}[Free-wave decay for compactly supported data]\label{lem:free-decay}
Let $f,g\in C_0^\infty(B_{R_0})$, $R_0\ge1$, $R=R_0+2$, and $\sigma=\frac{d-1}{2}$. The free wave with data $(f,g)$ satisfies
\begin{equation*}
|u^0(t,x)|\le C(t+R)^{-\sigma}(t+R-|x|)^{-\sigma},\quad |x|\le t+R_0.
\end{equation*}
The same estimate holds for any fixed number of rotational derivatives, with the constant depending on the corresponding norms of the data.
\end{lemma}
The free-wave estimate follows from the proof of \cite[Lemma~1.3]{GLS1997}. Since rotations commute with the wave operator, the same bound applies after taking rotational derivatives of the data.

We expand the Duhamel term in spherical harmonics and give the radial propagation kernel for each mode.

\textbf{Spherical harmonic expansion.} Let $\{Y_{\ell,j}:0\le\ell<\infty,\ 1\le j\le d_\ell\}$ be a real orthonormal basis of spherical harmonics on $\mathbb S^{d-1}$ with respect to the standard surface measure $\dd\omega$, where $d_\ell=\dim\cH_\ell$. Then
\begin{equation}\label{eq:sh-eigen}
\Delta_{\mathbb S^{d-1}}Y_{\ell,j}=-\ell(\ell+d-2)Y_{\ell,j},\quad
\int_{\mathbb S^{d-1}}Y_{\ell,j}Y_{\ell',j'}\dd\omega=\delta_{\ell\ell'}\delta_{jj'},
\end{equation}
Here $\ell(\ell+d-2)$ is the eigenvalue of $-\Delta_{\mathbb S^{d-1}}$ on the space of spherical harmonics of degree $\ell$. For standard treatments of spherical harmonic expansions and the addition theorem, see \cite[Chapter~1]{DaiXu2013} and \cite[Chapters~14, 18]{DLMF}. For classical spherical mean formulas of Kirchhoff type, see \cite{John1955} and \cite[Chapter~VI]{CourantHilbert1962}. We expand $u(t,x)=u(t,r\omega)$ and the source $F$ as follows:
\begin{equation}\label{eq:sh-expansion}
u(t,r\omega)=\sum_{\ell,j}u_{\ell,j}(t,r)Y_{\ell,j}(\omega),\quad
u_{\ell,j}(t,r)=\la{u(t,r\,\cdot),Y_{\ell,j}}_{L^2(\mathbb S^{d-1})},
\end{equation}
The coefficients $F_{\ell,j}$ of $F$ are defined analogously. Using the polar-coordinate formula
\begin{equation*}
\Delta_{x}=\p_r^2+\frac{d-1}{r}\p_r+\frac{1}{r^2}\Delta_{\mathbb S^{d-1}}
\end{equation*}
together with \eqref{eq:sh-eigen}, one obtains the one-dimensional equation
\begin{equation}\label{eq:radial-equation}
\p_t^2u_{\ell,j}-\p_r^2u_{\ell,j}-\frac{d-1}{r}\p_ru_{\ell,j}
+\frac{\ell(\ell+d-2)}{r^2}u_{\ell,j}=F_{\ell,j}.
\end{equation}

\textbf{Radial propagation kernel.}
Set $\nu=\ell+\sigma-1$ and $\mathbf{x}=\frac{r^2+\rho^2-h^2}{2r\rho}$, where $h=t-\tau$.
Let $Q_\nu$ be the Legendre function of the second kind on $\mathbb C\setminus(-\infty,1]$, normalized as in \cite[Appendix A, Eq.~(A.6)]{Dreher2007}. The function is real on $(1,\infty)$, and $Q_\nu(\mathbf{x}-\ii0)$ denotes its lower half-plane boundary value.
The retarded solution to \eqref{eq:radial-equation} with zero initial data is given by the kernel
\begin{equation}\label{eq:radial-legendre-kernel}
K_\nu(h;r,\rho)=\frac{1}{\pi}\Big(\frac{\rho}{r}\Big)^{\sigma}\operatorname{Im}Q_{\nu}\!\left(\mathbf{x}-\ii0\right),\quad h>0,
\end{equation}
Let $\rho$ denote the radial coordinate of the source point. If $\supp F(\tau,\cdot)\subset\overline B_{\tau+R_0}$, where $R_0$ bounds the radius of the initial support, the radial integral is restricted to $0<\rho\le\tau+R_0$. For each mode,
\begin{equation}\label{eq:kernel-convolution}
u_{\ell,j}(t,r)=\int_0^t\!\!\int_0^{\tau+R_0}K_\nu(t-\tau;r,\rho)F_{\ell,j}(\tau,\rho)\dd\rho\dd\tau,\quad t\ge0,\ 0<r\le t+R_0 .
\end{equation}
Applying the initial-velocity kernel of Dreher \cite[(2.3)--(2.4)]{Dreher2007} to the $\ell$th mode $F_{\ell,j}(\tau,\cdot)$ at source time $\tau$ and integrating in $\tau$ yields \eqref{eq:kernel-convolution}.

On $-1<\mathbf{x}<1$, let $\mathsf P_\nu$ denote the Ferrers function of the first kind. The boundary value on the cut satisfies \cite[Section~14.23]{DLMF}
\begin{equation*}
\operatorname{Im}Q_\nu(\mathbf{x}-\ii0)=\frac{\pi}{2}\mathsf P_\nu(\mathbf{x}).
\end{equation*}
For $\mathbf{x}>1$, $Q_\nu(\mathbf{x})$ is real, so the kernel vanishes. For $\mathbf{x}=-\cosh\eta<-1$, continuation of \cite[Appendix A, Eq.~(A.6)]{Dreher2007} to $\eta-\ii\pi$ gives
\begin{equation*}
Q_\nu(-\cosh\eta-\ii0)=e^{\ii\pi(\nu+1)}Q_\nu(\cosh\eta)=-e^{\ii\pi\nu}Q_\nu(\cosh\eta),\quad \eta>0,
\end{equation*}
It follows that the kernel vanishes for $\mathbf{x}<-1$ in odd dimensions and has a tail there in even dimensions.

The following angular estimate permits summation over the modes. Its kernel bound is used in the weighted integral of Section \ref{subsec:mainlemmas}.

\begin{lemma}[Angular estimate for the spherical harmonic propagator]\label{lem:legendre-lp-gain}
Let $d\ge4$, $\sigma=\frac{d-1}{2}$, and take
\begin{equation}\label{eq:legendre-lp-indices}
2<q<\frac{2d}{d-1},\quad \frac{1}{q}+\frac{1}{q'}=1,\quad
\vartheta=1-\frac{2}{q},\quad \mu=\frac{d-1}{2}\vartheta=\Big(\frac{d-1}{2}\Big)\Big(1-\frac{2}{q}\Big),
\end{equation}
For $\mathbf{x}\ne\pm1$, define
\begin{equation}\label{eq:legendre-lp-majorant}
B_{\sigma,\mu}(\mathbf{x})=\begin{cases}
0,&\mathbf{x}>1,\\
(1-\mathbf{x}^2)^{-\mu},&-1<\mathbf{x}<1,\\
(\mathbf{x}^2-1)^{-\mu}|\mathbf{x}|^{-\sigma+2\mu},&\mathbf{x}<-1.
\end{cases}
\end{equation}
Let $Y_{\ell,j}$ be the real orthonormal spherical harmonics for the standard surface measure. For finite spherical harmonic sums, define
\begin{equation}\label{eq:legendre-lp-operator}
\mathcal A_{\mathbf{x}} h=
\sum_{\ell=0}^{\infty}\sum_{j=1}^{\dim\mathcal H_\ell}
\operatorname{Im}Q_{\ell+\frac{d-3}{2}}(\mathbf{x}-\ii0)
\langle h,Y_{\ell,j}\rangle_{L^2(\mathbb S^{d-1})}Y_{\ell,j}.
\end{equation}
The operator extends uniquely to a bounded operator and, for $j=0,1$, satisfies
\begin{equation}\label{eq:legendre-lp-gain}
\|\mathcal A_{\mathbf{x}} h\|_{W^{j,q}(\mathbb S^{d-1})}
\le C_{d,q}B_{\sigma,\mu}(\mathbf{x})
\|h\|_{W^{j,q'}(\mathbb S^{d-1})}.
\end{equation}
Here $W^{0,q}=L^q$, and $Q_\nu$ is taken on the branch specified before \eqref{eq:radial-legendre-kernel}. At the endpoints $\mathbf{x}=\pm1$, the upper bound can be taken to be $+\infty$.
\end{lemma}

\begin{proof}
All operator norms are taken on $\mathbb S^{d-1}$ with its standard surface measure. Let
\begin{equation*}
\Lambda=\big(-\Delta_{\mathbb S^{d-1}}+\frac{(d-2)^2}{4}\big)^{\frac{1}{2}},\quad
\mathsf m_\ell=\ell+\frac{d-2}{2},\quad d_\ell=\dim\cH_\ell .
\end{equation*}
On $\cH_\ell$, the eigenvalue of $-\Delta_{\mathbb S^{d-1}}$ is $\ell(\ell+d-2)$, so the eigenvalue of $\Lambda$ is $\mathsf m_\ell\ge1$. Let $\Pi_\ell$ be the orthogonal projection onto $\cH_\ell$. By \eqref{eq:legendre-lp-operator}, the multiplier of $\cA_{\mathbf{x}}$ on this subspace is $\Im Q_{\mathsf m_\ell-\frac{1}{2}}(\mathbf{x}-\ii0)$.

\emph{(1) The complex-time Poisson kernel.}
The spherical harmonic addition formula for the real basis in \cite{DaiXu2013} (see (2.8), Theorem~2.6, and Corollary~2.7 of the \href{https://arxiv.org/pdf/1304.2585}{publicly available first chapter}) gives
\begin{equation*}
\begin{gathered}
\Pi_\ell h(\omega)=\int_{\mathbb S^{d-1}} Z_\ell(\omega,\eta)h(\eta)\dd\eta,\\
Z_\ell(\omega,\eta)=\sum_{m=1}^{d_\ell}Y_{\ell,m}(\omega)Y_{\ell,m}(\eta)
=\frac{2\ell+d-2}{(d-2)|\mathbb S^{d-1}|}\,
 C_\ell^{(\frac{d-2}{2})}(\omega\cdot\eta).
\end{gathered}
\end{equation*}
For $\Rea\zeta>0$, let $w=e^{-\zeta}$. The spectral expansion is $e^{-\zeta\Lambda}h=\sum_{\ell\ge0}e^{-\zeta\mathsf m_\ell}\Pi_\ell h$. The Gegenbauer generating function \cite[(18.12.4)]{DLMF} gives, for $|w|<1$ and $-1\le z\le1$,
\begin{equation*}
\begin{aligned}
\sum_{\ell\ge0}\frac{2\ell+d-2}{d-2} w^\ell C_\ell^{(\frac{d-2}{2})}(z)
&=\left(1+\frac{2}{d-2}w\p_w\right)(1-2wz+w^2)^{-\frac{d-2}{2}}\\
&=\frac{1-w^2}{(1-2wz+w^2)^{\frac{d}{2}}}.
\end{aligned}
\end{equation*}
Multiplying by $\frac{e^{-\frac{(d-2)\zeta}{2}}}{|\mathbb S^{d-1}|}$ gives
\begin{equation}\label{eq:sphere-complex-poisson}
e^{-\zeta\Lambda}h(\omega)=
\int_{\mathbb S^{d-1}}\frac{e^{-\frac{(d-2)\zeta}{2}}(1-e^{-2\zeta})\,h(\eta)}{|\mathbb S^{d-1}|(1-2e^{-\zeta}\omega\cdot\eta+e^{-2\zeta})^{\frac{d}{2}}}\dd\eta .
\end{equation}
Choose the analytic branch of the power in the denominator that takes the value $1$ at $w=0$.

\emph{(2) Complex-time propagation estimate.}
Set $\zeta=\lambda^{-1}-\ii s$ with $\lambda\ge1$, $s\in\R$, and write $\omega\cdot\eta=\cos\alpha$. The denominator contains the factors $1-we^{\ii\alpha}$ and $1-we^{-\ii\alpha}$. It follows from
\begin{equation*}
|1-e^{-\frac{1}{\lambda}}e^{\ii v}|^2=(1-e^{-\frac{1}{\lambda}})^2+4e^{-\frac{1}{\lambda}}\sin^2(\frac{v}{2})
\end{equation*}
that both factors have modulus at least $1-e^{-\frac{1}{\lambda}}\gtrsim\lambda^{-1}$ and that
$|1-w^2|\asymp\lambda^{-1}+|\sin s|$. Moreover, since
\begin{equation*}
1-w^2=(1-we^{\ii\alpha})+we^{\ii\alpha}(1-we^{-\ii\alpha}),
\end{equation*}
at least one factor has modulus at least $\frac{|1-w^2|}{2}$. Taking the supremum of the absolute value of the kernel in \eqref{eq:sphere-complex-poisson} yields
\begin{equation}\label{eq:sphere-poisson-dispersive}
\begin{aligned}
\|e^{-(\lambda^{-1}-\ii s)\Lambda}\|_{L^1\to L^\infty}
&\ls \frac{\lambda^{-1}+|\sin s|}{\lambda^{-\frac{d}{2}}(\lambda^{-1}+|\sin s|)^{\frac{d}{2}}}\\
&=\lambda^{d-1}(1+\lambda|\sin s|)^{-\frac{d-2}{2}}.
\end{aligned}
\end{equation}

\emph{(3) The oscillatory factor in the Legendre boundary value.}
For real $\mathsf m\ge\frac{1}{2}$, use Dreher's integral representation \cite[(A.6)]{Dreher2007} with degree $\mathsf m-\frac{1}{2}$ and order $0$. The prefactor is $\frac{\sqrt{\frac{\pi}{2}}}{\Gamma(\frac{1}{2})}=\frac{1}{\sqrt2}$. For real $\alpha>0$, translating the integration variable and using $\cosh(\alpha+s)-\cosh\alpha=2\sinh(\frac{s}{2})\sinh(\alpha+\frac{s}{2})$ yield
\begin{equation}\label{eq:legendre-laplace-exact}
\begin{aligned}
Q_{\mathsf m-\frac{1}{2}}(\cosh\alpha)
&=\frac{1}{\sqrt2}\int_\alpha^\infty
 \frac{e^{-\mathsf m v}}{\sqrt{\cosh v-\cosh\alpha}}\dd v\\
&=\frac{1}{2} e^{-\mathsf m\alpha}\int_0^\infty
 \frac{e^{-\mathsf m s}}{\sqrt{\sinh(\frac{s}{2})\sinh(\frac{s}{2}+\alpha)}}\dd s .
\end{aligned}
\end{equation}
Continue analytically to $\Rea\alpha>0$, $|\Im\alpha|<\pi$ using the square root that is positive on the positive real axis. Fix $0<\theta<\pi$ and set $\alpha=\delta+\ii\theta$ with $\delta\downarrow0$. The bound $|\sinh(\frac{s}{2}+\delta+\ii\theta)|\ge\sin\theta$ gives the integrable majorant $C_\theta s^{-\frac{1}{2}}$ near the finite endpoint. The integrand decays exponentially at infinity. Dominated convergence yields
\begin{equation}\label{eq:legendre-oscillatory-symbol}
\begin{gathered}
Q_{\mathsf m-\frac{1}{2}}(\cos\theta+\ii0)
=e^{-\ii\mathsf m\theta}\,\mathfrak s_\theta(\mathsf m),\\
\mathfrak s_\theta(\mathsf m)=\frac{1}{2}\int_0^\infty
 \frac{e^{-\mathsf m s}}{\sqrt{\sinh(\frac{s}{2})\sinh(\frac{s}{2}+\ii\theta)}}\dd s .
\end{gathered}
\end{equation}
The identity $|\sinh(\frac{s}{2}+\ii\theta)|^2=\sinh^2(\frac{s}{2})+\sin^2\theta$ permits differentiation under the integral for any integer $h\ge0$. Bounding $\int_0^\infty s^{h-\frac{1}{2}}e^{-\mathsf m s}\dd s$ yields the first estimate. If $\mathsf m\sin\theta\le1$, majorize the integrand by $e^{-\mathsf m s}[s(s+\sin\theta)]^{-\frac{1}{2}}$ and split at $\sin\theta$ and $\mathsf m^{-1}$ to obtain the second estimate.
\begin{equation}\label{eq:legendre-symbol-derivatives}
\begin{gathered}
|\p_{\mathsf m}^h\mathfrak s_\theta(\mathsf m)|
 \le C_h(\sin\theta)^{-\frac{1}{2}}\mathsf m^{-h-\frac{1}{2}},\\
|\mathfrak s_\theta(\mathsf m)|
 \le C\big(1+|\log(\mathsf m\sin\theta)|\big)
 \quad(\mathsf m\sin\theta\le1).
\end{gathered}
\end{equation}

\emph{(4) Spectral Littlewood--Paley decomposition and dyadic estimates.}
Let $t_\theta=\min\limits\{\theta,\pi-\theta\}\asymp\sin\theta$. We use the notation for low-frequency cutoffs and frequency blocks from \cite{BCD2011}, applied through the spectral calculus of $\Lambda$. Choose $\chi\in C_c^\infty([0,\infty))$ equal to $1$ on $[0,\frac{1}{2}]$ and $0$ on $[1,\infty)$. Set $\varphi(z)=\chi(\frac{z}{2})-\chi(z)$ and define
\begin{equation*}
S_j^\Lambda=\chi(2^{-j-1}\Lambda)\quad(j\ge-1),\quad
\Delta_j^\Lambda=S_j^\Lambda-S_{j-1}^\Lambda=\varphi(2^{-j}\Lambda)\quad(j\ge0).
\end{equation*}
Since $\mathsf m_\ell\ge1$, we have $S_{-1}^\Lambda=0$. Also, $\operatorname{supp}\varphi\subset[\frac{1}{2},2]$, so $\sum_{j\ge0}\Delta_j^\Lambda=I$ on finite spherical harmonic sums and the $j$th block contains only frequencies $2^{j-1}\le\mathsf m_\ell\le2^{j+1}$.

Cauchy-Schwarz and the diagonal value in the addition formula yield
\begin{equation*}
|Z_\ell(\omega,\eta)|\le
\big(Z_\ell(\omega,\omega)Z_\ell(\eta,\eta)\big)^{\frac{1}{2}}
=\frac{d_\ell}{|\mathbb S^{d-1}|}.
\end{equation*}
Since $d_\ell\le C(1+\ell)^{d-2}$ and each block contains at most $C2^j$ degrees, one has
\begin{equation*}
\sum_{\ell:\,\varphi(2^{-j}\mathsf m_\ell)\ne0}d_\ell
\le C2^j(2^j)^{d-2}=C2^{j(d-1)} .
\end{equation*}
Write $T_{j,\theta}=Q_{\Lambda-\frac{1}{2}}(\cos\theta+\ii0)\Delta_j^\Lambda$.

If $2^jt_\theta\ge1$, define
\begin{equation*}
\psi_{j,\theta}(z)=2^{\frac{j}{2}}(\sin\theta)^{\frac{1}{2}} e^z
 \mathfrak s_\theta(2^jz)\varphi(z),
\end{equation*}
and set it equal to zero outside $\operatorname{supp}\varphi$. On $\frac{1}{2}\le z\le2$, \eqref{eq:legendre-symbol-derivatives} gives
\begin{equation*}
2^{\frac{j}{2}}(\sin\theta)^{\frac{1}{2}}2^{jh}
 |\mathfrak s_\theta^{(h)}(2^jz)|\le C_h z^{-h-\frac{1}{2}}.
\end{equation*}
Thus $\psi_{j,\theta}$ is supported in $[\frac{1}{2},2]$ and has uniformly bounded derivatives of every order. Substituting $z=2^{-j}\mathsf m$ gives
\begin{equation*}
\mathfrak s_\theta(\mathsf m)\varphi(2^{-j}\mathsf m)
=2^{-\frac{j}{2}}(\sin\theta)^{-\frac{1}{2}}e^{-2^{-j}\mathsf m}
 \psi_{j,\theta}(2^{-j}\mathsf m).
\end{equation*}
Use the convention $\widehat\psi(v)=(2\pi)^{-1}\int_\R\psi(z)e^{-\ii vz}\dd z$. Applying Fourier inversion at each $\mathsf m_\ell$ and multiplying by the factor $e^{-\ii\theta\mathsf m_\ell}$ in \eqref{eq:legendre-oscillatory-symbol} yield
\begin{equation*}
T_{j,\theta}=2^{-\frac{j}{2}}(\sin\theta)^{-\frac{1}{2}}\int_\R
 \widehat\psi_{j,\theta}(v)e^{-(2^{-j}+\ii(\theta-2^{-j}v))\Lambda}\dd v .
\end{equation*}
For every $M>0$, integration by parts gives $|\widehat\psi_{j,\theta}(v)|\le C_M(1+|v|)^{-M}$. On $|v|\le2^{j-1}t_\theta$, we have $|\sin(\theta-2^{-j}v)|\gtrsim t_\theta$. On its complement, choose $M>\frac{d}{2}$ to obtain $\int_{|v|>2^{j-1}t_\theta}|\widehat\psi_{j,\theta}(v)|\dd v\le C_M(2^jt_\theta)^{1-M}$. By \eqref{eq:sphere-poisson-dispersive},
\begin{equation*}
\begin{aligned}
\|T_{j,\theta}\|_{L^1\to L^\infty}
&\ls 2^{j(d-\frac{3}{2})}t_\theta^{-\frac{1}{2}}\int_\R|\widehat\psi_{j,\theta}(v)|
 \big(1+2^j|\sin(\theta-2^{-j}v)|\big)^{-\frac{d-2}{2}}\dd v\\
&\ls 2^{j\frac{d-1}{2}}t_\theta^{-\frac{d-1}{2}}.
\end{aligned}
\end{equation*}
On the other hand, \eqref{eq:legendre-symbol-derivatives} yields $\|T_{j,\theta}\|_{L^2\to L^2}\le C2^{-\frac{j}{2}}t_\theta^{-\frac{1}{2}}$. The identities $\frac{1}{q'}=\frac{1+\vartheta}{2}$ and $\frac{1}{q}=\frac{1-\vartheta}{2}$ give the interpolation parameter. The exponents of $2^j$ and $t_\theta$ are $-\frac{1-\vartheta}{2}+\frac{(d-1)\vartheta}{2}$ and $-\frac{1-\vartheta}{2}-\frac{(d-1)\vartheta}{2}$, respectively. Riesz-Thorin interpolation yields
\begin{equation}\label{eq:legendre-lp-dyadic}
\|T_{j,\theta}\|_{L^{q'}\to L^q}\le
 C2^{j\frac{d\vartheta-1}{2}}t_\theta^{-\frac{1+(d-2)\vartheta}{2}}
 \quad(2^jt_\theta\ge1).
\end{equation}

If $2^jt_\theta<1$, then $\mathsf m_\ell\sin\theta\asymp2^jt_\theta$ on the block. For $\mathsf m_\ell\sin\theta\le1$, use the logarithmic bound in \eqref{eq:legendre-symbol-derivatives}. For $\mathsf m_\ell\sin\theta>1$, the power bound gives $|\mathfrak s_\theta(\mathsf m_\ell)|\le C$. Therefore
\begin{equation*}
\begin{gathered}
\|T_{j,\theta}\|_{L^2\to L^2}\le C\big(1+|\log(2^jt_\theta)|\big),\\
\|T_{j,\theta}\|_{L^1\to L^\infty}\le C2^{j(d-1)}\big(1+|\log(2^jt_\theta)|\big).
\end{gathered}
\end{equation*}
Taking the supremum of the multiplier gives the first bound. For the second, use the dimension estimate for the kernels of $\Pi_\ell$. Interpolating with parameter $\vartheta$ yields the following estimate, including the lowest block $j=0$.
\begin{equation}\label{eq:legendre-lp-low-block}
\|T_{j,\theta}\|_{L^{q'}\to L^q}\le
 C2^{j(d-1)\vartheta}\big(1+|\log(2^jt_\theta)|\big)
 \quad(2^jt_\theta<1).
\end{equation}

\emph{(5) Summation over frequencies and boundary values on the cut.}
By \eqref{eq:legendre-lp-indices}, $0<\vartheta<\frac{1}{d}$ and $2\mu=(d-1)\vartheta>0$. Choose the smallest nonnegative integer $j_0$ with $2^{j_0}t_\theta\ge1$. Since $t_\theta\le\frac{\pi}{2}$, we have $2^{j_0}t_\theta\asymp1$. The high-frequency geometric series satisfies
\begin{equation*}
\sum_{j\ge j_0}2^{j\frac{d\vartheta-1}{2}}
=\frac{2^{j_0\frac{d\vartheta-1}{2}}}{1-2^{\frac{d\vartheta-1}{2}}}
\le C_{d,q} t_\theta^{\frac{1-d\vartheta}{2}}.
\end{equation*}
The denominator tends to zero as $q\uparrow\frac{2d}{d-1}$. For the low-frequency blocks put $k=j_0-j$. Then $|\log(2^jt_\theta)|\le C(1+k)$, so
\begin{equation*}
\sum_{0\le j<j_0}2^{2j\mu}\big(1+|\log(2^jt_\theta)|\big)
\le C t_\theta^{-2\mu}\sum_{k\ge1}2^{-2k\mu}(1+k)
\le C_{d,q}t_\theta^{-2\mu}.
\end{equation*}
Substituting $\mathbf{x}=\cos\theta$ into \eqref{eq:legendre-lp-dyadic} and \eqref{eq:legendre-lp-low-block} gives two absolutely convergent series in operator norm. Summing the estimates yields
\begin{equation*}
\begin{aligned}
\|Q_{\Lambda-\frac{1}{2}}(\cos\theta+\ii0)\|_{L^{q'}\to L^q}
&\le \sum_{0\le j<j_0}\|T_{j,\theta}\|_{L^{q'}\to L^q}
    +\sum_{j\ge j_0}\|T_{j,\theta}\|_{L^{q'}\to L^q}\\
&\le C_{d,q}\big(t_\theta^{-2\mu}
 +t_\theta^{-\frac{1+(d-2)\vartheta}{2}+\frac{1-d\vartheta}{2}}\big)\\
&\le C_{d,q}(1-\mathbf{x}^2)^{-\mu}.
\end{aligned}
\end{equation*}
In the real spherical harmonic basis, the boundary multipliers from the lower and upper half-planes are complex conjugates. The two operators therefore have the same norm bound. It follows from \eqref{eq:legendre-lp-operator} that
\begin{equation*}
\cA_{\mathbf{x}}=\frac{Q_{\Lambda-\frac{1}{2}}(\mathbf{x}-\ii0)
                         -Q_{\Lambda-\frac{1}{2}}(\mathbf{x}+\ii0)}{2\ii},
\quad -1<\mathbf{x}<1 ,
\end{equation*}
which proves the zeroth-order estimate on the interior interval.

\emph{(6) The negative real interval $\mathbf{x}=-\cosh\eta<-1$.}
Fix $\eta>0$ and set $\alpha=\eta-\ii\phi$ in the second integral in \eqref{eq:legendre-laplace-exact}, with $\phi\uparrow\pi$. For every $s>0$, $\sinh(\frac{s}{2}+\eta-\ii\phi)$ approaches $-\sinh(\frac{s}{2}+\eta)$ through the lower half-plane, so its inverse square root tends to $\ii[\sinh(\frac{s}{2}+\eta)]^{-\frac{1}{2}}$. For $\phi$ sufficiently close to $\pi$, the modulus of the denominator is uniformly bounded below by its value at the positive real parameter $\eta$. The exponential factor contributes $e^{\ii\pi\mathsf m_\ell}$. Since $\mathsf m_\ell+\frac{1}{2}=\ell+\sigma$, we obtain
\begin{equation*}
Q_{\ell+\frac{d-3}{2}}(-\cosh\eta-\ii0)
=e^{\ii\pi(\ell+\sigma)}Q_{\ell+\frac{d-3}{2}}(\cosh\eta).
\end{equation*}
By $\sin(\pi(\ell+\sigma))=(-1)^\ell\sin(\pi\sigma)$ and $Y_{\ell,m}(-\omega)=(-1)^\ell Y_{\ell,m}(\omega)$, the antipodal reflection $(\cR h)(\omega)=h(-\omega)$ gives the representation
\begin{equation*}
\cA_{-\cosh\eta}=\sin(\pi\sigma)\,\cR\,Q_{\Lambda-\frac{1}{2}}(\cosh\eta).
\end{equation*}
The reflection is an isometry on each $L^q$. In odd dimensions $\sin(\pi\sigma)=0$, so the multiplier vanishes on this branch.

For $s>0$, the bound $\mathsf m_\ell\ge\frac{d-2}{2}$ and the positive real-time case of \eqref{eq:sphere-complex-poisson} give
\begin{equation*}
\begin{gathered}
\|e^{-s\Lambda}\|_{L^2\to L^2}\le e^{-\frac{(d-2)s}{2}},\\
\|e^{-s\Lambda}\|_{L^1\to L^\infty}
 \le C e^{-\frac{(d-2)s}{2}}\min\limits\{s,1\}^{-(d-1)}.
\end{gathered}
\end{equation*}
For the second estimate we use $1-2e^{-s}\omega\cdot\eta'+e^{-2s}\ge(1-e^{-s})^2$ and $1-e^{-s}\asymp\min\limits\{s,1\}$, where $\eta'\in\mathbb S^{d-1}$. Riesz--Thorin interpolation for each $s$ gives
\begin{equation*}
\|e^{-s\Lambda}\|_{L^{q'}\to L^q}
 \le C e^{-\frac{(d-2)s}{2}}\min\limits\{s,1\}^{-2\mu}.
\end{equation*}
Applying the first formula in \eqref{eq:legendre-laplace-exact} to finite spherical harmonic sums and using Minkowski's inequality yield
\begin{equation*}
\|Q_{\Lambda-\frac{1}{2}}(\cosh\eta)\|_{L^{q'}\to L^q}
\le C\int_\eta^\infty
 \frac{e^{-\frac{(d-2)s}{2}}\min\limits\{s,1\}^{-2\mu}}{\sqrt{\cosh s-\cosh\eta}}\dd s .
\end{equation*}
If $0<\eta\le1$, then $\cosh s-\cosh\eta\asymp(s-\eta)(s+\eta)$ on $\eta\le s\le2$. Using integrability of the endpoint singularity on $[\eta,2\eta]$ and $s-\eta\ge \frac{s}{2}$ on $[2\eta,2]$ gives, respectively,
\begin{equation*}
\int_\eta^{2\eta}\frac{s^{-2\mu}}{\sqrt{(s-\eta)(s+\eta)}}\dd s
 \le C\eta^{-2\mu},\quad
\int_{2\eta}^2 s^{-2\mu-1}\dd s\le C_\mu\eta^{-2\mu}.
\end{equation*}
The tail integral for $s\ge2$ is uniformly bounded. If $\eta\ge1$, set $s=\eta+v$ and note that $\cosh(\eta+v)-\cosh\eta\asymp e^\eta(e^v-1)$. Thus
\begin{equation*}
\|Q_{\Lambda-\frac{1}{2}}(\cosh\eta)\|_{L^{q'}\to L^q}
\le C e^{-\frac{(d-1)\eta}{2}}\int_0^\infty
 e^{-\frac{(d-2)v}{2}}(e^v-1)^{-\frac{1}{2}}\dd v\le C e^{-\sigma\eta}.
\end{equation*}
Finally, $(\sinh^2\eta)^{-\mu}(\cosh\eta)^{-\sigma+2\mu}$ is comparable to $\eta^{-2\mu}$ for $0<\eta\le1$ and to $e^{-\sigma\eta}$ for $\eta\ge1$. This proves the negative real-interval estimate in \eqref{eq:legendre-lp-majorant}.

\emph{(7) The positive real interval $\mathbf{x}>1$.}
By \eqref{eq:legendre-laplace-exact}, every spectral multiplier $Q_{\mathsf m_\ell-\frac{1}{2}}(\mathbf{x})$ is real there, so $\cA_{\mathbf{x}}=0$.

\emph{(8) First derivatives and extension.}
An equivalent norm on $W^{1,q}(\mathbb S^{d-1})$ is obtained by adding the $L^q$ norm and the $L^q$ norms of the rotational derivatives below.
For $R\in SO(d)$ define $(U_Rh)(\omega)=h(R^{-1}\omega)$. Since the spherical metric is rotation invariant, $U_R$ commutes with $\Delta_{\mathbb S^{d-1}}$. Differentiation at the identity shows that $\Omega_{mn}=\omega_m\p_{\omega_n}-\omega_n\p_{\omega_m}$ preserves each eigenspace $\cH_\ell$ and hence commutes with $\cA_{\mathbf{x}}$. Applying the zeroth-order estimate to a finite spherical harmonic sum $h$ and to each $\Omega_{mn}h$ gives
\begin{equation*}
\begin{aligned}
\|\cA_{\mathbf{x}}h\|_{L^q}
 +\sum_{1\le m<n\le d}\|\Omega_{mn}\cA_{\mathbf{x}}h\|_{L^q}
&\le C_{d,q} B_{\sigma,\mu}(\mathbf{x})\!
 \left(\|h\|_{L^{q'}}+\sum_{1\le m<n\le d}\|\Omega_{mn}h\|_{L^{q'}}\right).
\end{aligned}
\end{equation*}
The norm equivalence $\|h\|_{W^{1,q}}\asymp\|h\|_{L^q}+\sum_{m<n}\|\Omega_{mn}h\|_{L^q}$ and its $q'$ counterpart yield the first-order estimate in \eqref{eq:legendre-lp-gain}. Density of finite spherical harmonic sums in $W^{j,q'}(\mathbb S^{d-1})$ for $j=0,1$ gives the unique extensions.
\end{proof}

\subsubsection{Conjugation and propagation on hyperbolic space}\label{subsec:hyperbolic-propagation}
For intermediate exponents, we work in hyperbolic coordinates inside a shifted light cone. Conjugation reduces the original wave operator to the shifted wave operator on hyperbolic space, whose propagation estimates control the Duhamel term. Set $R=R_0+2$, where $R_0\ge1$ bounds the radius of the initial support. Let
\begin{equation}
\label{eq:hyperbolic-change}
t+R=e^{\tau}\cosh z,\quad x=e^{\tau}\sinh z\,\omega,\quad
v(\tau,z,\omega)=e^{\sigma\tau}u(t,x),\quad
\omega\in\mathbb S^{d-1},
\end{equation}
where $\tau\ge0$ and $z\ge0$. For $\tau>0$, the change of variables gives a diffeomorphism between $\{(t,x):t+R>0,\ (t+R)^2-|x|^2>1\}$ and $(0,\infty)\times\mathbb H^d$. Allowing $\tau\in\R$ gives the full interior of the shifted light cone $t+R>|x|$. See Sire, Sogge, and Wang \cite[Section~3]{SSW2019}.

\medskip\noindent\textbf{Hyperbolic space.} In $\R^{1+d}$ write
\begin{equation*}
 \la{X,Y}=X_0Y_0-X'\cdot Y',\quad
 \mathbb H^d=\{X:\la{X,X}=1,\ X_0>0\}.
\end{equation*}
On the tangent space of $\mathbb H^d$ we take $g=-\langle\cdot,\cdot\rangle$. In geodesic polar coordinates $(z,\omega)$, the metric, volume element, and Laplacian are, respectively,
\begin{equation}\label{eq:hd-metric}
\begin{gathered}
g=\dd z^2+(\sinh z)^2g_{\mathbb S^{d-1}},\quad \dd V=(\sinh z)^{d-1}\dd z\,\dd\omega,\\
\Delta_{\mathbb H^d}f=(\sinh z)^{-(d-1)}\p_z\big((\sinh z)^{d-1}\p_zf\big)+(\sinh z)^{-2}\Delta_{\mathbb S^{d-1}}f .
\end{gathered}
\end{equation}

Differentiating $t+R$ and $r$ in \eqref{eq:hyperbolic-change} cancels the mixed terms and gives $\dd t^2-\dd r^2=e^{2\tau}(\dd\tau^2-\dd z^2)$. Since $r^2=e^{2\tau}\sinh^2 z$, the full space-time metric is $e^{2\tau}(\dd\tau^2-g)$, where $g$ is the hyperbolic metric in \eqref{eq:hd-metric}. The square root of the absolute determinant gives the volume factor $e^{(d+1)\tau}$. Substituting the inverse metric and this volume factor into the divergence formula for the wave operator gives
\begin{equation*}
 \square=e^{-2\tau}\big(\p_\tau^2+(d-1)\p_\tau-\Delta_{\mathbb H^d}\big).
\end{equation*}
Substituting $u=e^{-\sigma\tau}v$ and using $2\sigma=d-1$ to cancel the term $\p_\tau v$ yield
\begin{equation}\label{eq:hd-box}
\big(\p_\tau^2-\Delta_{\mathbb H^d}-\sigma^2\big)v=e^{(\sigma+2)\tau}\big(\p_t^2-\Delta_{x}\big)u,\quad \dd t\,\dd x=e^{(d+1)\tau}\dd\tau\,\dd V .
\end{equation}

The spectral theorem gives the initial-velocity propagator \eqref{eq:hd-sd} for the conjugated equation.
Write $\sigma=\frac{d-1}{2}$. For real-valued $f\in C_c^\infty(\mathbb H^d)$ set $\mathfrak{g}=(\sinh z)^\sigma f$. The radial derivative term becomes $|\p_z\mathfrak{g}-\sigma\coth z\,\mathfrak{g}|^2$. The cross term is $-\sigma\coth z\,\p_z(\mathfrak{g}^2)$. The boundary term from integration by parts is $O(z^{2\sigma-1})$ at $z=0$ and vanishes at infinity. Since $(\coth z)^\prime=-(\sinh z)^{-2}$, we obtain
\begin{equation}\label{eq:hd-form}
\begin{gathered}
\int_{\mathbb H^d}\big(|\nabla f|^2-\sigma^2|f|^2\big)\dd V
=\int\!\!\int\Big[(\p_z\mathfrak{g})^2+(\sinh z)^{-2}|\nabla_\omega \mathfrak{g}|^2+\sigma(\sigma-1)(\sinh z)^{-2}\mathfrak{g}^2\Big]\dd z\,\dd\omega\ge0,\\
(d\ge4,\ \sigma=\frac{d-1}{2}),
\end{gathered}
\end{equation}
By \eqref{eq:hd-form}, the shifted operator $-\Delta_{\mathbb H^d}-\sigma^2$ is nonnegative. Take $\phi\in C_c^\infty(1,2)$ with $\|\phi\|_2=1$. The radial conjugation reduces the shifted operator on the radial subspace to $-\partial_z^2+\frac{\sigma(\sigma-1)}{\sinh^2 z}$. For each $\lambda\ge0$, use the normalized constant spherical harmonic for the radial mode and take $\mathfrak{g}_M=M^{-\frac{1}{2}}\phi(\frac{z}{M})e^{\mathrm i\lambda z}$. Then $\|\mathfrak{g}_M\|_{L^2(\mathbb R_+,\dd z)}=1$, and
\begin{equation*}
\|(-\partial_z^2+\frac{\sigma(\sigma-1)}{\sinh^2 z}-\lambda^2)\mathfrak{g}_M\|_2
\le M^{-2}\|\phi''\|_2+2\lambda M^{-1}\|\phi'\|_2+C e^{-2M}.
\end{equation*}
It follows from Weyl's criterion and the nonnegativity in \eqref{eq:hd-form} that the shifted spectrum is $[0,\infty)$. Hence the spectrum of $-\Delta_{\mathbb H^d}$ is $[\sigma^2,\infty)$. By the spectral theorem, define
\begin{equation}\label{eq:hd-sd}
\cS_d(h)=\frac{\sin\big(h\sqrt{-\Delta_{\mathbb H^d}-\sigma^2}\big)}{\sqrt{-\Delta_{\mathbb H^d}-\sigma^2}},\quad \|\cS_d(h)\|_{L^2(\mathbb H^d)\to L^2(\mathbb H^d)}\le h .
\end{equation}

On $\mathbb H^d$, the spaces $L^q(\mathbb H^d)$ and $W^{1,q}(\mathbb H^d)$ are defined using the volume element and the hyperbolic metric above, respectively. The solution space for the hyperbolic construction is
\begin{equation}\label{eq:space-Xq}
\|v\|_{\cX_q}=\operatorname*{ess\,sup}_{\tau\ge0}(1+\tau)^{-\frac{2}{q}}e^{\mu\tau}\|v(\tau)\|_{L^q(\mathbb H^d)},\quad \mu=(d-1)\Big(\frac{1}{2}-\frac{1}{q}\Big).
\end{equation}

\begin{lemma}[conjugate exponent propagation estimates on hyperbolic space]\label{lem:hyperbolic-propagator}
Let $d\ge3$, $2<q\le\frac{2(d+1)}{d-1}$, $q'=\frac{q}{q-1}$, and $\mu=(d-1)(\frac{1}{2}-\frac{1}{q})$. For each $h>0$,
\begin{equation}\label{eq:hyperbolic-propagator}
\|\mathcal S_d(h)F\|_{L^q(\mathbb H^d)}
\le C\frac{(1+h)^{\frac{2}{q}}}{(\sinh h)^\mu}
\|F\|_{L^{q'}(\mathbb H^d)}.
\end{equation}
In particular, $0<\mu\le\frac{d-1}{d+1}<1$.
\end{lemma}

Apply \cite[Section~5, (5.1)--(5.2)]{SSW2019} with their power exponent set to $q-1$.

We continue to use \eqref{eq:hyperbolic-change}. For $t\ge0$, we have $1+t\ge\frac{t+R}{R}$. We define the coefficient with $\mathbf1_{\{t\ge0\}}$ to be zero when $t<0$, evaluating $(1+t)^{-b}$ only on $t\ge0$. Thus
\begin{equation}\label{eq:hyperbolic-general-coefficient}
\begin{aligned}
\mathbf1_{\{t\ge0\}}e^{[2-\sigma(p-1)]\tau}
\langle e^\tau\sinh z\rangle^{-a}(1+t)^{-b}
&\le R^b e^{[2-\sigma(p-1)-b]\tau}\varpi_{a,b}(\tau,z),\\
\varpi_{a,b}(\tau,z)&=\langle e^\tau\sinh z\rangle^{-a}(\cosh z)^{-b}.
\end{aligned}
\end{equation}

\begin{lemma}[Lebesgue norm bounds for the transformed coefficient on hyperbolic space]\label{lem:hyperbolic-coefficient}
Let $a,b\ge0$, $1\le m<\infty$, and $(a+b)m>d-1$. For $\tau\ge0$,
\begin{equation}\label{eq:hyperbolic-coefficient-norm}
\|\varpi_{a,b}(\tau)\|_{L^m(\mathbb H^d)}
\le C
\begin{cases}
e^{-a\tau},&am<d,\\
(1+\tau)^{\frac{1}{m}}e^{-a\tau},&am=d,\\
e^{-\frac{d}{m}\tau},&am>d.
\end{cases}
\end{equation}
For all $a,b\ge0$, $\|\varpi_{a,b}(\tau)\|_{L^\infty(\mathbb H^d)}\le1$.
\end{lemma}

\begin{proof}
Since $\varpi_{a,b}$ is independent of $\omega$, integrating with the volume element in \eqref{eq:hd-metric} yields
\begin{equation*}
\|\varpi_{a,b}(\tau)\|^m_{L^m(\mathbb H^d)}
=|\mathbb S^{d-1}|\int_0^\infty\langle e^\tau\sinh z\rangle^{-am}(\cosh z)^{-bm}(\sinh z)^{d-1}\dd z .
\end{equation*}
Split the integral at $z=1$.

\textbf{(1) $0\le z\le1$.} In this range $\sinh z\le Cz$, $\cosh z\le C$, and $\langle e^\tau\sinh z\rangle\ge c\langle e^\tau z\rangle$. Thus the integrand is bounded by $C\langle e^\tau z\rangle^{-am}z^{d-1}$. The change of variables $y=e^\tau z$ gives
\begin{equation}\label{eq:coeff-p2}
\int_0^1(\cdots)\dd z\le C\int_0^1\langle e^\tau z\rangle^{-am}z^{d-1}\dd z
=C e^{-d\tau}\int_0^{e^\tau}\langle y\rangle^{-am}y^{d-1}\dd y .
\end{equation}
Denote the integral on the right by $I(\tau)$. Since $\langle y\rangle\sim1$ for $y\le1$ and $\langle y\rangle\sim y$ for $y\ge1$,
\begin{equation*}
I(\tau)\le C+C\int_1^{e^\tau}y^{d-1-am}\dd y
\le C\begin{cases}
e^{(d-am)\tau},&am<d,\\
1+\tau,&am=d,\\
1,&am>d,
\end{cases}
\end{equation*}
The last line follows from $\int_1^\infty y^{d-1-am}\dd y<\infty$ for $am>d$. The integral is independent of $\tau$.

\textbf{(2) $z\ge1$.} In this range $\sinh z\ge ce^z$ and $\cosh z\ge ce^z$, so $\langle e^\tau\sinh z\rangle\ge ce^{\tau+z}$, $(\cosh z)^{-bm}\le Ce^{-bmz}$, and $(\sinh z)^{d-1}\le Ce^{(d-1)z}$. Hence
\begin{equation}\label{eq:coeff-p4}
\int_1^\infty(\cdots)\dd z\le Ce^{-am\tau}\int_1^\infty e^{-[(a+b)m-(d-1)]z}\dd z\le Ce^{-am\tau},
\end{equation}
On $z\ge1$, both $\sinh z$ and $\cosh z$ are comparable to $e^z$. Thus the original integral diverges when $(a+b)m\le d-1$.

By \eqref{eq:coeff-p2}--\eqref{eq:coeff-p4}, if $am<d$ then $\|\varpi_{a,b}(\tau)\|_m^m\le Ce^{-am\tau}$.
If $am=d$, the right-hand side is $C(1+\tau)e^{-d\tau}$. If $am>d$, we have $I(\tau)\le C$, so
\begin{equation*}
 \|\varpi_{a,b}(\tau)\|_m^m
 \le C(e^{-d\tau}+e^{-am\tau})\le 2Ce^{-d\tau}.
\end{equation*}
Taking the $m$th root in each case yields \eqref{eq:hyperbolic-coefficient-norm}. Each weight factor is bounded by $1$, so the $L^\infty$ estimate follows.
\end{proof}

\subsection{Critical weighted integrals}\label{subsec:mainlemmas}
The following lemma integrates the spherical harmonic kernel bound against the spatial and temporal weights.

\begin{lemma}[Weighted integral of the propagation kernel]\label{lem:critical-kernel-beta}
Let $\sigma\ge\frac{3}{2}$, $0<\mu<\frac{1}{2}$, $\mu<k<1$, $h>-1$, $\kappa>1$, $R_0\ge1$, and $R=R_0+2$. Let $B_{\sigma,\mu}$ be as in \eqref{eq:legendre-lp-majorant}. For $t\ge0$ and $0<r\le t+R_0$,
\begin{equation}\label{eq:critical-kernel-beta}
\begin{aligned}
&\int_0^t\int_0^{\tau+R_0}
\frac{\rho^h B_{\sigma,\mu}\!\left(\frac{r^2+\rho^2-(t-\tau)^2}{2r\rho}\right)}{(\tau+\rho+R)^{h+k+1}(\tau-\rho+R)^\kappa}\dd\rho\dd\tau\\
\le{}&\frac{Cr}{(t+r+R)(t-r+R)^k}.
\end{aligned}
\end{equation}
The constant depends only on the listed fixed parameters.
\end{lemma}

\begin{proof}
Set $\alpha=\tau+\rho+R$, $\beta=\tau-\rho+R$, $U=t+r+R$, $V=t-r+R$, and $L=U-V=2r$. On the source support $\beta\ge2$. To bound the integral from above, enlarge the domain to $\beta\ge1$. Direct computation yields
\begin{equation}\label{eq:kernel-beta-square}
1-\mathbf{x}=\frac{(U-\alpha)(V-\beta)}{2r\rho},\quad
1+\mathbf{x}=\frac{(\alpha-V)(U-\beta)}{2r\rho},\quad
\dd\tau\dd\rho=\frac{1}{2}\dd\alpha\dd\beta ,
\end{equation}
The nonzero contribution splits into $I_+$ ($V<\alpha<U,\ 1<\beta<V$) and $I_-$ ($1<\beta<\alpha<V$).

\emph{The $I_+$ contribution.} Multiplying the first two identities in \eqref{eq:kernel-beta-square} gives
\[
1-\mathbf{x}^2=\frac{(U-\alpha)(\alpha-V)(V-\beta)(U-\beta)}{(2r\rho)^2}.
\]
Substitute the identity into $B_{\sigma,\mu}=(1-\mathbf{x}^2)^{-\mu}$. With $\dd\tau\dd\rho=\frac{1}{2}\dd\alpha\dd\beta$ and $2\rho=\alpha-\beta$, collecting the powers of $\rho$, including $\rho^h$, yields the following integral in $\alpha-\beta$.
\begin{equation*}
I_+\le C L^{2\mu}\int_V^U
\frac{\alpha^{-h-k-1}}{[(\alpha-V)(U-\alpha)]^\mu}
\int_1^V\frac{(\alpha-\beta)^{h+2\mu}\beta^{-\kappa}}{[(V-\beta)(U-\beta)]^\mu}\dd\beta\dd\alpha .
\end{equation*}
Set $m=h+2\mu$. For $1\le\beta\le V\le\alpha\le U$,
\begin{equation*}
1-\frac{\beta}{V}\le1-\frac{\beta}{\alpha}\le1,\quad 1-\frac{\beta}{U}\ge1-\frac{\beta}{V} .
\end{equation*}
Factoring $\alpha^m(UV)^{-\mu}$ out of the inner integral leaves an integral bounded by
\begin{equation*}
\int_1^V\beta^{-\kappa}(1-\frac{\beta}{V})^\gamma\dd\beta,\quad
\gamma=\min\limits(0,m)-2\mu=\min\limits(-2\mu,h)>-1 .
\end{equation*}
On $[1,\frac{V}{2}]$, $\kappa>1$ ensures a uniform bound. On $[\frac{V}{2},V]$, integrability follows from $\gamma>-1$, with bound $CV^{1-\kappa}\le C$.
Hence
\begin{equation*}
\int_1^V\frac{(\alpha-\beta)^{h+2\mu}\beta^{-\kappa}}{[(V-\beta)(U-\beta)]^\mu}\dd\beta
\le C\alpha^{h+2\mu}(UV)^{-\mu};
\end{equation*}
Substituting the inner integral bound and setting $x=\alpha-V$ yield
\begin{equation*}
 I_+\le C\frac{L^{2\mu}}{(UV)^\mu}
 \int_0^L(V+x)^{2\mu-k-1}x^{-\mu}(L-x)^{-\mu}\dd x .
\end{equation*}
If $L\le V$, then $U\asymp V$ and $V+x\asymp V$. The two endpoint singularities in the integral contribute
$L^{1-2\mu}\int_0^1 z^{-\mu}(1-z)^{-\mu}\dd z$, hence $I_+\le CLV^{-k-1}$.
If $L>V$, then $L<U<2L$. On $0<x<\frac{L}{2}$, we have $L-x\ge \frac{L}{2}$. With $x=Vz$, the contribution of this interval to $I_+$ is bounded by
\begin{equation*}
 C V^{-k}\int_0^{\frac{L}{2V}}z^{-\mu}(1+z)^{2\mu-k-1}\dd z
 \le C V^{-k}\bigg(\int_0^1 z^{-\mu}\dd z
                    +\int_1^\infty z^{\mu-k-1}\dd z\bigg)
 \le C V^{-k}.
\end{equation*}
The two integrals converge by $\mu<1$ and $\mu<k$, respectively. On $\frac{L}{2}<x<L$, we have $x\asymp V+x\asymp L$, so this interval contributes at most
\begin{equation*}
 C V^{-\mu}L^{2\mu-k-1}\int_{\frac{L}{2}}^{L}(L-x)^{-\mu}\dd x
 \le C V^{-\mu}L^{\mu-k}
 = C V^{-k}(\frac{L}{V})^{\mu-k}\le C V^{-k}.
\end{equation*}
Since $\frac{L}{V}>1$ and $\mu-k<0$, the last inequality holds. Using $\frac{L}{U}>\frac{1}{2}$ and collecting the bounds for $L\le V$ and its complement, one obtains
\begin{equation}\label{eq:kernel-beta-Iplus}
I_+\le\frac{CL}{UV^k}.
\end{equation}

\emph{The $I_-$ contribution.} Here $\mathbf{x}<-1$ and $B_{\sigma,\mu}=(\mathbf{x}^2-1)^{-\mu}|\mathbf{x}|^{-\sigma+2\mu}$. Set $A=V-\alpha>0$ and $y=\alpha-\beta>0$. Then
\begin{equation*}
|\mathbf{x}|=1+2w,\quad w=\frac{A(L+A+y)}{Ly},\quad \mathbf{x}^2-1=4w(1+w),
\end{equation*}
Consequently,
\begin{equation*}
B_{\sigma,\mu}(\mathbf{x})\le Cw^{-\mu}(1+w)^{-\sigma+\mu},\quad
B_{\sigma,\mu}(\mathbf{x})\le Cw^{-\sigma}\quad(w\ge1).
\end{equation*}
For $q_0>-1$, $\kappa>1$, and $\alpha\ge1$, split the integral at $\frac{\alpha}{2}$. The first interval is empty for $\alpha<2$. Substituting $z=\alpha-\beta$ in the second gives
\begin{equation*}
\begin{aligned}
 \int_1^\alpha(\alpha-\beta)^{q_0}\beta^{-\kappa}\dd\beta
 &\le C\alpha^{q_0}\int_1^\infty\beta^{-\kappa}\dd\beta
     +C\alpha^{-\kappa}\int_0^{\frac{\alpha}{2}}z^{q_0}\dd z\\
 &\le C\big(\alpha^{q_0}+\alpha^{q_0+1-\kappa}\big)
 \le C\alpha^{q_0}.
\end{aligned}
\end{equation*}
Suppose $\frac{V}{2}\le\alpha<V$. Since $y\le V$, we have $w\ge \frac{A}{L}$ and $w\ge \frac{A}{y}\ge \frac{A}{V}$. Set $D=\min\limits(L,V)$. The preceding upper bound is decreasing in $w$. First integrate in $\beta$ with $q_0=h$, then set $A=Dz$ to obtain
\begin{equation*}
 I_{-,1}\le C V^{-k-1}\int_0^{\frac{V}{2}}
 (\frac{A}{D})^{-\mu}(1+\frac{A}{D})^{-\sigma+\mu}\dd A
 \le C V^{-k-1}D .
\end{equation*}
The integrand is comparable to $z^{-\mu}$ near zero and to $z^{-\sigma}$ at infinity. Since $\mu<1<\sigma$, the integral converges and gives the required bound for both $L<V$ and $L>V$.

If $1<\alpha<\frac{V}{2}$, then $A>\frac{V}{2}>y$, so $w>1$. By $w\ge \frac{A}{y}$ and $w\ge \frac{A^2}{Ly}$,
\begin{equation*}
B_{\sigma,\mu}\le Cw^{-\sigma}
 \le C (\frac{y}{V})^\sigma\min\limits\{1,(\frac{L}{V})^\sigma\}.
\end{equation*}
Taking $q_0=h+\sigma>-1$ gives
\begin{equation*}
 I_{-,2}\le C V^{-\sigma}\min\limits\{1,(\frac{L}{V})^\sigma\}
 \int_1^{\frac{V}{2}}\alpha^{\sigma-k-1}\dd\alpha
 \le C V^{-k}\min\limits\{1,(\frac{L}{V})^\sigma\}.
\end{equation*}
The last step uses $\sigma>k$. Since $\sigma>1$, we have $\min\limits(1,(\frac{L}{V})^\sigma)\le 2\frac{L}{U}$ and $\min\limits(L,V)\le2L\frac{V}{U}$. Adding the two contributions yields

\begin{equation}\label{eq:kernel-Iminus-app}
I_-\le\frac{CL}{UV^k}.
\end{equation}

Combining \eqref{eq:kernel-beta-Iplus} and \eqref{eq:kernel-Iminus-app} and substituting $L=2r$, $U=t+r+R$, and $V=t-r+R$ yield \eqref{eq:critical-kernel-beta}.
\end{proof}

\section{Nonlinear estimates}\label{sec:paper-nonlinear}
We first establish a chain rule and an interpolation estimate on the sphere. These give the nonlinear estimates used in the spherical harmonic argument. We then estimate the Duhamel term in hyperbolic coordinates. Both arguments require bounds for the iterates and for their differences.

\subsection{First-order chain rule and interpolation on the sphere}\label{subsec:chain}
Set $q=p+1$ and $\frac{1}{q'}=1-\frac{1}{q}=\frac{p}{q}$.

\begin{lemma}[First-order chain rule]\label{lem:chain}
Let $1<p<\frac{d+1}{d-1}$ and $q=p+1$. For real-valued $v,w\in W^{1,q}(\mathbb S^{d-1})$,
\begin{equation}\label{eq:chain}
\||v|^p\|_{W^{1,q'}(\mathbb S^{d-1})}
\le C\|v\|_{L^q(\mathbb S^{d-1})}^{p-1}\|v\|_{W^{1,q}(\mathbb S^{d-1})},
\end{equation}
\begin{equation}\label{eq:chain-diff}
\||v|^p-|w|^p\|_{L^{q'}(\mathbb S^{d-1})}
\le C\big(\|v\|_{L^q(\mathbb S^{d-1})}^{p-1}+\|w\|_{L^q(\mathbb S^{d-1})}^{p-1}\big)\|v-w\|_{L^q(\mathbb S^{d-1})} .
\end{equation}
\end{lemma}

\begin{proof}
For smooth real-valued functions, differentiation gives $|\nabla_\omega(|v|^p)|=p|v|^{p-1}|\nabla_\omega v|$. By
\begin{equation}\label{eq:qprime-split}
\frac{1}{q'}=\frac{p-1}{q}+\frac{1}{q}
\end{equation}
and Hölder's inequality,
\begin{equation*}
\big\||v|^{p-1}|\nabla_\omega v|\big\|_{L^{q'}(\mathbb S^{d-1})}
\le\|v\|_{L^q(\mathbb S^{d-1})}^{p-1}\|\nabla_\omega v\|_{L^q(\mathbb S^{d-1})} ;
\end{equation*}
Combining the derivative bound with $\||v|^p\|_{L^{q'}}=\|v\|_{L^q}^p$ yields \eqref{eq:chain}. For general $v\in W^{1,q}$, approximate by smooth functions. The zeroth-order term converges in $L^{q'}$, and the weak limit of the derivatives is the distributional derivative.
Applying Hölder's inequality to $|\,|v|^p-|w|^p|\le C(|v|+|w|)^{p-1}|v-w|$ for $p>1$ with the exponents in \eqref{eq:qprime-split} yields
\begin{equation*}
\||v|^p-|w|^p\|_{L^{q'}}\le C\big\||v|+|w|\big\|_{L^q}^{p-1}\|v-w\|_{L^q}
\le C\big(\|v\|^{p-1}_{L^q}+\|w\|^{p-1}_{L^q}\big)\|v-w\|_{L^q},
\end{equation*}
which proves \eqref{eq:chain-diff}.

\end{proof}

\begin{lemma}[Interpolation on the sphere]\label{lem:sphere-interp}
Let $1<p<\frac{d+1}{d-1}$ and $q=p+1$. Then
\begin{equation}\label{eq:sphere-interp}
\|v\|_{L^{2p}(\mathbb S^{d-1})}\le C\|v\|_{L^q(\mathbb S^{d-1})}^{1-\vartheta_0}\|v\|_{W^{1,q}(\mathbb S^{d-1})}^{\vartheta_0},\quad
\vartheta_0=\frac{(d-1)(p-1)}{2p(p+1)}\in(0,1).
\end{equation}
\end{lemma}
\begin{proof}
Apply the Gagliardo-Nirenberg inequality \cite[(2.2)]{Nirenberg1959} on a finite cover by coordinate charts. The derivatives of the localized functions are controlled by the inhomogeneous $W^{1,q}$ norm. The interpolation exponent is determined by
\begin{equation*}
 \frac{1}{2p}=\frac{1}{q}-\frac{\vartheta_0}{d-1},
 \quad \vartheta_0=\frac{(d-1)(p-1)}{2p(p+1)}
\end{equation*}
Since $q=p+1<2p$ and $(d-1)(p-1)<2$, one has $0<\vartheta_0<1$. Summing over the charts yields \eqref{eq:sphere-interp}.
\end{proof}

\subsection{Nonlinear estimates in spherical harmonic norms}\label{subsec:nonlin-sph}
Let $F$ be smooth and compactly supported. The identities $\cL_d(0)=0$ and $\p_h\cL_d(h)=\cos(h\sqrt{-\Delta})$ show that $\cT F$ satisfies $\square\cT F=F$ with zero initial displacement and velocity. The $(\ell,j)$th spherical harmonic coefficient solves \eqref{eq:radial-equation} and is given by \eqref{eq:kernel-convolution} with the kernel $K_\nu$ in \eqref{eq:radial-legendre-kernel} and $\nu=\ell+\frac{d-3}{2}$. Summing over the modes yields \eqref{eq:sph-T}. For the source $F=\la{x}^{-a}(1+t)^{-b}|v|^p$ of the iteration limit $v$, Step 3 of Section \ref{subsec:low-fix} proves $F\in L^1([0,T];L^2)$ and then verifies, mode by mode, that this representation agrees with the energy Duhamel solution.

These estimates give the bounds used in Theorem \ref{thm:all-dimensional-low-power}.
Choose $R_0\ge1$ so that $\supp f\cup\supp g\subset B_{R_0}$ and set $R=R_0+2$.
Throughout this subsection assume
\begin{equation}\label{eq:sph-standing}
d\ge4,\quad a,b\ge0,\quad 1<p<\frac{d+1}{d-1},\quad \Gamma_{d,a+b}(p)<0,
\end{equation}
and write $S=a+b$, $q=p+1$, and $\sigma=\frac{d-1}{2}$. Direct expansion gives
\begin{equation}\label{eq:sph-height}
\sigma(p-1)+S-1-\frac{1}{p}=-\frac{\Gamma_{d,S}(p)}{2p}>0,
\end{equation}
It follows from \eqref{eq:sph-height} that the condition on $\Gamma$ in \eqref{eq:sph-standing} is equivalent to $\frac{1}{p}<\sigma(p-1)+S-1$. Together with $p>1$, this gives a nonempty interval for $k$:
\begin{equation}\label{eq:sph-k}
\frac{1}{p}<k<\min\limits\Big\{1,\ \sigma(p-1)+a+b-1\Big\}.
\end{equation}
Then choose $h$ so that
\begin{equation}\label{eq:sph-h}
\max\limits\{p-1-k,\ \sigma-(\sigma-1)p-a\}\le h\le\min\limits\{\sigma-(\sigma-1)p,\ p+b-k-1\}.
\end{equation}
Propositions \ref{prop:sph-source} and \ref{prop:sph-contraction} use $k$ and $h$. The parameters $a,b$ enter through the admissible interval in \eqref{eq:sph-h}.

\begin{lemma}[Existence and properties of the parameter $h$]\label{lem:sph-params}
Under \eqref{eq:sph-standing} and \eqref{eq:sph-k}, the interval in \eqref{eq:sph-h} is nonempty. Every $h$ in that interval satisfies
\begin{equation}\label{eq:sph-props}
h>-1,\quad \sigma-(\sigma-1)p-a\le h\le\sigma-(\sigma-1)p,\quad p-k-1\le h\le p+b-k-1,\quad kp>1 .
\end{equation}
\end{lemma}

\begin{proof}
To show that the interval is nonempty, compare each lower bound in \eqref{eq:sph-h} with each upper bound. Two comparisons follow from $a,b\ge0$. The remaining two reduce to
\begin{equation*}
 \sigma(p-1)\le k+1,\quad k\le\sigma(p-1)+a+b-1 .
\end{equation*}
The first inequality follows from $\sigma(p-1)<1$ and $k>0$, and the second from \eqref{eq:sph-k}. Thus the interval for $h$ is nonempty. The inequalities $h\ge p-1-k>p-2>-1$ and $k>\frac{1}{p}$ give $kp>1$ and complete \eqref{eq:sph-props}.

\end{proof}

By \eqref{eq:sph-props}, the coefficient on the cone $|x|\le t+R_0$ is bounded as follows:
\begin{equation}\label{eq:sph-coeff}
\la{\rho}^{-a}(1+\tau)^{-b}\le C_R\,\rho^{(\sigma-1)p+h-\sigma}(\tau+\rho+R)^{p-h-k-1},
\quad C_R=(2R)^{h+k+1-p}.
\end{equation}
Indeed, \eqref{eq:sph-props} gives $a\ge\sigma-(\sigma-1)p-h$ and $b\ge h+k+1-p$. If $\rho\ge1$, then $\la{\rho}\ge\rho$, so $\la{\rho}^{-a}\le\rho^{-a}\le\rho^{(\sigma-1)p+h-\sigma}$. If $\rho<1$, since $\sigma-(\sigma-1)p-h\ge0$, we have $\la{\rho}^{-a}\le1\le\rho^{(\sigma-1)p+h-\sigma}$. On the cone $\rho\le\tau+R_0$, hence $\tau+\rho+R\le2R(1+\tau)$. Combining with $b\ge h+k+1-p$ gives
\begin{equation*}
\begin{gathered}
(1+\tau)^{-b}\le(1+\tau)^{-(h+k+1-p)}\le(2R)^{h+k+1-p}(\tau+\rho+R)^{-(h+k+1-p)}\\
=(2R)^{h+k+1-p}(\tau+\rho+R)^{p-h-k-1}.
\end{gathered}
\end{equation*}
Multiplying the two estimates gives \eqref{eq:sph-coeff}.

Let $W(t,r)=r^{\sigma-1}(t+r+R)(t-r+R)^k$. On $t\ge0$, $0<r\le t+R_0$, define the weighted norm for the spherical harmonic construction by
\begin{equation}\label{eq:space-W}
 \norm{v}_{\cW_{q,k}}
 =\operatorname*{ess\,sup}_{t\ge0,\,0<r\le t+R_0}
   \norm{W(t,r)v(t,r\,\cdot)}_{W^{1,q}(\mathbb S^{d-1})}.
\end{equation}
On the same region define the zeroth-order norm
\begin{equation*}
 \norm{v}_{\cW^{(0)}_{q,k}}
 =\operatorname*{ess\,sup}_{t\ge0,\,0<r\le t+R_0}
   \norm{W(t,r)v(t,r\,\cdot)}_{L^q(\mathbb S^{d-1})}.
\end{equation*}
The iterates are uniformly bounded in $\cW_{q,k}$, and their differences are estimated in $\cW^{(0)}_{q,k}$.

\begin{proposition}[Source estimate in spherical harmonic norms]\label{prop:sph-source}
Suppose $v$ is real-valued and $\|v\|_{\cW_{q,k}}\le M$. For almost every $(\tau,\rho)$ in the propagation cone, the source satisfies
\begin{equation}\label{eq:sph-source}
\big\|\la{\rho}^{-a}(1+\tau)^{-b}|v(\tau,\rho\,\cdot)|^p\big\|_{W^{1,q'}(\mathbb S^{d-1})}
\le CM^p\frac{\rho^{h-\sigma}}{(\tau+\rho+R)^{h+k+1}(\tau-\rho+R)^{kp}} .
\end{equation}
\end{proposition}

\begin{proof}
By $\|v\|_{\cW_{q,k}}\le M$ and $W(t,r)=r^{\sigma-1}(t+r+R)(t-r+R)^k$,
\begin{equation}\label{eq:sph-v}
\|v(\tau,\rho\,\cdot)\|_{W^{1,q}}\le\frac{M\rho^{1-\sigma}}{(\tau+\rho+R)(\tau-\rho+R)^k} .
\end{equation}
Lemma \ref{lem:chain}, \eqref{eq:sph-v}, and the coefficient bound \eqref{eq:sph-coeff} give
\begin{equation*}
\begin{aligned}
\|\langle\rho\rangle^{-a}(1+\tau)^{-b}|v|^p\|_{W^{1,q'}}
&\le C C_R\rho^{(\sigma-1)p+h-\sigma}(\tau+\rho+R)^{p-h-k-1}M^p\frac{\rho^{(1-\sigma)p}}{(\tau+\rho+R)^p(\tau-\rho+R)^{kp}}\\
&\le CM^p\frac{\rho^{h-\sigma}}{(\tau+\rho+R)^{h+k+1}(\tau-\rho+R)^{kp}} ,
\end{aligned}
\end{equation*}
Here the exponent of $\rho$ is $(\sigma-1)p+h-\sigma+(1-\sigma)p=h-\sigma$, and that of $\tau+\rho+R$ is $p-h-k-1-p=-(h+k+1)$.
\end{proof}

\begin{proposition}[Duhamel estimate and zeroth-order difference estimate]\label{prop:sph-contraction}
Under the hypotheses of Proposition \ref{prop:sph-source}, summing \eqref{eq:kernel-convolution} over the spherical harmonic modes and using \eqref{eq:legendre-lp-operator} yield
\begin{equation}\label{eq:sph-T}
(\cN_{\mathrm{sph}}v)(t,r\,\cdot)=\frac{1}{\pi}\int_0^t\!\!\int_0^{\tau+R_0}\Big(\frac{\rho}{r}\Big)^{\sigma}\cA_{\mathbf{x}}\big[\la{\rho}^{-a}(1+\tau)^{-b}|v(\tau,\rho\,\cdot)|^p\big]\dd\rho\dd\tau ,
\quad \mathbf{x}=\frac{r^2+\rho^2-(t-\tau)^2}{2r\rho}.
\end{equation}
If $\|v\|_{\cW_{q,k}}\le M$, then
\begin{equation*}
\|\cN_{\mathrm{sph}}v\|_{\cW_{q,k}}\le CM^p ,
\end{equation*}
If $\|v_i\|_{\cW_{q,k}}\le M$ ($i=1,2$), then
\begin{equation}\label{eq:sph-T-diff}
\|\cN_{\mathrm{sph}}v_1-\cN_{\mathrm{sph}}v_2\|_{\cW^{(0)}_{q,k}}\le CM^{p-1}\|v_1-v_2\|_{\cW^{(0)}_{q,k}} .
\end{equation}
\end{proposition}

\begin{proof}
Set $F=\la{x}^{-a}(1+t)^{-b}|v|^p$. For fixed $(t,r)$, take the $W^{1,q}(\mathbb S^{d-1})$ norm in \eqref{eq:sph-T}. Minkowski's inequality ($q\ge1$) applied to the integral over $(\tau,\rho)$ yields
\begin{equation*}
\|\cN_{\mathrm{sph}}v(t,r\,\cdot)\|_{W^{1,q}(\mathbb S^{d-1})}
\le\frac{1}{\pi}\int_0^t\!\!\int_0^{\tau+R_0}\Big(\frac{\rho}{r}\Big)^{\sigma}\|\cA_{\mathbf{x}}F(\tau,\rho\,\cdot)\|_{W^{1,q}(\mathbb S^{d-1})}\dd\rho\dd\tau .
\end{equation*}
Applying \eqref{eq:legendre-lp-gain} with $j=1$ from Lemma \ref{lem:legendre-lp-gain} and using Proposition \ref{prop:sph-source} yield
\begin{equation*}
\|\cA_{\mathbf{x}}F(\tau,\rho\,\cdot)\|_{W^{1,q}}\le CM^p B_{\sigma,\mu}(\mathbf{x})\frac{\rho^{h-\sigma}}{(\tau+\rho+R)^{h+k+1}(\tau-\rho+R)^{kp}} .
\end{equation*}
Multiply by $W(t,r)$. Using $\rho^{\sigma}\cdot\rho^{h-\sigma}=\rho^h$ and $W(t,r)r^{-\sigma}=r^{-1}(t+r+R)(t-r+R)^k$ gives
\begin{equation}\label{eq:sph-target}
\begin{aligned}
\|\cN_{\mathrm{sph}}v\|_{\cW_{q,k}}
&\le CM^p\operatorname*{ess\,sup}_{t,r}W(t,r)r^{-\sigma}\int_0^t\!\!\int_0^{\tau+R_0}\frac{\rho^hB_{\sigma,\mu}(\mathbf{x})}{(\tau+\rho+R)^{h+k+1}(\tau-\rho+R)^{kp}}\dd\rho\dd\tau\\
&\le CM^p ,
\end{aligned}
\end{equation}
The last step uses Lemma \ref{lem:critical-kernel-beta}. Lemma \ref{lem:sph-params} gives $h>-1$ and $kp>1$. Since $(d-1)(p-1)<2$,
\begin{equation*}
 0<\mu=\frac{(d-1)(p-1)}{2(p+1)}<\frac{1}{p+1}<\min\limits\Big\{\frac{1}{2},\frac{1}{p}\Big\},\quad \frac{1}{p}<k .
\end{equation*}
This verifies the remaining hypotheses of the lemma.

For the difference, set $F_i=\la{\rho}^{-a}(1+\tau)^{-b}|v_i|^p$. By \eqref{eq:chain-diff}, \eqref{eq:sph-coeff}, and \eqref{eq:sph-v},
\begin{equation}\label{eq:sph-weak-source}
\begin{aligned}
&\|(F_1-F_2)(\tau,\rho\,\cdot)\|_{L^{q'}_\omega}\\
\le{}& CM^{p-1}\rho^{h-1}(\tau+\rho+R)^{-h-k}
                (\tau-\rho+R)^{-k(p-1)}\|(v_1-v_2)(\tau,\rho\,\cdot)\|_{L^q_\omega}\\
\le{}& CM^{p-1}\frac{\rho^{h-\sigma}\|v_1-v_2\|_{\cW^{(0)}_{q,k}}}
 {(\tau+\rho+R)^{h+k+1}(\tau-\rho+R)^{kp}} .
\end{aligned}
\end{equation}
The factor $W(\tau,\rho)^{-1}$ comes from the zeroth-order norm. Subtracting the two representations in \eqref{eq:sph-T} gives the angular operator applied to $F_1-F_2$. Combining \eqref{eq:legendre-lp-gain} with $j=0$ and \eqref{eq:sph-weak-source} yields
\begin{equation*}
\begin{aligned}
&W(t,r)\|(\cN_{\mathrm{sph}}v_1-\cN_{\mathrm{sph}}v_2)(t,r\,\cdot)\|_{L^q_\omega}\\
\le{}& CM^{p-1}\|v_1-v_2\|_{\cW^{(0)}_{q,k}}\frac{W(t,r)}{r^\sigma}
 \int_0^t\!\!\int_0^{\tau+R_0}
 \frac{\rho^h B_{\sigma,\mu}(\mathbf{x})}
 {(\tau+\rho+R)^{h+k+1}(\tau-\rho+R)^{kp}}\dd\rho\dd\tau\\
\le{}& CM^{p-1}\|v_1-v_2\|_{\cW^{(0)}_{q,k}} .
\end{aligned}
\end{equation*}
The last inequality follows from Lemma \ref{lem:critical-kernel-beta}. Taking the essential supremum over $(t,r)$ yields \eqref{eq:sph-T-diff}.
\end{proof}

\subsection{Nonlinear estimates in hyperbolic norms}\label{subsec:nonlin-hyp}
Substituting $u=e^{-\sigma\tau}v$ from \eqref{eq:hyperbolic-change} into \eqref{eq:problem} and using \eqref{eq:hd-box} yield the equation below for $t\ge0$. Extend the nonlinear source by zero for $t<0$.
\begin{equation}\label{eq:hyp-transformed}
\partial_\tau^2v-\Delta_{\mathbb H^d}v-\sigma^2v
=e^{[2-\sigma(p-1)]\tau}\mathbf 1_{\{t\ge0\}}\langle e^\tau\sinh z\rangle^{-a}(1+t)^{-b}|v|^p,
\quad t=e^\tau\cosh z-R .
\end{equation}
It follows from \eqref{eq:hyperbolic-general-coefficient} that the coefficient on the right-hand side is bounded in terms of $\varpi_{a,b}(\tau,z)=\langle e^\tau\sinh z\rangle^{-a}(\cosh z)^{-b}$.
\begin{equation*}
\mathbf 1_{\{t\ge0\}}e^{[2-\sigma(p-1)]\tau}\langle e^\tau\sinh z\rangle^{-a}(1+t)^{-b}
\le R^b e^{[2-\sigma(p-1)-b]\tau}\varpi_{a,b}(\tau,z).
\end{equation*}
Formula \eqref{eq:hyp-N} is the Duhamel integral of this source with zero initial data. Here $t=e^\eta\cosh z-R$, the propagator acts on the spatial variables, and \eqref{eq:mid-Phi} includes the free term. Set $A=\sqrt{-\Delta_{\mathbb H^d}-\sigma^2}$, so that $\cS_d(0)=0$ and $\p_h\cS_d(h)=\cos(hA)$. For a smooth compactly supported source $H$, differentiating $\int_0^\tau\cS_d(\tau-\eta)H(\eta)\dd\eta$ twice in $\tau$ gives boundary terms $0$ and $H(\tau)$, respectively. Thus the integral solves the transformed equation with zero initial displacement and velocity. For $H\in L^1_{\rm loc}([0,\infty);L^{q'}(\mathbb H^d))$, pass to the limit by moving the propagator onto smooth compactly supported spatial test functions. On finite time intervals, finite propagation gives a common compact support, and the images under $\cS_d(h)$ and $\cos(hA)$ of each test function are uniformly bounded in $L^q$. As $\tau\downarrow0$, the pairings of the solution and its first time derivative with a test function are bounded by $C\int_0^\tau\|H(\eta)\|_{L^{q'}}\dd\eta$ and hence tend to zero.

This subsection establishes the estimates needed for Theorem \ref{thm:hyperbolic-criterion}. Write $q'=\frac{q}{q-1}$ and $\theta=1-\frac{p+1}{q}$. Take $m=\frac{1}{\theta}$ for $\theta>0$ and $m=\infty$ for $\theta=0$. Set $\kappa=\min\limits\{a,d\theta\}$ and assume
\begin{equation}\label{eq:hyp-params}
p+1\le q\le\frac{2(d+1)}{d-1},\quad \theta\ge0,\quad
\theta<\frac{a+b}{d-1}\ \text{if}\ \theta>0 .
\end{equation}

\begin{proposition}[Source estimate on hyperbolic space]\label{prop:hyp-source}
Assume \eqref{eq:hyp-params}, $v(\tau)\in L^q(\mathbb H^d)$, and $u=e^{-\sigma\tau}v$. On the part of the slice with $t=e^\tau\cosh z-R\ge0$, set $F_+(\tau,z,\omega)=e^{(\sigma+2)\tau}\la{x}^{-a}(1+t)^{-b}|u|^p$, and set $F_+=0$ where $t<0$. Then for $\tau\ge0$,
\begin{equation}\label{eq:hyp-source}
\|F_+(\tau)\|_{L^{q'}(\mathbb H^d)}
\le C(1+\tau)^\theta e^{[2-\sigma(p-1)-b-\kappa]\tau}\|v(\tau)\|_{L^q(\mathbb H^d)}^p .
\end{equation}
\end{proposition}

\begin{proof}
Fix $\tau$. On $t\ge0$, substituting $u=e^{-\sigma\tau}v$ yields
\begin{equation}\label{eq:hyp-factor}
e^{(\sigma+2)\tau}|u|^p=e^{(\sigma+2)\tau}e^{-\sigma p\tau}|v|^p=e^{[2-\sigma(p-1)]\tau}|v|^p .
\end{equation}
If $\theta=0$, then $q=p+1$ and $q'=\frac{q}{p}$. By $|\varpi_{a,b}|\le1$ and Hölder's inequality,
\begin{equation}\label{eq:hyp-source-theta0}
\|\varpi_{a,b}|v|^p\|_{L^{q'}}\le\|\,|v|^p\|_{L^{\frac{q}{p}}}=\|v\|_{L^q}^p .
\end{equation}
If $\theta>0$, then $m=\frac{1}{\theta}>1$ and
\begin{equation}\label{eq:hyp-holder-split}
\frac{1}{q'}=\frac{1}{m}+\frac{p}{q} .
\end{equation}
Hölder's inequality and Lemma \ref{lem:hyperbolic-coefficient}, whose condition $(a+b)m>d-1$ is exactly $\theta<\frac{a+b}{d-1}$, give
\begin{equation}\label{eq:hyp-source-general}
\|\varpi_{a,b}|v|^p\|_{L^{q'}(\mathbb H^d)}
\le\|\varpi_{a,b}\|_{L^m(\mathbb H^d)}\|v\|_{L^q(\mathbb H^d)}^p
\le C(1+\tau)^\theta e^{-\kappa\tau}\|v\|^p_{L^q},
\end{equation}
If $\theta>0$, then $\frac{1}{m}=\theta$ and $\min\limits\{a,\frac{d}{m}\}=\kappa$. Substitute \eqref{eq:hyperbolic-general-coefficient} into \eqref{eq:hyp-factor}. Applying \eqref{eq:hyp-source-theta0} or \eqref{eq:hyp-source-general} then yields \eqref{eq:hyp-source}.
\end{proof}

\begin{proposition}[Duhamel and contraction estimates in hyperbolic norms]\label{prop:hyp-contraction}
Under \eqref{eq:hyp-params}, write
\begin{equation*}
A=2-b-\kappa-(p-1)\Big(\frac{d-1}{2}+\mu\Big),\quad \mu=(d-1)\Big(\frac{1}{2}-\frac{1}{q}\Big).
\end{equation*}
If $A<0$, then for
\begin{equation}\label{eq:hyp-N}
(\cN v)(\tau)=\int_0^\tau\cS_d(\tau-\eta)\big[e^{(\sigma+2)\eta}\mathbf 1_{\{t\ge0\}}\la{x}^{-a}(1+t)^{-b}|u|^p\big](\eta)\dd\eta,
\end{equation}
we have
\begin{equation}\label{eq:hyp-N-bound}
\|\cN v\|_{\cX_q}\le C\|v\|_{\cX_q}^p,\quad
\|\cN v-\cN w\|_{\cX_q}\le C\big(\|v\|_{\cX_q}+\|w\|_{\cX_q}\big)^{p-1}\|v-w\|_{\cX_q} .
\end{equation}
\end{proposition}

\begin{proof}
By \eqref{eq:hyperbolic-propagator} in Lemma \ref{lem:hyperbolic-propagator}, for $\tau>\eta$,
\begin{equation*}
\|\cS_d(\tau-\eta)F(\eta)\|_{L^q(\mathbb H^d)}
\le C\frac{(1+\tau-\eta)^{\frac{2}{q}}}{(\sinh(\tau-\eta))^\mu}\|F(\eta)\|_{L^{q'}(\mathbb H^d)} .
\end{equation*}
Substitute \eqref{eq:hyp-source} and multiply by $(1+\tau)^{-\frac{2}{q}}e^{\mu\tau}$. Using $\|v(\eta)\|^p_{L^q}\le\|v\|^p_{\cX_q}(1+\eta)^{\frac{2p}{q}}e^{-\mu p\eta}$ yields
\begin{equation*}
\begin{aligned}
&(1+\tau)^{-\frac{2}{q}}e^{\mu\tau}\|\cN v(\tau)\|_{L^q(\mathbb H^d)}\\
\le{}& C\|v\|_{\cX_q}^p\int_0^\tau
\Big(\frac{1+\tau-\eta}{1+\tau}\Big)^{\frac{2}{q}}
\Big(\frac{e^{\tau-\eta}}{\sinh(\tau-\eta)}\Big)^\mu
(1+\eta)^{\theta+\frac{2p}{q}}e^{A\eta}\dd\eta ,
\end{aligned}
\end{equation*}
For $\tau-\eta\ge1$, using $\sinh h=\frac{e^h-e^{-h}}{2}$ gives
\begin{equation*}
\Big(\frac{e^{\tau-\eta}}{\sinh(\tau-\eta)}\Big)^\mu
=\Big(\frac{2}{1-e^{-2(\tau-\eta)}}\Big)^\mu
\le\Big(\frac{2}{1-e^{-2}}\Big)^\mu\le C
\end{equation*}
The last step uses $0<\mu<1$. Also, $e^{\mu\tau}(\sinh(\tau-\eta))^{-\mu}\le Ce^{\mu\eta}$. Thus
\begin{equation*}
\mu+\big[2-\sigma(p-1)-b-\kappa\big]-\mu p
=2-b-\kappa-(p-1)\Big(\frac{d-1}{2}+\mu\Big)=A .
\end{equation*}
Split the time integral into $\tau-\eta\le1$ and $\tau-\eta\ge1$. For the first part, $(\frac{e^{\tau-\eta}}{\sinh(\tau-\eta)})^\mu\le C(\tau-\eta)^{-\mu}$ and $\mu<1$ yield
\begin{equation*}
\int_{\max\limits(0,\tau-1)}^{\tau}(\tau-\eta)^{-\mu}(1+\eta)^{\theta+\frac{2p}{q}}e^{A\eta}\dd\eta\le C(1+\tau)^{\theta+\frac{2p}{q}}e^{A\tau},
\end{equation*}
On the second part, $(\frac{e^{\tau-\eta}}{\sinh(\tau-\eta)})^\mu\le C$ and $A<0$ give
\begin{equation*}
\int_0^{\max\limits(0,\tau-1)}(1+\eta)^{\theta+\frac{2p}{q}}e^{A\eta}\dd\eta\le C .
\end{equation*}
The two bounds are uniform in $\tau$ and give the first estimate in \eqref{eq:hyp-N-bound}. For the difference estimate, use
\begin{equation*}
\big\||v|^p-|w|^p\big\|_{L^{\frac{q}{p}}(\mathbb H^d)}
\le C\big(\|v\|_{L^q}^{p-1}+\|w\|_{L^q}^{p-1}\big)\|v-w\|_{L^q}
\end{equation*}
together with \eqref{eq:hyp-holder-split}. The same H\"older exponents and the same time integral give the second estimate.
\end{proof}

\section{Space-time estimates in the superconformal range}\label{sec:super-est}
We treat $p_{\mathrm{conf}}<p\le p_d$ by integer-order space-time estimates. For higher exponents, we use a spatial weight multiplier estimate and fractional derivative estimates for $|u|^p$. Section \ref{subsec:super-fix} specifies which estimate applies in each range of dimension and exponent.

\subsection{Iteration in integer-order space-time norms}\label{subsec:integer-spacetime}
In $L^q_tL^r_x$, the spatial $L^r$ norm is taken before the temporal $L^q$ norm. We write $L^q_{t,x}$ for the $L^q$ norm with respect to product measure. If no time interval is specified, the norm is taken on the interval under consideration.
Set $q_* =\frac{2(d+1)}{d-1}$ and $q_*'=\frac{2(d+1)}{d+3}$. The estimate of Keel and Tao \cite[Corollary~1.3, p.~958]{KeelTao1998} holds on $[0,T]$ with a constant independent of $T$. Letting $T\to\infty$ yields the estimate on $[0,\infty)$.
\begin{equation}\label{eq:conformal-linear-forcing}
\norm{v}_{L^{q_*}_{t,x}}
\le C\big(\norm{v(0)}_{\dot H^{\frac{1}{2}}_x}
+\norm{v_t(0)}_{\dot H^{-\frac{1}{2}}_x}
+\norm{\square v}_{L^{q_*'}_{t,x}}\big).
\end{equation}
The following estimate retains the initial traces produced by time differentiation.

\begin{lemma}[Integer-order inhomogeneous estimate on the time half-space]\label{lem:integer-spacetime-linear}
Let $d\ge4$, $q_* =\frac{2(d+1)}{d-1}$, and $q_*'=\frac{2(d+1)}{d+3}$, and let $k\ge0$ be an integer. Write $I=[0,\infty)$ and let $\cT$ be the zero-data Duhamel operator in the original variables. Then
\begin{equation}\label{eq:integer-spacetime-linear}
\norm{\cT H}_{W^{k,q_*}(I\times\R^d)}
\le C_{d,k}\norm{H}_{W^{k,q_*'}(I\times\R^d)}.
\end{equation}
The source and its time derivatives may be nonzero at $t=0$.
\end{lemma}

\begin{proof}
For $k=0$, this is \eqref{eq:conformal-linear-forcing} with zero initial data. For $k\ge1$, we first estimate the initial traces. Set $r_0=\frac{2d}{d+1}$. For $h$ smooth and compactly supported on the closed time half-space,
\begin{equation*}
\begin{aligned}
\norm{h(0)}_{L^{r_0}(\R^d)}^{r_0}
&\le r_0\int_0^\infty\int_{\R^d}|h|^{r_0-1}|\p_t h|\dd x\dd t\\
&\le r_0\norm{\p_t h}_{L^{q_*'}_{t,x}}
\norm{h}_{L^2_{t,x}}^{r_0-1}
\le C\norm{h}_{W^{1,q_*'}_{t,x}}^{r_0}.
\end{aligned}
\end{equation*}
The last step uses $(r_0-1)q_*=2$ and the Sobolev embedding $W^{1,q_*'}\subset L^2$ in dimension $d+1$, applied after even extension to all of space-time. Applying the dual homogeneous Sobolev embedding $L^{\frac{2d}{d+1}}(\R^d)\subset\dot H^{-\frac{1}{2}}(\R^d)$ yields
\begin{equation}\label{eq:integer-spacetime-trace}
\norm{h(0)}_{\dot H^{-\frac{1}{2}}(\R^d)}
\le C\norm{h}_{W^{1,q_*'}(I\times\R^d)}.
\end{equation}

First let $H$ be smooth and compactly supported up to the boundary and set $w=\cT H$ and $J_j=\p_t^jw(0)$. The equation gives
\begin{equation}\label{eq:integer-spacetime-initial-jets}
J_0=J_1=0,\quad
J_j=\sum_{\ell=0}^{\lfloor\frac{j-2}{2}\rfloor}
\Delta^\ell\p_t^{j-2-2\ell}H(0),\quad j\ge2.
\end{equation}
Let $\eta$ be a spatial multi-index and $j\ge0$ an integer with $|\eta|+j\le k$. Apply \eqref{eq:conformal-linear-forcing} to $\p_x^\eta\p_t^jw$ with initial data $\p_x^\eta J_j$, $\p_x^\eta J_{j+1}$. By \eqref{eq:integer-spacetime-initial-jets}, each initial velocity term is a trace of a source derivative of total order at most $k-1$. One additional spatial differentiation controls the $\dot H^{\frac{1}{2}}$ norm of the initial displacement by $\dot H^{-\frac{1}{2}}$ norms, again with total order at most $k-1$. Applying \eqref{eq:integer-spacetime-trace} yields
\begin{equation*}
\begin{aligned}
\norm{\p_x^\eta\p_t^jw}_{L^{q_*}_{t,x}}
&\le C\big(\norm{\p_x^\eta J_j}_{\dot H^{\frac{1}{2}}_x}
+\norm{\p_x^\eta J_{j+1}}_{\dot H^{-\frac{1}{2}}_x}
+\norm{\p_x^\eta\p_t^jH}_{L^{q_*'}_{t,x}}\big)\\
&\le C_{d,k}\norm{H}_{W^{k,q_*'}_{t,x}}.
\end{aligned}
\end{equation*}
Summing over $|\eta|+j\le k$ yields \eqref{eq:integer-spacetime-linear}. For a general source, approximate in $W^{k,q_*'}$ by smooth compactly supported functions on the closed time half-space. The zeroth-order limit is the original Duhamel term with zero initial data, and the derivative limits agree with its distributional derivatives.
\end{proof}

\begin{theorem}[Global existence in integer-order space-time norms]\label{thm:integer-spacetime-global}
Let $d\ge4$, $a,b\ge0$, and $p\ge\frac{d+3}{d-1}$, and let $f,g\in C_0^\infty(\R^d)$ be real-valued. Suppose there is an integer $k\ge1$ such that
\begin{equation}\label{eq:integer-spacetime-range}
k\ge\frac{d-1}{2}-\frac{2}{p-1},\quad
\text{$p\ge k$ or $p$ is a positive even integer}.
\end{equation}
For fixed $k$, the range of exponents is
\begin{equation*}
p\ge p_{\mathrm{conf}},\quad
\begin{cases}
p\le 1+\frac{4}{d-1-2k},&2k<d-1,\\
\text{no additional upper bound},&2k\ge d-1,
\end{cases}
\quad
\text{$p\ge k$ or $p$ is a positive even integer}.
\end{equation*}
In particular, $k=1$ gives $p_{\mathrm{conf}}\le p\le p_d$. For each $d\ge4$ and every
positive even integer $p$ with $p\ge p_{\mathrm{conf}}$, one may choose $k$ sufficiently large.
Then sufficiently small data yield a global energy solution with finite propagation speed, and
\begin{equation}\label{eq:integer-spacetime-global-bound}
\norm{u}_{W^{k,q_*}([0,\infty)\times\R^d)}\le C\varepsilon,
\quad q_* =\frac{2(d+1)}{d-1}.
\end{equation}
Uniqueness holds among energy solutions with finite propagation speed that satisfy the Duhamel formula and belong to $W^{k,q_*}([0,T]\times\R^d)$ for each $T<\infty$.
\end{theorem}

\begin{proof}
Write $I=[0,\infty)$ and $\mathcal Z_k=W^{k,q_*}(I\times\R^d)$, with the weak-derivative norm
\begin{equation*}
 \norm{u}_{\mathcal Z_k}
 =\sum_{\substack{j\in\mathbb N_0,\ \eta\in\mathbb N_0^d\\j+|\eta|\le k}}
   \norm{\p_t^j\p_x^\eta u}_{L^{q_*}(I\times\R^d)}.
\end{equation*}
Let $r_p=\frac{(d+1)(p-1)}{2}$. Condition \eqref{eq:integer-spacetime-range} and $p\ge p_{\mathrm{conf}}$ ensure the Sobolev embedding
\begin{equation}\label{eq:integer-spacetime-embedding}
\norm{v}_{L^{r_p}_{t,x}}\le C\norm{v}_{\mathcal Z_k},\quad
\frac{1}{q_*'}=\frac{p-1}{r_p}+\frac{1}{q_*}.
\end{equation}
If $k<\frac{d-1}{2}$, the required inequality is $r_p\le\frac{2(d+1)}{d-1-2k}$. If $k\ge\frac{d-1}{2}$, the embedding holds for any required finite $r_p\ge q_*$. The half-space embedding follows by reflection. For $t<0$, use the finite linear combination $\sum_{i=1}^{k+1}c_i v(-i\,t,x)$, choosing $\sum_i c_i(-i)^j=1$ for $0\le j\le k-1$. This finite Vandermonde system has a solution. The boundary traces of the derivatives match, so the extension is bounded in both $W^{k,q_*}$ and $L^{r_p}$.

We now estimate the derivatives of the nonlinearity. Take $1\le j\le k$, $1\le m\le j$, and space-time multi-indices $\eta_i$ with $|\eta_i|\ge1$ and $\sum_{i=1}^m|\eta_i|=j$. The integer-order interpolation inequalities in \cite[(2.2)--(2.3)]{Nirenberg1959} give
\begin{equation*}
\norm{\p^{\eta_i}v}_{L^{r_i}_{t,x}}
\le C\norm{v}_{L^{r_p}_{t,x}}^{1-\frac{|\eta_i|}{j}}
\norm{v}_{W^{j,q_*}_{t,x}}^{\frac{|\eta_i|}{j}},\quad
\frac{1}{r_i}=\frac{1-\frac{|\eta_i|}{j}}{r_p}
+\frac{|\eta_i|}{jq_*}.
\end{equation*}
If $p\ge k$, each nonzero term in the chain rule is bounded by $C|v|^{p-m}\prod_i|\p^{\eta_i}v|$. Since
\begin{equation*}
\frac{p-m}{r_p}+\sum_{i=1}^m\frac{1}{r_i}
=\frac{p-1}{r_p}+\frac{1}{q_*}=\frac{1}{q_*'},
\end{equation*}
Hölder's inequality bounds its $L^{q_*'}$ norm by $C\norm{v}_{L^{r_p}}^{p-1}\norm{v}_{W^{j,q_*}}$. For positive even integers $p$, the nonlinearity $|v|^p=v^p$ is polynomial. Even if $k>p$, only terms with $m\le p$ occur, and the same bound applies.

If $p=k$ is an odd integer, the highest-order chain rule is understood in the weak sense. More generally, choose a smooth cutoff $\chi$ equal to $0$ for $|s|\le1$ and $1$ for $|s|\ge2$, and approximate $|s|^p$ by $\chi(\frac{s}{\delta})|s|^p$. For $0\le m\le k\le p$, its $m$th derivative is uniformly bounded by $C|s|^{p-m}$. The preceding estimates are independent of $\delta$, so weak compactness and zeroth-order convergence give the weak derivative estimate for the nonlinearity. For general $v\in\mathcal Z_k$, use smooth approximation after extension.

The coefficient and its space-time derivatives up to order $k$ are bounded. Applying the Leibniz rule and the zeroth-order H\"older estimate gives
\begin{equation}\label{eq:integer-spacetime-nonlinearity}
\norm{\la{x}^{-a}(1+t)^{-b}|v|^p}_{W^{k,q_*'}_{t,x}}
\le C\norm{v}_{L^{r_p}_{t,x}}^{p-1}\norm{v}_{\mathcal Z_k}
\le C\norm{v}_{\mathcal Z_k}^p.
\end{equation}

In \eqref{eq:first-derivative-iteration}, the smooth compactly supported data control the $\mathcal Z_k$ norm of the free wave. Combining Lemma \ref{lem:integer-spacetime-linear} with \eqref{eq:integer-spacetime-nonlinearity} gives
\begin{equation*}
\norm{u_{n+1}}_{\mathcal Z_k}
\le C_0\varepsilon+C_1\norm{u_n}_{\mathcal Z_k}^p.
\end{equation*}
For sufficiently small $\varepsilon$, one obtains $\sup\limits_n\norm{u_n}_{\mathcal Z_k}\le C\varepsilon$. To prove convergence in $L^{q_*}_{t,x}$, combine \eqref{eq:conformal-linear-forcing} and \eqref{eq:integer-spacetime-embedding} with the pointwise difference inequality.
\begin{equation*}
\begin{aligned}
\norm{u_{n+1}-u_n}_{L^{q_*}_{t,x}}
&\le C\big(\norm{u_n}_{L^{r_p}_{t,x}}^{p-1}
+\norm{u_{n-1}}_{L^{r_p}_{t,x}}^{p-1}\big)
\norm{u_n-u_{n-1}}_{L^{q_*}_{t,x}}\\
&\le\frac{1}{2}\norm{u_n-u_{n-1}}_{L^{q_*}_{t,x}}.
\end{aligned}
\end{equation*}
The iteration is therefore contractive in the zeroth-order norm. Weak compactness in $W^{k,q_*}$ yields \eqref{eq:integer-spacetime-global-bound} for the limit. The same difference estimate gives convergence of the sources in $L^{q_*'}$, so the limit satisfies the original Duhamel formula and attains the prescribed initial data. The iterates preserve finite propagation.

To recover energy regularity for $p\le\frac{d+1}{d-3}$, combine $\mathcal Z_k\subset W^{1,q_*}$ with the first-order Sobolev embedding to obtain $u\in L^{2p}_{t,x}$. For $p>\frac{d+1}{d-3}$, we have $q_*<2p<r_p$, so the same conclusion follows by interpolating the zeroth-order norm with \eqref{eq:integer-spacetime-embedding}. Thus the nonlinearity lies in $L^2_{t,x}$ and hence in $L^1_tL^2_x$ on finite intervals. The linear energy estimate yields $C H^1\cap C^1L^2$.
Let $u,w$ be two solutions in the stated class with identical data. Fix $T<\infty$. Applying \eqref{eq:integer-spacetime-embedding} after Sobolev extension across the endpoints of $[0,T]$ yields $u,w\in L^{r_p}([0,T]\times\R^d)$.

Since $r_p<\infty$, absolute continuity of the integral gives a finite partition $0=t_0<\cdots<t_N=T$ such that on each $J=[t_i,t_{i+1}]$,
\begin{equation*}
 C\big(\norm{u}_{L^{r_p}(J\times\R^d)}^{p-1}+\norm{w}_{L^{r_p}(J\times\R^d)}^{p-1}\big)\le\frac{1}{2} ,
\end{equation*}
Here $C$ is the product of the constants in the linear and difference estimates below. For real $z,y$,
\begin{equation*}
 \abs{|z|^p-|y|^p}\le p(|z|^{p-1}+|y|^{p-1})|z-y|,
 \quad p>1 .
\end{equation*}
If the solutions have the same energy data at $t_i$, their difference satisfies the Duhamel formula with zero data on $J$. Apply the time-translated zeroth-order estimate \eqref{eq:conformal-linear-forcing}, then use H\"older's inequality to obtain
\begin{equation*}
\begin{aligned}
 \norm{u-w}_{L^{q_*}(J\times\R^d)}
 &\le C\norm{|u|^p-|w|^p}_{L^{q_*'}(J\times\R^d)}\\
 &\le C\big(\norm{u}_{L^{r_p}(J\times\R^d)}^{p-1}
           +\norm{w}_{L^{r_p}(J\times\R^d)}^{p-1}\big)
       \norm{u-w}_{L^{q_*}(J\times\R^d)}
 \le \frac{1}{2}\norm{u-w}_{L^{q_*}(J\times\R^d)} .
\end{aligned}
\end{equation*}
Hence $u=w$ on $J$. By energy continuity, the data at $t_{i+1}$ agree. Induction starting at $t_0=0$ proves uniqueness.
\end{proof}

\subsection{Spatial weight multipliers and global existence in Besov spaces}\label{subsec:besov-weighted}

We use the linear estimates and fractional chain rule of Shao and Wang \cite{ShaoWang2025}. To handle the spatial weight, we prove a multiplier estimate and use it in an iteration that yields finite propagation and energy regularity. Denote by $\dot B^s_{m,2}(\R^d)$ the homogeneous Besov space with the realization used in their appendix. The embedding $\dot B^0_{m,2}\subset L^m$ holds for $2\le m<\infty$.
For $1<m<\infty$, let $\dot\Delta_j$ denote the homogeneous Littlewood--Paley blocks and define
\begin{equation*}
 \norm{h}_{\dot B^\beta_{m,2}(\R^d)}
 =\bigg(\sum_{j\in\mathbb Z}2^{2j\beta}
         \norm{\dot\Delta_j h}_{L^m(\R^d)}^2\bigg)^{\frac{1}{2}}.
\end{equation*}

\begin{lemma}[Homogeneous Besov multiplier estimate for the spatial weight]\label{lem:spatial-besov-multiplier}
Let $4\le d\le10$, $a\ge0$, $1<m<\infty$, and $0<s<\frac{d}{m}$. Then
\begin{equation}\label{eq:spatial-besov-multiplier}
\norm{\la{x}^{-a}h}_{\dot B^s_{m,2}(\R^d)}
\le C_{d,a,m,s}\norm{h}_{\dot B^s_{m,2}(\R^d)}.
\end{equation}
\end{lemma}

\begin{proof}
The case $a=0$ is immediate. For $a>0$, take a smooth radial partition $1=\sum_{j\ge0}\psi_j$, where $\psi_0$ is supported in a fixed ball and $\psi_j$, for $j\ge1$, is supported where $|x|\sim2^j$. Decompose the weight as
\begin{equation*}
\la{x}^{-a}=\sum_{j\ge0}A_j(x),\quad
A_j(x)=\la{x}^{-a}\psi_j(x).
\end{equation*}
For $j\ge1$, let $f_j(x)=2^{aj}A_j(2^jx)$ and choose the radial decomposition so that $\psi_j(x)=\psi(2^{-j}x)$, with $\psi$ supported in a fixed annulus. Then
\begin{equation*}
 f_j(x)=(2^{-2j}+|x|^2)^{-\frac{a}{2}}\psi(x).
\end{equation*}
On the support of $\psi$, $2^{-2j}+|x|^2$ has a uniform positive lower bound. By the Leibniz rule and the finite measure of the support, for every integer $M\ge1$,
\begin{equation*}
 \norm{f_j}_{L^1}+\sum_{|\alpha|=M}\norm{\p_x^\alpha f_j}_{L^m}\le C_M .
\end{equation*}
The constant is independent of $j$. The smooth compactly supported function $A_0$ satisfies estimates of the same form.

Write $\dot\Delta_k f=K_k*f$, where $K_k(y)=2^{kd}K(2^ky)$ and $K$ is the inverse Fourier transform of a smooth annular cutoff. At low frequencies $k\le0$, Young's inequality and the scaling of the kernel give
\begin{equation*}
 2^{k\frac{d}{m}}\norm{\dot\Delta_k f_j}_{L^m}
 \le 2^{k\frac{d}{m}}\norm{K_k}_{L^m}\norm{f_j}_{L^1}
 \le C2^{kd}\norm{f_j}_{L^1}.
\end{equation*}

At high frequencies $k>0$, choose an integer $M>\frac{d}{m}$. Since $\widehat K_k$ vanishes near the origin, we have $\int_{\R^d} y^\alpha K_k(y)\dd y=0$ for $|\alpha|<M$. These vanishing moments allow us to subtract the Taylor polynomial of order $M-1$ in $y$ for $f_j(x-y)$ about $y=0$. Denote the remainder by $R_{j,M}(x,y)$. Taylor's formula with integral remainder yields
\begin{equation*}
 R_{j,M}(x,y)=\frac{1}{(M-1)!}\int_0^1
 (1-\theta)^{M-1}(-y\cdot\nabla_x)^M f_j(x-\theta y)\dd\theta.
\end{equation*}
Expanding the directional derivative and using translation invariance of the $L^m$ norm yield
\begin{equation*}
 \norm{R_{j,M}(\cdot,y)}_{L^m}
 \le C_M |y|^M\sum_{|\alpha|=M}\norm{\p_x^\alpha f_j}_{L^m}.
\end{equation*}
Using the vanishing moments of the kernel, applying Minkowski's inequality, and changing variables to $z=2^ky$ yield
\begin{equation*}
\begin{aligned}
 2^{k\frac{d}{m}}\norm{\dot\Delta_k f_j}_{L^m}
 &\le 2^{k\frac{d}{m}}\int_{\R^d}|K_k(y)|\norm{R_{j,M}(\cdot,y)}_{L^m}\dd y\\
 &\le C_M2^{-k(M-\frac{d}{m})}\sum_{|\alpha|=M}\norm{\p_x^\alpha f_j}_{L^m}.
\end{aligned}
\end{equation*}
Taking the supremum over $k\in\Z$ yields $\norm{f_j}_{\dot B^{\frac{d}{m}}_{m,\infty}}\le C$. The same argument gives $\norm{A_0}_{\dot B^{\frac{d}{m}}_{m,\infty}}<\infty$. By dyadic scale invariance of the norm and $A_j(x)=2^{-aj}f_j(2^{-j}x)$, one obtains
\begin{equation*}
 \norm{A_j}_{\dot B^{\frac{d}{m}}_{m,\infty}(\R^d)}\le C2^{-aj}\quad(j\ge1).
\end{equation*}
Let $v(x)=\la{x}^{-a}$ and $v_J=\sum_{j=0}^J A_j$. Since $\norm{A_j}_{L^\infty}\le C2^{-aj}$ for $j\ge1$ and $a>0$, we have $v_J\to v$ in $L^\infty$. For each fixed $k$, $K_k\in L^1$ gives uniform convergence $\dot\Delta_k v_J\to\dot\Delta_k v$. Fatou's lemma and the triangle inequality for finite sums yield
\begin{equation*}
 2^{k\frac{d}{m}}\norm{\dot\Delta_k v}_{L^m}
 \le \liminf\limits_{J\to\infty}2^{k\frac{d}{m}}\norm{\dot\Delta_k v_J}_{L^m}
 \le \norm{A_0}_{\dot B^{\frac{d}{m}}_{m,\infty}}+C\sum_{j\ge1}2^{-aj}.
\end{equation*}
The bound is uniform in $k$. Taking the supremum over $k\in\Z$ yields finiteness of the homogeneous Besov seminorm.

We next verify the low-frequency condition in \cite[Definition~4.1]{ShaoWang2025}. Choose $\chi\in C_0^\infty(\R^d)$ equal to $1$ near the origin and set $\Phi=\mathcal F^{-1}\chi$ and $\Phi_\lambda(x)=\lambda^{-d}\Phi(\frac{x}{\lambda})$. For any $1<\ell<\infty$ and $w\in L^\ell$, Young's inequality and kernel scaling give
\begin{equation*}
 \norm{\Phi_\lambda*w}_{L^\infty}
 \le \norm{\Phi_\lambda}_{L^{\ell'}}\norm{w}_{L^\ell}
 =\lambda^{-\frac{d}{\ell}}\norm{\Phi}_{L^{\ell'}}\norm{w}_{L^\ell}
 \longrightarrow0\quad(\lambda\to\infty),\quad \frac{1}{\ell}+\frac{1}{\ell'}=1 .
\end{equation*}
Choose a finite $\rho>\max\limits\{1,\frac{d}{a}\}$. Since $a\rho>d$, polar integration gives
$\norm{v}_{L^\rho}^\rho\le C_d(1+\int_1^\infty r^{d-1-a\rho}\dd r)<\infty$.
Setting $w=v$ in the convolution estimate gives $v\in\mathcal S'_h$. Combining this inclusion with the frequency block bounds yields $v\in L^\infty\cap\dot B^{\frac{d}{m}}_{m,\infty}$.

The product $vh$ also satisfies the low-frequency condition. For $h\in\dot B^s_{m,2}$, split the homogeneous decomposition into $k\le0$ and $k>0$ to write $h=h_{\mathrm{lo}}+h_{\mathrm{hi}}$. The identity holds in $\mathcal S'$ since $h\in\mathcal S'_h$. By Bernstein's inequality and Cauchy--Schwarz,
\begin{equation*}
\begin{aligned}
 \sum_{k\le0}\norm{\dot\Delta_k h}_{L^\infty}
 &\le C\bigg(\sum_{k\le0}2^{2k(\frac{d}{m}-s)}\bigg)^{\frac{1}{2}}\norm{h}_{\dot B^s_{m,2}},\\
 \sum_{k>0}\norm{\dot\Delta_k h}_{L^m}
 &\le \bigg(\sum_{k>0}2^{-2ks}\bigg)^{\frac{1}{2}}\norm{h}_{\dot B^s_{m,2}} .
\end{aligned}
\end{equation*}
Since $0<s<\frac{d}{m}$, both series converge and give $h_{\mathrm{lo}}\in L^\infty$ and $h_{\mathrm{hi}}\in L^m$. Thus $vh_{\mathrm{lo}}\in L^\rho$ and $vh_{\mathrm{hi}}\in L^m$. Applying the convolution estimate to each term yields $vh\in\mathcal S'_h$.
We now apply the product estimate in \cite[Lemma~2.10]{ShaoWang2025},
\begin{equation*}
\norm{vh}_{\dot B^s_{m,2}}
\le C\big(\norm{v}_{L^\infty}+\norm{v}_{\dot B^{\frac{d}{m}}_{m,\infty}}\big)
\norm{h}_{\dot B^s_{m,2}},\quad 0<s<\frac{d}{m},
\end{equation*}
and obtain \eqref{eq:spatial-besov-multiplier}. Since $(1+t)^{-b}\le1$, the same bound holds in the corresponding mixed space-time source norm after multiplication by the temporal weight.
\end{proof}

\begin{theorem}[Fractional estimates and global existence]\label{thm:besov-weighted-global}
Let $4\le d\le10$ and $a,b\ge0$, and let $f,g\in C_0^\infty(\R^d)$ be real-valued. Write
\begin{equation}\label{eq:besov-weighted-range}
s_c=\frac{d}{2}-\frac{2}{p-1},\quad
\overline s_0=\frac{1}{2}+\frac{d-3}{2\max\limits\{d-1-p,d-3\}},\quad
p>\frac{d+1}{d-3},\quad p>s_c-\overline s_0.
\end{equation}
Simplifying the last inequality separately in the two ranges of $p$ gives the equivalent range
\begin{equation}\label{eq:besov-weighted-piecewise-range}
\begin{cases}
p>p_d,&4\le d\le9,\\
\frac{11}{7}<p<2\ \text{or}\ p>3,&d=10.
\end{cases}
\end{equation}
Then sufficiently small data yield a global energy solution with finite propagation speed. Set
\begin{equation}\label{eq:besov-weighted-qr}
q=\begin{cases}
p,&p\ge2,\\
\frac{2(d-1-p)}{d-3},&1<p<2,
\end{cases}
\quad \frac{1}{r}=\frac{1}{d}\bigg(\frac{2}{p-1}-\frac{1}{q}\bigg).
\end{equation}
The solution satisfies $\norm{u}_{L^q([0,\infty);L^r(\R^d))}\le C\varepsilon$. Uniqueness holds among energy solutions with finite propagation speed that satisfy the Duhamel formula and belong to $L^q([0,T];L^r(\R^d))$ for each $T<\infty$.
\end{theorem}

\begin{proof}
To verify \eqref{eq:besov-weighted-piecewise-range}, first take $p\ge2$. Then $\overline s_0=1$ and
\begin{equation*}
p-s_c+\overline s_0=\frac{2p^2-dp+d+2}{2(p-1)}.
\end{equation*}
For $d\le9$, the left-hand side is at least $2+2\sqrt2-\frac{d}{2}>0$.
For $d=10$, the numerator is $2(p-2)(p-3)$.

If $p_d<p<2$, then necessarily $8\le d\le10$. In this case,
\begin{equation*}
p-s_c+\overline s_0=p+\frac{1-d}{2}+\frac{2}{p-1}+\frac{d-3}{2(d-1-p)}.
\end{equation*}
The derivative of the right-hand side with respect to $p$ satisfies
\begin{equation*}
1-\frac{2}{(p-1)^2}+\frac{d-3}{2(d-1-p)^2}
<-1+\frac{1}{2(d-3)}<0.
\end{equation*}
At $p=2$, one has $p-s_c+\overline s_0=5-\frac{d}{2}\ge0$. Strict monotonicity therefore gives $p-s_c+\overline s_0>0$ for $p_d<p<2$.

Condition \eqref{eq:besov-weighted-range} implies $p>\frac{d+2}{d-2}$, so $s_c>1$. We use the parameters of Shao and Wang \cite[(C1)--(C2), Lemma~2.7]{ShaoWang2025}. The numbering follows the \href{https://arxiv.org/pdf/2211.01594v2}{authors' preprint}. For $p\ge2$, take
\begin{equation*}
s_0=1,\quad \frac{1}{r_0}=\frac{1}{2}-\frac{1}{d}\bigg(1+\frac{1}{p}\bigg).
\end{equation*}
If $p_d<p<2$, then $8\le d\le10$. Following \cite[(C1)]{ShaoWang2025}, choose $0<\delta<\frac{d-1}{2}$ and set
\begin{equation*}
 \frac{1}{r_0}=\frac{d-4}{2d}
 +\frac{(d-3)(p-1)+d(2-p)\,\frac{d-1}{d-1-\delta}}{2d(d-1-p)},
 \quad s_0=\frac{d}{2}-\frac{1}{q}-\frac{d}{r_0}.
\end{equation*}
Substituting the exponents from \eqref{eq:besov-weighted-qr} yields
\begin{equation*}
 \overline s_0-s_0=
 \frac{d(2-p)\delta}{2(d-1-p)(d-1-\delta)}>0 .
\end{equation*}
Here $\overline s_0<1<s_c$ and $p>s_c-\overline s_0$. Taking $\delta$ sufficiently small gives $0<s_c-s_0<p$. In both cases set $s=s_c-s_0$ and let
\begin{equation}\label{eq:besov-source-exponents}
q_1=\frac{q}{p},\quad \frac{1}{r_1}=\frac{p-1}{r}+\frac{1}{r_0}.
\end{equation}
These parameters satisfy $q\ge p$, $1\le q_1\le2$, $1<r_1\le2\le r_0\le r<\infty$, and $0<s<\min\limits\{p,\frac{d}{r_0}\}$. By \eqref{eq:besov-weighted-qr} and $s_0=\frac{d}{2}-\frac{1}{q}-\frac{d}{r_0}$, we have $\frac{d}{r_0}-s=\frac{d}{r}>0$. In particular, $s<\frac{d}{r_1}$. If $p\ge2$, then $q_1=1$ and $r_1=2$. If $p<2$, then $q>2>p$ and $q_1,r_1\in(1,2)$.

Let $I=[0,\infty)$ and write
\begin{equation*}
X=L^q(I;\dot B^0_{r,2}(\R^d))
\cap L^q(I;\dot B^s_{r_0,2}(\R^d)).
\end{equation*}
Equip the intersection $X$ with the sum of its two mixed norms.
The estimates of \cite[Lemma~2.7]{ShaoWang2025} give
\begin{equation}\label{eq:besov-linear-bound}
\norm{\cT H}_X
\le C\norm{H}_{L^{q_1}(I;\dot B^s_{r_1,2}(\R^d))},\quad
\norm{u_{\mathrm{free}}}_X\le C\varepsilon.
\end{equation}
The original initial data of the free wave have finite $\dot H^{s_c}\times\dot H^{s_c-1}$ norm. The corresponding estimate with zero initial data is
\begin{equation}\label{eq:besov-zero-linear-bound}
\norm{\cT H}_{L^q(I;L^{r_0}(\R^d))}
\le C\norm{H}_{L^{q_1}(I;L^{r_1}(\R^d))}.
\end{equation}
If $p<2$, use the auxiliary exponent pairs $(q,r_\alpha)$ and $(q_1',r_1')$ verified in the proof of Lemma~2.7 of Shao and Wang, and apply their Corollary~2.6 with target spatial exponent $r_0$ and source spatial exponent $r_1$. Since $\frac{1}{q_1}+\frac{d}{r_1}-\frac{1}{q}-\frac{d}{r_0}=2$, the Besov orders on both sides can be set to zero. Using the embeddings $L^{r_1}\subset\dot B^0_{r_1,2}$ and $\dot B^0_{r_0,2}\subset L^{r_0}$ for $r_1\le2\le r_0$ gives \eqref{eq:besov-zero-linear-bound}.
If $p\ge2$, then $q_1=1$ and $r_1=2$. Applying the homogeneous wave Strichartz estimate with velocity in $L^2_x$ to $\cL_d(t-\tau)H(\tau)$ for $t\ge\tau$, followed by Minkowski's inequality in $\tau$, yields \eqref{eq:besov-zero-linear-bound}. For a finite interval, extending the source by zero gives the same estimates with constants independent of the interval length.

Take $v\in X$. By $0<s<p$ and \eqref{eq:besov-source-exponents},
\cite[Corollary~2.13]{ShaoWang2025} gives $|v(t)|^p\in\dot B^s_{r_1,2}$ for almost every $t\in I$.
The chain rule used in that corollary (see Lemma~2.12 of the same paper) and Hölder's inequality give
\begin{equation*}
\norm{|v|^p}_{L^{q_1}(I;\dot B^s_{r_1,2})}
\le C\norm{v}_{L^q(I;\dot B^0_{r,2})}^{p-1}
\norm{v}_{L^q(I;\dot B^s_{r_0,2})}.
\end{equation*}
By Lemma \ref{lem:spatial-besov-multiplier}, the nonlinearity therefore satisfies
\begin{equation}\label{eq:besov-weighted-nonlinearity}
\norm{\la{x}^{-a}(1+t)^{-b}|v|^p}_{L^{q_1}(I;\dot B^s_{r_1,2})}
\le C\norm{v}_X^p.
\end{equation}
Combining \eqref{eq:besov-linear-bound} and \eqref{eq:besov-weighted-nonlinearity} for the Picard iterates yields $\sup\limits_n\norm{u_n}_X\le C\varepsilon$. By \cite[Lemma~2.11]{ShaoWang2025}, the linear operators have finite propagation in the homogeneous space realization used here. Hence each iterate is supported in $|x|\le R_0+t$.

Fix $T<\infty$. By finite propagation and $r\ge r_0$, each $u_n$ has finite $L^q([0,T];L^{r_0})$ norm. Using \eqref{eq:besov-zero-linear-bound}, $\la{x}^{-a}(1+t)^{-b}\le1$, and the pointwise difference inequality gives
\begin{equation*}
\begin{aligned}
\norm{u_{n+1}-u_n}_{L^q([0,T];L^{r_0})}
&\le C\big(\norm{u_n}_{L^q(I;L^r)}^{p-1}+\norm{u_{n-1}}_{L^q(I;L^r)}^{p-1}\big)
\norm{u_n-u_{n-1}}_{L^q([0,T];L^{r_0})}\\
&\le\frac{1}{2}\norm{u_n-u_{n-1}}_{L^q([0,T];L^{r_0})}
\end{aligned}
\end{equation*}
For sufficiently small $\varepsilon$, this estimate gives strong convergence on finite intervals. Since both spaces defining $X$ are reflexive, weak compactness and uniqueness of the distributional limit give $u\in X$ with $\norm{u}_X\le C\varepsilon$. The zeroth-order Besov embedding yields the global $L^q_tL^r_x$ bound in the theorem.

To obtain \eqref{eq:main-reg}, it suffices to put the source in $L^1_tL^2_x$ on finite time intervals. The exponents in \eqref{eq:besov-weighted-qr} satisfy $r>2p$. For $p\ge2$, the latter inequality is equivalent to
\begin{equation*}
r=\frac{dp(p-1)}{p+1}>2p
\quad\Longleftrightarrow\quad p>\frac{d+2}{d-2}.
\end{equation*}
If $p<2$, the inequality $r>2p$ is equivalent to $\frac{4p}{p-1}-\frac{p(d-3)}{d-1-p}<d$. Its left-hand side is strictly decreasing in $p$. At $p=\frac{d+1}{d-3}$ it equals
\begin{equation*}
d+1-\frac{d+1}{d-1-\frac{d+1}{d-3}}<d.
\end{equation*}
Hence $r>2p$ throughout \eqref{eq:besov-weighted-range}. Fix $I_T=[0,T]$ and write $e_n=u_n-u$, which is supported in $B_{R_0+T}$. If $2p\le r_0$, then
\begin{equation*}
 \norm{e_n}_{L^q(I_T;L^{2p})}\le |B_{R_0+T}|^{\frac{1}{2p}-\frac{1}{r_0}}
     \norm{e_n}_{L^q(I_T;L^{r_0})}\longrightarrow0.
\end{equation*}
If $r_0<2p<r$, choose $0<\lambda<1$ so that $\frac{1}{2p}=\frac{\lambda}{r_0}+\frac{1-\lambda}{r}$. Interpolation and Hölder's inequality give
\begin{equation*}
 \norm{e_n}_{L^q(I_T;L^{2p})}\le
 \norm{e_n}_{L^q(I_T;L^{r_0})}^{\lambda}
 \norm{e_n}_{L^q(I_T;L^r)}^{1-\lambda}\longrightarrow0 .
\end{equation*}
The second factor is controlled by the uniform bound in $X$. In both cases, $q\ge p$ gives $u_n\to u$ in $L^p(I_T;L^{2p})$. Write $F(v)=\la{x}^{-a}(1+t)^{-b}|v|^p$. The pointwise difference estimate gives
\begin{equation}\label{eq:besov-source-energy-convergence}
 \norm{F(u_n)-F(u)}_{L^1(I_T;L^2)}
 \le C\big(\norm{u_n}_{L^p(I_T;L^{2p})}^{p-1}
       +\norm{u}_{L^p(I_T;L^{2p})}^{p-1}\big)
       \norm{e_n}_{L^p(I_T;L^{2p})}\longrightarrow0 .
\end{equation}
For $H=F(u_n)$, mollify in space and time and truncate the spatial frequencies. The resulting sequence of smooth sources converges to $H$ in both $L^{q_1}(I_T;\dot B^s_{r_1,2})$ and $L^1(I_T;L^2)$. The two Duhamel representations agree on smooth sources. Passing to distributional limits by \eqref{eq:besov-linear-bound} and the linear energy estimate, respectively, proves that both representations agree for $H$.
Let $U=u_{\mathrm{free}}+\cT F(u)$. By \eqref{eq:besov-source-energy-convergence}, the linear energy estimate, and $\|\cL_d(h)\|_{L^2\to L^2}\le h$, on $I_T$ we have
\begin{equation*}
 \norm{u_{n+1}-U}_{C(I_T;H^1)}
 +\norm{\p_t(u_{n+1}-U)}_{C(I_T;L^2)}
 \le C_T\norm{F(u_n)-F(u)}_{L^1(I_T;L^2)}\longrightarrow0.
\end{equation*}
Uniqueness of the distributional limit gives $u=U$, so $u$ satisfies the original Duhamel formula, attains the initial data, and has the stated energy regularity. To prove uniqueness, use the local $L^q_tL^r_x$ condition to partition a finite time interval so that both solution norms are sufficiently small on each subinterval. Applying the difference estimate from \eqref{eq:besov-zero-linear-bound} on successive subintervals yields uniqueness.
\end{proof}

\subsection{Localized estimates for real powers}\label{subsec:source-index-power}
Let $(\Delta_\ell)_{\ell\ge-1}$ be the inhomogeneous Littlewood--Paley blocks, where $\Delta_{-1}$ is the combined low-frequency block and $\Delta_\ell$ for $\ell\ge0$ is supported in $|\xi|\sim2^\ell$. For a function $v$ on $\R^n$, write
\begin{equation*}
 \norm{v}_{B^\tau_{m,\kappa}(\R^n)}
 =\bigg(\sum_{\ell\ge-1}2^{\ell\tau\kappa}\norm{\Delta_\ell v}_{L^m(\R^n)}^\kappa\bigg)^{\frac{1}{\kappa}}.
\end{equation*}
Different smooth decompositions give equivalent norms. For $m=\kappa=2$, this space is $H^\tau$.

\begin{lemma}[Localized estimate for real powers]\label{lem:source-index-power}
Let $4\le d\le10$, $p>1$, and $1<\kappa\le2<r,r_0<\infty$. Assume
\begin{equation}\label{eq:source-index-power-parameters}
\frac{1}{\kappa}=\frac{p-1}{r}+\frac{1}{r_0},\quad
\alpha>\frac{1}{r},\quad 0<s<p+\frac{1}{\kappa}.
\end{equation}
Then every real-valued $v\in B^\alpha_{r,\kappa}(\R^d)\cap B^s_{r_0,\kappa}(\R^d)$ satisfies
\begin{equation*}
\norm{|v|^p}_{B^s_{\kappa,\kappa}(\R^d)}
\le C\norm{v}_{B^\alpha_{r,\kappa}(\R^d)}^{p-1}
\norm{v}_{B^s_{r_0,\kappa}(\R^d)}.
\end{equation*}
The constant is independent of $v$. The estimate applies to sign-changing functions.
\end{lemma}

\begin{proof}
Brauer and Karp \cite[Proposition~2.16, (2.19)]{BrauerKarp2015} state Kateb's scalar composition estimate \cite{Kateb2003} for real powers. The numbering follows the \href{https://arxiv.org/pdf/1209.2642v2}{authors' preprint}, where $W^\kappa_s=B^s_{\kappa,\kappa}$ in (2.1). Apply the estimate after normalizing a nonzero bounded function by its $L^\infty$ norm. Multiplying by $\|w\|_\infty^p$ and restricting to one dimension as justified below yield
\begin{equation}\label{eq:scalar-power-source-index}
\norm{|w|^p}_{B^s_{\kappa,\kappa}(\R)}
\le C_{p,s,\kappa}\norm{w}_{L^\infty(\R)}^{p-1}
\norm{w}_{B^s_{\kappa,\kappa}(\R)},\quad 0<s<p+\frac{1}{\kappa}.
\end{equation}
To deduce \eqref{eq:scalar-power-source-index} from the two-dimensional estimate, let $\zeta(y)=\exp[-\frac{1}{1-y^2}]$ for $|y|<1$ and zero elsewhere. Then $\zeta,\zeta^p\in C_0^\infty(\R)$ and $\|\zeta^p\|_{L^\kappa(\R)}>0$. Choose an integer $M>s$ and write $\delta_z f(x)=f(x+z)-f(x)$.

For $f$ on $\R^n$, define the $\kappa$th power of the directional difference seminorm in direction $j$ by $\int_0^1\|\delta_{\rho e_j}^{M}f\|_{L^\kappa}^\kappa\frac{\dd\rho}{\rho^{1+s\kappa}}$. The sum over $j$ plus $\|f\|_{L^\kappa}^\kappa$ is equivalent to $\|f\|_{B^s_{\kappa,\kappa}}^\kappa$, as shown below in \eqref{eq:source-coordinate-differences} and its justification. By Fubini's theorem, for any tensor product $w\otimes\zeta$,
\begin{equation*}
\begin{gathered}
 \norm{\delta_{\rho e_1}^M(w\otimes\zeta)}_{L^\kappa(\R^2)}
   =\norm{\delta_\rho^M w}_{L^\kappa(\R)}\norm{\zeta}_{L^\kappa(\R)},\\
 \norm{\delta_{\rho e_2}^M(w\otimes\zeta)}_{L^\kappa(\R^2)}
   =\norm{w}_{L^\kappa(\R)}\norm{\delta_\rho^M\zeta}_{L^\kappa(\R)} .
\end{gathered}
\end{equation*}
The preceding identities control the norm of $w\otimes\zeta$. Apply the two-dimensional real-power estimate and keep the zeroth-order term and the first-coordinate differences of $|w|^p\otimes\zeta^p$ to obtain
\begin{equation*}
\begin{aligned}
 \norm{|w|^p}_{B^s_{\kappa,\kappa}(\R)}\norm{\zeta^p}_{L^\kappa(\R)}
 &\ls \norm{|w\otimes\zeta|^p}_{B^s_{\kappa,\kappa}(\R^2)}\\
 &\ls \norm{w\otimes\zeta}_{L^\infty(\R^2)}^{p-1}
       \norm{w\otimes\zeta}_{B^s_{\kappa,\kappa}(\R^2)}
 \le C_\zeta\norm{w}_{L^\infty(\R)}^{p-1}\norm{w}_{B^s_{\kappa,\kappa}(\R)} .
\end{aligned}
\end{equation*}
Dividing by the fixed factor $\norm{\zeta^p}_{L^\kappa(\R)}$ yields \eqref{eq:scalar-power-source-index}.

With the same $M$, choose a real-valued $\eta\in C_0^\infty(\R)$ equal to $1$ on $[0,M+1]$. For $k\in\Z$ set $\eta_k(x_j)=\eta(x_j-k)$. Fix a direction $j\in\{1,\ldots,d\}$ and write $x=(x_j,y)$, with $y$ denoting the other $d-1$ coordinates.

Choose $\chi\in C_0^\infty(\R)$ equal to $1$ on $|\xi_j|\le1$ and $0$ on $|\xi_j|\ge2$, and set $\varphi(\xi_j)=\chi(\frac{\xi_j}{2})-\chi(\xi_j)$. Write $K_{-1}=\mathcal F^{-1}\chi$ and $K=\mathcal F^{-1}\varphi$, with the Fourier transform in one spatial variable. For $\nu\ge0$ let $K_\nu(z)=2^\nu K(2^\nu z)$. Define the inhomogeneous blocks in the $x_j$ direction by
\begin{equation*}
 (\Delta_\nu^{(j)}F)(x_j,y)
 =\int_\R K_\nu(x_j-z)F(z,y)\dd z,\quad \nu\ge-1.
\end{equation*}
Thus $\Delta_{-1}^{(j)}$ has multiplier $\chi(\xi_j)$ and $\Delta_\nu^{(j)}$ for $\nu\ge0$ has multiplier $\varphi(2^{-\nu}\xi_j)$. These multipliers sum to $1$. The convolution is taken with $y$ fixed.

Fix $\kappa\le m<\infty$ and $\tau>0$, and choose an integer $N>\tau$. Compare the spatial frequency blocks $\Delta_\ell$ with the directional blocks $\Delta_\nu^{(j)}$. For $\nu\le\ell$, the convolution kernels are uniformly bounded in $L^1$. By Young's inequality and the finite overlap of the supports of $\eta_k$,
\begin{equation*}
\begin{aligned}
 \sum_{k\in\Z}\norm{\Delta_\nu^{(j)}(\eta_k\Delta_\ell v)}_{L^m(\R^d)}^m
 &\ls \int_{\R^d}|\Delta_\ell v(x_j,y)|^m
                 \sum_{k\in\Z}|\eta_k(x_j)|^m\dd x_j\dd y\\
 &\ls \norm{\Delta_\ell v}_{L^m(\R^d)}^m .
\end{aligned}
\end{equation*}

If $\nu>\ell$, then $\nu\ge0$. Since $\varphi$ vanishes near the origin, $\frac{\varphi(\xi_j)}{(\ii\xi_j)^N}$ extends smoothly with compact support. Let $\widetilde\Delta_\nu^{(j)}$ be the operator with multiplier $\frac{\varphi(2^{-\nu}\xi_j)}{(\ii 2^{-\nu}\xi_j)^N}$ in the $x_j$ direction. Its convolution kernel has a uniform $L^1$ bound, and
\begin{equation*}
 \Delta_\nu^{(j)}F=2^{-\nu N}\widetilde\Delta_\nu^{(j)}\p_{x_j}^N F.
\end{equation*}
Apply the product rule to $\p_{x_j}^N(\eta_k\Delta_\ell v)$. The functions $\p_{x_j}^{N-i}\eta_k$ are uniformly bounded and have supports with finite overlap. Applying Bernstein's inequality yields
\begin{equation*}
\begin{aligned}
 \bigg(\sum_{k\in\Z}\norm{\Delta_\nu^{(j)}(\eta_k\Delta_\ell v)}_{L^m(\R^d)}^m\bigg)^{\frac{1}{m}}
 &\ls 2^{-\nu N}\sum_{i=0}^N\norm{\p_{x_j}^i\Delta_\ell v}_{L^m(\R^d)}\\
 &\ls 2^{-\nu N}\sum_{i=0}^N 2^{\ell i}\norm{\Delta_\ell v}_{L^m(\R^d)}\\
 &\ls 2^{-N(\nu-\ell)}\norm{\Delta_\ell v}_{L^m(\R^d)}.
\end{aligned}
\end{equation*}
For $\ell=-1$, use the Bernstein bound for a fixed low-frequency ball. Writing it as $2^{\ell i}$ only changes the constant depending on $N$. For this block $\sum_{i=0}^N 2^{\ell i}\le 2^{N+1}2^{\ell N}$.

Thus
\begin{equation}\label{eq:directional-block-localization}
 \bigg(\sum_{k\in\Z}\norm{\Delta_\nu^{(j)}(\eta_k\Delta_\ell v)}_{L^m(\R^d)}^m\bigg)^{\frac{1}{m}}
 \ls \min\limits\{1,2^{-N(\nu-\ell)}\}\norm{\Delta_\ell v}_{L^m(\R^d)}.
\end{equation}

For $m\ge\kappa$ and $\tau>0$, \eqref{eq:directional-block-localization} gives
\begin{equation}\label{eq:source-index-localization}
\bigg(\sum_k\int_{\R^{d-1}}
\norm{\eta_kv(\cdot,y)}_{B^\tau_{m,\kappa}(\R)}^m\dd y\bigg)^{\frac{1}{m}}
\le C\norm{v}_{B^\tau_{m,\kappa}(\R^d)}.
\end{equation}
Since $m\ge\kappa$, Minkowski's inequality moves the frequency $\ell^\kappa$ norm outside $L^m(\Z\times\R^{d-1})$. Applying \eqref{eq:directional-block-localization} and $\ell^1*\ell^\kappa\subset\ell^\kappa$ gives the estimate. The summable factors are $2^{-\tau(\ell-\nu)}$ for $\nu\le\ell$ and $2^{-(N-\tau)(\nu-\ell)}$ for $\nu>\ell$, with integer $N>\tau$.

Let $e_j$ be the $j$th coordinate unit vector. By the characterization of inhomogeneous Besov spaces by coordinate differences \cite{Triebel1992}, for $1<m<\infty$, $n\in\{1,2,d\}$, and $F\in L^m(\R^n)$,
\begin{equation}\label{eq:source-coordinate-differences}
 \norm{F}_{B^s_{m,\kappa}(\R^n)}^\kappa
 \asymp \norm{F}_{L^m(\R^n)}^\kappa+
 \sum_{j=1}^{n}\int_0^1 \norm{\delta_{he_j}^{M}F}_{L^m(\R^n)}^\kappa
 \frac{\dd h}{h^{1+s\kappa}} .
\end{equation}
To verify the equivalence, use translation invariance and Bernstein's inequality on a block at frequency $2^\ell$ to obtain
$\|\delta_{he_j}^M\Delta_\ell F\|_{m}\le C\min\limits\{1,(2^\ell h)^M\}\|\Delta_\ell F\|_m$, with $1$ in place of $2^\ell$ for the low-frequency block. Divide $h\in(0,1)$ into dyadic intervals. Since $0<s<M$, the regions $2^\ell h\le1$ and $2^\ell h>1$ give summable weights with ratios $2^{-(M-s)}$ and $2^{-s}$, respectively. Discrete Young's inequality in the frequency sum bounds the right-hand side by the left.
Conversely, decompose the unit annulus into finitely many smooth pieces, on each of which some $|\xi_j|$ is bounded below. Fix sufficiently small $c>0$. If $c2^{-\ell}\le h\le2c2^{-\ell}$, then $|e^{\ii h\xi_j}-1|$ is bounded away from zero on the rescaled piece at frequency $2^\ell$. Divide its smooth frequency cutoff by $(e^{\ii h\xi_j}-1)^M$. Scaling back to the unit annulus gives uniformly smooth compactly supported multipliers with uniformly bounded $L^1$ convolution kernels. Thus $\|\Delta_\ell F\|_m\le C\sum_j\|\delta_{he_j}^M F\|_m$. Raise to the power $\kappa$, integrate over the indicated interval in $h$ against $\frac{\dd h}{h}$, multiply by $2^{\ell s\kappa}$, and sum over $\ell\ge0$ to obtain the reverse estimate. The low-frequency block is controlled by $\|F\|_m$.
Since $v\in L^r\cap L^{r_0}$, Hölder's inequality and \eqref{eq:source-index-power-parameters} give $|v|^p\in L^\kappa$.
For fixed $j$ and $y$, set $w_{j,k,y}(x_j)=\eta_k(x_j)v(x_j,y)$. If $x_j\in[k,k+1)$ and $0<h<1$, then $x_j,x_j+h,\ldots,x_j+Mh$ all lie in $[k,k+M+1]$. Hence
\begin{equation*}
 \delta_{he_j}^M(|v|^p)(x_j,y)=\delta_h^M(|w_{j,k,y}|^p)(x_j).
\end{equation*}
Split the integral in $x_j$ over the intervals $[k,k+1)$ and enlarge each term's integration interval to $\R$. Since $w_{j,k,y}=v(\cdot,y)$ on $[k,k+1)$, the same decomposition applies to the zeroth-order term. The difference characterization and Tonelli's theorem yield
\begin{equation*}
 \norm{|v|^p}_{B^s_{\kappa,\kappa}(\R^d)}^\kappa
 \ls \sum_{j=1}^{d}\sum_{k\in\Z}\int_{\R^{d-1}}
 \norm{|w_{j,k,y}|^p}_{B^s_{\kappa,\kappa}(\R)}^\kappa\dd y.
\end{equation*}

Set $w=w_{j,k,y}$. The supports of $w$ and $\delta_h^M w$ have uniformly bounded length in $k$ and $0<h<1$. Hölder's inequality and the one-dimensional difference characterization give
$\norm{w}_{B^s_{\kappa,\kappa}(\R)}\ls\norm{w}_{B^s_{r_0,\kappa}(\R)}$.
The one-dimensional embedding $B^\alpha_{r,\kappa}(\R)\subset L^\infty(\R)$ for $\alpha>\frac{1}{r}$, together with \eqref{eq:scalar-power-source-index}, yields
\begin{equation*}
 \norm{|w|^p}_{B^s_{\kappa,\kappa}(\R)}
 \ls \norm{w}_{B^\alpha_{r,\kappa}(\R)}^{p-1}
      \norm{w}_{B^s_{r_0,\kappa}(\R)}.
\end{equation*}
The two slice norms are finite for almost every $y$ by \eqref{eq:source-index-localization}. Since $\frac{(p-1)\kappa}{r}+\frac{\kappa}{r_0}=1$, apply H\"older's inequality in $(k,y)$ and bound the two factors by \eqref{eq:source-index-localization} to obtain
\begin{equation*}
 \norm{|v|^p}_{B^s_{\kappa,\kappa}(\R^d)}^\kappa
 \ls \norm{v}_{B^\alpha_{r,\kappa}(\R^d)}^{(p-1)\kappa}
      \norm{v}_{B^s_{r_0,\kappa}(\R^d)}^\kappa.
\end{equation*}
\end{proof}

\subsection{Quadratic and higher powers}\label{subsec:localized-power-global}

\begin{theorem}[Global existence for real-power nonlinearities]\label{thm:localized-power-global}
Let $4\le d\le10$, $a,b\ge0$, $p\ge2$, and $p>\frac{d+2}{d-2}$. Write
\begin{equation}\label{eq:localized-global-range}
s_c=\frac{d}{2}-\frac{2}{p-1},\quad
r=\frac{dp(p-1)}{p+1},\quad
\frac{1}{r_0}=\frac{1}{2}-\frac{p+1}{dp},\quad
s_c-1+\frac{1}{r}<p+\frac{1}{2}.
\end{equation}
The above condition on $p$ is equivalent to
\begin{equation}\label{eq:localized-power-dimension-range}
\begin{cases}
p>3,&d=4,\\
p>\frac{7}{3},&d=5,\\
p>2,&d=6,\\
p\ge2,&7\le d\le10.
\end{cases}
\end{equation}
Choose $\frac{1}{r}<\alpha<p+\frac{1}{2}-(s_c-1)$ and set $s=s_c-1+\alpha$. For arbitrary real-valued $f,g\in C_0^\infty(\R^d)$ and all sufficiently small $\varepsilon>0$, the problem has a global energy solution with finite propagation speed satisfying
\begin{equation}\label{eq:localized-global-bound}
\norm{u}_{L^p([0,\infty);B^s_{r_0,2}(\R^d))}
+\norm{u}_{L^p([0,\infty);B^\alpha_{r,2}(\R^d))}
\le C\varepsilon.
\end{equation}
For each $T<\infty$, the solution also satisfies $u\in C([0,T];H^{s+1}(\R^d))\cap C^1([0,T];H^s(\R^d))$. Uniqueness holds among energy solutions with finite propagation speed that satisfy the Duhamel formula and belong to $L^p([0,T];L^r(\R^d))$ for each $T<\infty$.
\end{theorem}

\begin{proof}
To verify \eqref{eq:localized-power-dimension-range}, substitute $s_c,r$ to obtain
\begin{equation*}
p+\frac{1}{2}-\bigg(s_c-1+\frac{1}{r}\bigg)
=p+\frac{3-d}{2}+\frac{2(d-1)}{d(p-1)}+\frac{1}{dp}.
\end{equation*}
For fixed $p\ge2$, its derivative with respect to $d$ is
$-\frac{1}{2}+\frac{p+1}{d^2p(p-1)}<0$. Thus for $4\le d\le10$,
\begin{equation*}
p+\frac{1}{2}-(s_c-1+\frac{1}{r})
\ge (p-1)+\frac{9}{5(p-1)}-\frac{5}{2}+\frac{1}{10p}
>2\sqrt{\frac{9}{5}}-\frac{5}{2}>0.
\end{equation*}

We initially take all time norms on $I=[0,\infty)$ and all spatial norms on $\R^d$. By \eqref{eq:localized-global-range}, we have $s_c>1$, $r>r_0>2$, $r>2p$, and
\begin{equation}\label{eq:localized-global-identities}
\frac{p-1}{r}+\frac{1}{r_0}=\frac{1}{2},\quad
s-\alpha=d\bigg(\frac{1}{r_0}-\frac{1}{r}\bigg)=s_c-1,\quad
\frac{d}{2}-\frac{d}{r_0}-\frac{1}{p}=1.
\end{equation}
Moreover, $\frac{2}{p}\le(d-1)(\frac{1}{2}-\frac{1}{r_0})$ is equivalent to $p\ge\frac{d+1}{d-1}$, which holds in the range of the theorem. Thus $(p,r_0)$ is a wave-admissible pair with regularity index $1$.

Apply the wave Strichartz estimates of Keel and Tao \cite[Corollary~1.3, (9)--(10)]{KeelTao1998} with energy data to each frequency block. Applying Minkowski's inequality to the source then yields
\begin{equation}\label{eq:localized-global-linear}
\begin{gathered}
\norm{u_{\mathrm{free}}}_{L^p(I;B^s_{r_0,2})}
\le C\varepsilon\big(\norm{f}_{H^{s+1}}+\norm{g}_{H^s}\big),\\
\norm{\cT H}_{L^p(I;B^s_{r_0,2})}
\le C\norm{H}_{L^1(I;H^s)},\quad
\norm{\cT H}_{L^p(I;L^{r_0})}
\le C\norm{H}_{L^1(I;L^2)}.
\end{gathered}
\end{equation}
The free wave $u_{\mathrm{free}}$ includes the factor $\varepsilon$ in the initial data. Since $p\ge2$, Minkowski's inequality moves the square sum over frequencies outside the $L^p$ norm. At low frequencies the same linear estimate uses $\dot H^1\times L^2$ data, bounded by the inhomogeneous data norms above. For $\cT$, apply the estimate at each source time by time translation and then integrate over source times. This gives the retarded estimate directly, without changing the order of integration over the truncated time region.

By \eqref{eq:localized-global-identities} and the blockwise Bernstein inequality, $B^s_{r_0,2}\subset B^\alpha_{r,2}$. All derivatives of $\la{x}^{-a}$ are bounded, so multiplication by the weight is bounded on $H^s$. This can also be checked by the product rule at integer orders and first differences for the remaining fractional order. By \eqref{eq:localized-global-identities}, $\frac{1}{2}=\frac{p-1}{r}+\frac{1}{r_0}$, and we have $\alpha>\frac{1}{r}$ and $0<s<p+\frac{1}{2}$. Thus Lemma \ref{lem:source-index-power} applies with $\kappa=2$. Together with $B^s_{2,2}(\R^d)=H^s(\R^d)$, $(1+t)^{-b}\le1$, and Hölder's inequality, this yields
\begin{equation}\label{eq:localized-global-source}
\begin{aligned}
\norm{\la{x}^{-a}(1+t)^{-b}|v|^p}_{L^1(I;H^s)}
&\le C\norm{v}_{L^p(I;B^\alpha_{r,2})}^{p-1}
\norm{v}_{L^p(I;B^s_{r_0,2})}\\
&\le C\norm{v}_{L^p(I;B^s_{r_0,2})}^p.
\end{aligned}
\end{equation}

Take the closed ball of radius $2C_0\varepsilon$ in $L^p(I;B^s_{r_0,2})$, where $C_0$ controls the free wave. Require real values and finite propagation support in $|x|\le R_0+t$. Equip the ball with the $L^p(I;L^{r_0})$ metric. It is complete because both the Besov space and the outer $L^p$ space are reflexive, so a weak limit under the uniform higher-order bound agrees distributionally with the strong lower-order limit. Weak lower semicontinuity keeps the limit in the closed ball. The support and real-valuedness conditions also pass to the limit.

Set $\Phi v=u_{\mathrm{free}}+\cT(\la{x}^{-a}(1+t)^{-b}|v|^p)$. Combining \eqref{eq:localized-global-linear} and \eqref{eq:localized-global-source} shows that $\Phi$ maps the ball into itself. The pointwise difference inequality for real powers, together with \eqref{eq:localized-global-identities}, yields
\begin{equation*}
\begin{aligned}
\norm{\Phi v-\Phi w}_{L^p(I;L^{r_0})}
&\le C\norm{\la{x}^{-a}(1+t)^{-b}(|v|^p-|w|^p)}_{L^1(I;L^2)}\\
&\le C\big(\norm{v}_{L^p(I;L^r)}^{p-1}+\norm{w}_{L^p(I;L^r)}^{p-1}\big)
\norm{v-w}_{L^p(I;L^{r_0})}\\
&\le C\varepsilon^{p-1}\norm{v-w}_{L^p(I;L^{r_0})}.
\end{aligned}
\end{equation*}
For sufficiently small $\varepsilon$, the map is a contraction. Finite propagation of the linear wave preserves the support of the iterates. The fixed point satisfies \eqref{eq:localized-global-bound}.

The lower-order contraction also yields strong convergence of the sources in $L^1(I;L^2)$. The energy estimate for the Duhamel term thus recovers the original data and strong convergence in $C H^1\cap C^1L^2$. By \eqref{eq:localized-global-source}, the fixed point has source in $L^1(I;H^s)$. The Fourier representation of the energy estimate gives $C H^{s+1}\cap C^1H^s$ regularity on each finite interval. The inhomogeneous low frequencies contribute only a finite constant depending on $T$.

Let two solutions belong to the stated uniqueness class. By $r>r_0$ and finite propagation, their difference has finite $L^p([0,T];L^{r_0})$ norm. Divide the finite time interval so that both $L^p_tL^r_x$ norms are sufficiently small on each subinterval. Repeating the difference estimate with matching energy data at each left endpoint yields uniqueness.
\end{proof}

\section{Global existence and the critical exponent}\label{sec:paper-main}
Kirchhoff's formula gives the existence result in dimension three. For $d\ge4$, we treat the low, intermediate, and superconformal exponents separately. All cases use the following linear energy estimate.

Fix $T>0$. For $F\in L^1([0,T];L^2(\R^d))$, set $U=u_{\mathrm{free}}+\cT F$ and let $\cU(t)$ denote the free wave group acting on $(U,\p_t U)$. On $\dot H^1(\R^d)\times L^2(\R^d)$, take the energy norm $\norm{(v,w)}_{\dot H^1\times L^2}=(\norm{\nabla v}_{L^2}^2+\norm{w}_{L^2}^2)^{\frac12}$. The group $\cU(t)$ is isometric.\par Since $\cU(-s)(0,F(s))$ is integrable in $\dot H^1(\R^d)\times L^2(\R^d)$, we obtain
\begin{equation}\label{eq:first-derivative-energy-est}
\begin{aligned}
\norm{(U,\p_tU)(t)}_{\dot H^1\times L^2}
&=\bigg\|\cU(t)\bigg((\varepsilon f,\varepsilon g)
       +\int_0^t \cU(-s)(0,F(s))\dd s\bigg)\bigg\|_{\dot H^1\times L^2}\\
&\le \norm{(\varepsilon f,\varepsilon g)}_{\dot H^1\times L^2}
        +\int_0^t\norm{F(s)}_{L^2_x}\dd s .
\end{aligned}
\end{equation}
The integral in \eqref{eq:first-derivative-energy-est} depends continuously on its upper limit. Strong continuity of $\cU(t)$ then yields $\nabla U,\p_tU\in C([0,T];L^2_x)$ and $\p_tU(0)=\varepsilon g$.

Since $U(0)=\varepsilon f$, we have $U(t)=\varepsilon f+\int_0^t\p_tU(s)\dd s$ in distributions. The right-hand side is $L^2_x$-valued. For $0\le t'\le t\le T$,
\begin{equation*}
 \norm{U(t)-U(t')}_{L^2_x}
 \le \int_{t'}^t\norm{\p_tU(s)}_{L^2_x}\dd s
 \le (t-t')\sup\limits_{0\le s\le T}\norm{\p_tU(s)}_{L^2_x}.
\end{equation*}
Hence $U\in C([0,T];H^1(\R^d))\cap C^1([0,T];L^2(\R^d))$ and $(U,\p_tU)(0)=\varepsilon(f,g)$.

\subsection{The three-dimensional case}\label{subsec:three-dimensional}
In dimension three, the initial-velocity kernel in the Duhamel formula with zero initial data is a positive measure on a sphere. We can therefore bound the Duhamel term directly in a weighted pointwise norm. We retain the notation of \eqref{eq:gamma} and \eqref{eq:pc} and use the same argument for the conformal and superconformal exponents.

Given $R_0\ge1$, set $R=R_0+2$. For $0<k<1$, define $W(t,r)=(t+r+R)(t-r+R)^k$ on $t\ge0$, $0\le r\le t+R_0$, and write
$\cC_{R_0}=\{(t,x)\in[0,\infty)\times\R^3:|x|\le t+R_0\}$.
Define $\cX_{\mathrm{3D},k}$ to be the space of real-valued continuous functions supported in $\cC_{R_0}$ with finite norm
\begin{equation}\label{eq:3d-X}
 \norm{v}_{\cX_{\mathrm{3D},k}}
 =\sup\limits_{(t,x)\in\cC_{R_0}}W(t,|x|)|v(t,x)|.
\end{equation}
Both the iteration and the difference estimate use this pointwise supremum norm, which requires no angular derivatives.

\begin{theorem}[Small-data global existence in dimension three]\label{thm:3d-global}
Let $a,b\ge0$, $p>1$, and $\Gamma_{3,S}(p)<0$. For arbitrary real-valued $f,g\in C_0^\infty(\R^3)$, choose $R_0\ge1$ so that $\supp f\cup\supp g\subset B_{R_0}$.
There exists $\varepsilon_0>0$ such that every $0<\varepsilon\le\varepsilon_0$ yields a
continuous global distributional solution $u$ to \eqref{eq:problem}. It satisfies
\begin{equation}
\operatorname{supp}u(t)\subset\overline B_{t+R_0},\quad t\ge0,\label{eq:3d-supp}
\end{equation}
\begin{equation*}
u\in C([0,T];H^1(\R^3))\cap C^1([0,T];L^2(\R^3))
 \quad\text{for every }T<\infty.
\end{equation*}
There exists $0<k<1$ such that
\begin{equation}\label{eq:3d-pointwise}
 |u(t,x)|\le C\varepsilon W(t,|x|)^{-1},
 \quad t\ge0,\quad |x|\le t+R_0 .
\end{equation}
If $1<p\le3$, uniqueness holds among continuous energy solutions. If $p>3$, it holds among continuous energy solutions that also belong to
$L^\infty([0,T]\times\R^3)$ for every finite $T$.
\end{theorem}

\medskip
\noindent\textbf{Linear representation.}
The free wave $u_{\mathrm{free}}$ and the Duhamel operator $\cT$ are as in Section \ref{subsec:linear}.
On $\cC_{R_0}$, $t-r+R\ge2$, so $W\ge1$.
If $(v_n)$ is Cauchy in $\cX_{\mathrm{3D},k}$, it converges uniformly on the whole space-time domain to a real-valued continuous function $v$
which vanishes outside $\cC_{R_0}$. For any $\delta>0$, choose $N$ such that
$\norm{v_n-v_j}_{\cX_{\mathrm{3D},k}}\le\delta$ for $n,j\ge N$. Fix $(t,x)\in\cC_{R_0}$ and let $j\to\infty$,
then take the supremum to obtain $\norm{v_n-v}_{\cX_{\mathrm{3D},k}}\le\delta$. Thus $v$ belongs to the space, which is complete.

By the sharp Huygens principle for the three-dimensional free wave and the $L^\infty$ decay for compactly supported data \cite[\S2.1]{AbbasiCraig},
$u_{\mathrm{free}}$ is supported in $|t-|x||\le R_0$ and satisfies
$\norm{u_{\mathrm{free}}(t)}_{L^\infty(\R^3)}
\lesssim_{f,g,R_0}\varepsilon(1+t)^{-1}$.
On this support, $t+|x|+R\le2t+R_0+R$ and $t-|x|+R\le R+R_0$. Thus one can choose $C_0\ge1$ so that
\begin{equation*}
 \norm{u_{\mathrm{free}}}_{\cX_{\mathrm{3D},k}}\le C_0\varepsilon .
\end{equation*}
In dimension three, the retarded zero-data operator $\cT$ is given by Kirchhoff's formula \cite[\S7.5]{WaveNotes},
\begin{equation}\label{eq:3d-retarded}
 (\cT F)(t,x)=\frac{1}{4\pi}\int_0^t(t-\tau)
 \int_{\mathbb S^2}F\bigl(\tau,x+(t-\tau)\omega\bigr)\dd \omega\,\dd \tau .
\end{equation}
For continuous $F$, the formula defines a continuous function. On any compact set of $(t,x)$, the arguments of $F$ in the integral range over a compact set,
so dominated convergence gives continuity in $(t,x)$. For $\ell>0$, if $F$ is supported in the closed cone $\cC_\ell$,
then $\cT F$ is supported in the same cone. Indeed, for $|x|>t+\ell$,
we have $|x+(t-\tau)\omega|\ge |x|-(t-\tau)>\tau+\ell$, so the integrand vanishes.

\begin{lemma}[Weighted Duhamel estimates]\label{lem:3d-weighted}
Let $a,b\ge0$, $1<m<3$, and $\Gamma_{3,S}(m)<0$. Choose
\begin{equation}\label{eq:3d-k}
 \frac{1}{m}<k<1,\quad m-2\le k\le m+S-2 .
\end{equation}
Such a $k$ exists. For any $p\ge m$, define
\begin{equation*}
 \cN_{\mathrm{3D}} v=\cT\bigl(\la{x}^{-a}(1+t)^{-b}|v|^p\bigr).
\end{equation*}
Then for any $v,w\in \cX_{\mathrm{3D},k}$,
\begin{equation}
\norm{\cN_{\mathrm{3D}} v}_{\cX_{\mathrm{3D},k}}
 \le C\norm{v}_{\cX_{\mathrm{3D},k}}^p,\label{eq:3d-map}
\end{equation}
\begin{equation}
\norm{\cN_{\mathrm{3D}} v-\cN_{\mathrm{3D}} w}_{\cX_{\mathrm{3D},k}}
 \le C(\norm{v}_{\cX_{\mathrm{3D},k}}+\norm{w}_{\cX_{\mathrm{3D},k}})^{p-1}\norm{v-w}_{\cX_{\mathrm{3D},k}}.\label{eq:3d-diff}
\end{equation}
\end{lemma}

\begin{proof}
\textbf{(1) Choice of the decay parameter.}
By definition,
\begin{equation*}
 m+S-2-\frac{1}{m}=-\frac{\Gamma_{3,S}(m)}{2m}>0 .
\end{equation*}
Since $m-2<1$, $\frac{1}{m}<1$, and $m-2\le m+S-2$, the interval
$[m-2,m+S-2]$ intersects $(\frac{1}{m},1)$. In particular, if $S=0$, the only choice is $k=m-2$.
In that case $\Gamma_{3,0}(m)<0$ gives $k>\frac{1}{m}$, and $m<3$ gives $k<1$.

To distribute the decay between the spatial and temporal weights, choose $h$ so that
\begin{equation*}
 \max\limits\{1-a,m-k-1\}\le h\le\min\limits\{1,m+b-k-1\}.
\end{equation*}
The assumptions $a\ge0$ and $b\ge0$ give the endpoint comparisons $1-a\le1$ and $m-k-1\le m+b-k-1$, respectively.
The remaining two are
\begin{equation*}
 1-a\le m+b-k-1\ \Longleftrightarrow\ k\le m+S-2,\quad
 m-k-1\le1\ \Longleftrightarrow\ k\ge m-2 .
\end{equation*}
Both inequalities follow from \eqref{eq:3d-k}. Thus one can choose $h$, and $h\ge m-k-1>m-2>-1$.
By $1-a\le h\le1$,
\begin{equation*}
 \rho\la{\rho}^{-a}\le
 \begin{cases}\rho,&0<\rho\le1,\\ \rho^{1-a},&\rho\ge1,\end{cases}
 \quad
 \rho\la{\rho}^{-a}\le \rho^h .
\end{equation*}
On $\rho\le\tau+R_0$ we have $\tau+\rho+R\le 2R(1+\tau)$.
Since $0\le h+k+1-m\le b$,
\begin{equation*}
 (1+\tau)^{-b}\le(1+\tau)^{-(h+k+1-m)}
 \le (2R)^{h+k+1-m}(\tau+\rho+R)^{-(h+k+1-m)} .
\end{equation*}
Consequently,
\begin{equation}\label{eq:3d-coeff}
 \rho\la{\rho}^{-a}(1+\tau)^{-b}(\tau+\rho+R)^{-m}
 \lesssim \rho^h(\tau+\rho+R)^{-h-k-1}.
\end{equation}

\textbf{(2) A radial bound for the spherical integral.}
Fix $x$ with $r=|x|>0$. For $0\le\tau<t$, take $\frac{x}{r}$ as the polar axis and set
$\lambda=\omega\cdot \frac{x}{r}$. With radial variable $\rho=|x+(t-\tau)\omega|$, we have
\begin{equation*}
 \rho^2=r^2+(t-\tau)^2+2r(t-\tau)\lambda,\quad
 \dd\lambda=\frac{\rho\,\dd\rho}{r(t-\tau)} .
\end{equation*}
Bound $|F(\tau,x+(t-\tau)\omega)|$ by $\sup\limits_{\omega'\in\mathbb S^2}|F(\tau,\rho\omega')|$.
Integration in the azimuthal angle gives $2\pi$. The endpoints $\lambda=-1,1$ correspond to $\rho=|r-(t-\tau)|,r+t-\tau$, respectively.
Thus \eqref{eq:3d-retarded} gives
\begin{equation}\label{eq:3d-majorant}
 |(\cT F)(t,x)|\le
 \frac{1}{2r}\int_0^t\int_{|r-(t-\tau)|}^{r+t-\tau}
 \rho\sup\limits_{\omega\in\mathbb S^2}|F(\tau,\rho\omega)|\,\dd \rho\,\dd \tau .
\end{equation}
Only the source is estimated by a radial majorant. The solution may depend on the angular variable.

For \eqref{eq:3d-map}, take $F=\la{x}^{-a}(1+t)^{-b}|v|^p$. For \eqref{eq:3d-diff},
take $F=\la{x}^{-a}(1+t)^{-b}(|v|^p-|w|^p)$. Both sources vanish outside the propagation cone.
Inside the cone, by
\begin{equation*}
 \big||v|^p-|w|^p\big|\le p(|v|+|w|)^{p-1}|v-w|,
 \quad W^{-p}\le W^{-m}
\end{equation*}
and \eqref{eq:3d-X}, $\sup\limits_\omega|F(\tau,\rho\omega)|$ is bounded in both cases by
\begin{equation*}
 C A\la{\rho}^{-a}(1+\tau)^{-b}
  (\tau+\rho+R)^{-m}(\tau-\rho+R)^{-km},
\end{equation*}
Here $A$ is $\norm{v}_{\cX_{\mathrm{3D},k}}^p$ in the first case and
$(\norm{v}_{\cX_{\mathrm{3D},k}}+\norm{w}_{\cX_{\mathrm{3D},k}})^{p-1}
\norm{v-w}_{\cX_{\mathrm{3D},k}}$.
The condition $p\ge m$ permits the smaller exponent on the decay weight and retains degree $p$ in the solution norms.

\textbf{(3) Integration on the light cone.}
For $(t,x)\in\cC_{R_0}$ with $r>0$, write
\begin{equation*}
 \alpha=\tau+\rho+R,\quad \beta=\tau-\rho+R,\quad U=t+r+R,\quad V=t-r+R .
\end{equation*}
The integration condition $|r-(t-\tau)|\le\rho\le r+t-\tau$ is equivalent to
$|r-\rho|\le t-\tau\le r+\rho$. The upper bound $t-\tau\le r+\rho$ gives $\alpha\ge V$,
and the lower bound $|r-\rho|\le t-\tau$ gives $\alpha\le U$ and $\beta\le V$.
Since $\rho\le\tau+R_0$, we have $\beta\ge R-R_0=2$. Hence the integration region is contained in
$2\le\beta\le V\le\alpha\le U$, and
\begin{equation*}
 \rho=\frac{\alpha-\beta}{2},\quad \dd\rho\,\dd\tau=\frac{1}{2}\dd\alpha\,\dd\beta .
\end{equation*}
Combining the coefficient bound \eqref{eq:3d-coeff} with \eqref{eq:3d-majorant} and enlarging the domain of the nonnegative integral yield
\begin{equation}\label{eq:3d-J}
 |(\cT F)(t,x)|\lesssim \frac{A}{r}\int_V^U\alpha^{-h-k-1}
        \int_2^V(\alpha-\beta)^h\beta^{-km}\dd\beta\,\dd\alpha .
\end{equation}
First estimate the inner integral. On $\beta\le\frac{\alpha}{2}$ we have $\frac{\alpha}{2}\le\alpha-\beta\le\alpha$,
so regardless of the sign of $h$, this part is bounded by
$C_h\alpha^h\int_2^\infty\beta^{-km}\dd\beta\le C\alpha^h$, since $km>1$.
On $\beta>\frac{\alpha}{2}$, the inequalities $V\le\alpha$ and $h>-1$ give
\begin{equation*}
 \int_{[2,V]\cap(\frac{\alpha}{2},\alpha]}(\alpha-\beta)^h\beta^{-km}\dd\beta
 \le C\alpha^{-km}\int_0^{\frac{\alpha}{2}}z^h\dd z
 \le C\alpha^{h+1-km}\le C\alpha^h .
\end{equation*}
Using $\alpha\ge2$ and $km>1$ in the last inequality and substituting the two bounds into \eqref{eq:3d-J} yield
\begin{equation*}
 |(\cT F)(t,x)|\lesssim\frac{A}{r}\int_V^U\alpha^{-k-1}\dd\alpha
 \lesssim\frac{A}{kr}V^{-k}\bigl(1-(\frac{V}{U})^k\bigr)
 \lesssim\frac{2 A}{kUV^k}.
\end{equation*}
The last step uses $(\frac{V}{U})^k\ge \frac{V}{U}$ since $0<k<1$, and $U-V=2r$.
Multiplying by $W(t,r)=UV^k$ yields a uniform bound. By continuity in \eqref{eq:3d-retarded}, the bound also holds at $r=0$.
Taking the supremum over the propagation cone yields \eqref{eq:3d-map} and \eqref{eq:3d-diff}.
\end{proof}

\begin{proof}[Proof of Theorem \ref{thm:3d-global}]
\textbf{Construction of a global solution.}
If $1<p<3$, take $m=p$. If $p\ge3$, take $m=\frac{5}{2}$, so
$\Gamma_{3,S}(\frac{5}{2})=-\frac{1}{2}-5S<0$ and $p\ge m$.
Both choices meet the hypotheses of Lemma \ref{lem:3d-weighted}.

Define $\Phi v=u_{\mathrm{free}}+\cN_{\mathrm{3D}}v$.
Choose $0<R_1<R_0$ such that the supports of $f,g$ are contained in $B_{R_1}$.
By finite propagation, $u_{\mathrm{free}}$ is supported in $\cC_{R_1}$. If $v$ is supported in $\cC_{R_1}$, then so are its nonlinear source and $\Phi v$.
This support condition is preserved under uniform limits and defines a closed subspace of $\cX_{\mathrm{3D},k}$.
Continue to use $R=R_0+2$ in the weight and norm. In this closed subspace take the closed ball of radius $2C_0\varepsilon$.
Choose $C$ to control both estimates of the lemma and take $\varepsilon$ small enough that $C(4C_0\varepsilon)^{p-1}\le\frac{1}{2}$. For $v,w$ in the ball,
\begin{equation*}
\begin{aligned}
 \norm{\Phi v}_{\cX_{\mathrm{3D},k}}
 &\le C_0\varepsilon+C(2C_0\varepsilon)^p\le2C_0\varepsilon,\\
 \norm{\Phi v-\Phi w}_{\cX_{\mathrm{3D},k}}
 &\le C(4C_0\varepsilon)^{p-1}\norm{v-w}_{\cX_{\mathrm{3D},k}}
 \le\frac{1}{2}\norm{v-w}_{\cX_{\mathrm{3D},k}} .
\end{aligned}
\end{equation*}
Applying the Banach fixed-point theorem yields a continuous solution $u$ satisfying the original Duhamel formula for $t\ge0$.
The inclusion $\operatorname{supp}u(t)\subset\overline B_{t+R_1}\subset\overline B_{t+R_0}$ gives \eqref{eq:3d-supp}.
The radius of the ball and \eqref{eq:3d-X} give \eqref{eq:3d-pointwise}.

\textbf{Recovery of energy regularity.}
Fix $T<\infty$. For $0\le t\le T$, the coefficient $\langle x\rangle^{-a}(1+t)^{-b}$ is bounded by $1$, and the solution is supported in $B_{T+R_0}$. Therefore
\begin{equation*}
 \norm{\la{x}^{-a}(1+t)^{-b}|u(t)|^p}_{L^2(\R^3)}
 \le |B_{T+R_0}|^{\frac{1}{2}}
     \norm{u}_{L^\infty([0,T]\times\R^3)}^p .
\end{equation*}
Thus the source lies in $L^1([0,T];L^2(\R^3))$. Applying the linear energy estimate \cite[Chapter~2, (2.29)]{TaoNDE} yields
\begin{equation*}
 u\in C([0,T];H^1(\R^3))\cap C^1([0,T];L^2(\R^3)).
\end{equation*}
The Duhamel formula gives the equation in the sense of distributions and the initial data $(\varepsilon f,\varepsilon g)$.

\textbf{Uniqueness.}
Let $v,w$ be two continuous energy solutions with the same initial data on a common finite interval $[0,T]$.
Write $e=v-w$ and let
\begin{equation*}
 F=\la{x}^{-a}(1+t)^{-b}(|v|^p-|w|^p).
\end{equation*}
If $1<p\le3$, then $2<2p\le6$. By $H^1(\R^3)\hookrightarrow L^{2p}(\R^3)$,
both sources belong to $L^1([0,T];L^2(\R^3))$. Moreover, Hölder's inequality with
$\frac{1}{2}=\frac{p-1}{2p}+\frac{1}{2p}$ gives
\begin{equation*}
 \norm{F(t)}_{L^2(\R^3)}
 \le p\bigl(\norm{v(t)}_{L^{2p}(\R^3)}+\norm{w(t)}_{L^{2p}(\R^3)}\bigr)^{p-1}
      \norm{e(t)}_{L^{2p}(\R^3)}
 \le C_T\norm{e(t)}_{H^1(\R^3)} .
\end{equation*}
This argument applies without a finite propagation assumption on the two solutions and includes the endpoint $p=3$.
If $p>3$, the stated uniqueness class gives $v,w\in L^\infty([0,T]\times\R^3)$.
The pointwise difference inequality gives, for almost every $t$,
\begin{equation*}
 \norm{F(t)}_{L^2(\R^3)}
 \le p\bigl(\norm{v}_{L^\infty([0,T]\times\R^3)}+\norm{w}_{L^\infty([0,T]\times\R^3)}\bigr)^{p-1}
       \norm{e(t)}_{L^2(\R^3)} .
\end{equation*}
In this case the two sources also belong to $L^1([0,T];L^2(\R^3))$, because
$\norm{|v(t)|^p}_{L^2(\R^3)}\le\norm{v}_{L^\infty([0,T]\times\R^3)}^{p-1}
\norm{v(t)}_{L^2(\R^3)}$, and the same bound holds for $w$.
In both cases, $e-\cT F$ solves the homogeneous equation in the continuous energy class with zero initial data. Linear uniqueness gives $e=\cT F$.
Applying the inhomogeneous energy estimate with zero data gives, for $0\le t\le T$,
\begin{equation*}
 \norm{e(t)}_{H^1(\R^3)}+\norm{\partial_te(t)}_{L^2(\R^3)}
 \le C_T\int_0^t\norm{F(\tau)}_{L^2(\R^3)}\dd\tau
 \le C_T\int_0^t\norm{e(\tau)}_{H^1(\R^3)}\dd\tau .
\end{equation*}
Applying Gronwall's inequality yields $e=0$. Since $T$ was arbitrary, uniqueness follows.
\end{proof}

\subsection{Low exponents \texorpdfstring{$1<p<p_{\mathrm{low}}$}{1 < p < p\_low}}\label{subsec:low-fix}
Let $d\ge4$, $1<p<p_{\mathrm{low}}$, and $\Gamma_{d,S}(p)<0$. Set $q=p+1$ and choose $k,h$ by \eqref{eq:sph-k} and \eqref{eq:sph-h}. Lemma \ref{lem:sph-params} gives $h>-1$ and $kp>1$, while \eqref{eq:sph-k} gives $\frac{1}{p}<k<1$. Since $p<\frac{d}{d-2}$, the exponent $\mu$ in the spherical harmonic propagation estimate satisfies $\mu<\frac{1}{2}$.

\textbf{(1) Closed ball and contraction in the zeroth-order norm.} By Lemma \ref{lem:free-decay}, the free wave and its first rotational derivatives satisfy the same pointwise decay estimate. Combining the estimate with $r\le t+R_0$, $k<1<\sigma$, and $t-r+R\ge2$ gives
\begin{equation*}
 W(t,r)\|u_{\mathrm{free}}(t,r\,\cdot)\|_{W^{1,q}}
 \le C\varepsilon\Big(\frac{r}{t+R}\Big)^{\sigma-1}
       \frac{t+r+R}{t+R}(t-r+R)^{k-\sigma}
 \le C_0\varepsilon .
\end{equation*}
Set $M=2C_0\varepsilon$. Use the weighted first-order angular norm \eqref{eq:space-W} to define the ball, and the zeroth-order norm to define the metric $d(v,w)=\|v-w\|_{\cW^{(0)}_{q,k}}$. Specifically, take
\begin{equation*}
\cB\big(M\big)=\big\{v:\ \|v\|_{\cW_{q,k}}\le M,\ v\ \text{real-valued},\ \supp v(t)\subset\overline B_{t+R_0}\big\}.
\end{equation*}
Choose $0<R_1<R_0$ with the data supported in $B_{R_1}$ and restrict the ball to functions vanishing almost everywhere on $|x|>t+R_1$. Continue to denote the ball with this support constraint by $\cB(M)$. Set $\Phi v=u_{\mathrm{free}}+\cN_{\mathrm{sph}}v$, with $\cN_{\mathrm{sph}}$ defined by \eqref{eq:sph-T}. By finite propagation, $\Phi v$ preserves the support constraint. Proposition \ref{prop:sph-contraction} gives
\begin{equation*}
\|\Phi v\|_{\cW_{q,k}}\le C_0\varepsilon+CM^p,\quad
\|\Phi v-\Phi w\|_{\cW^{(0)}_{q,k}}\le CM^{p-1}\|v-w\|_{\cW^{(0)}_{q,k}},\quad v,w\in\cB(M).
\end{equation*}
Choose $\varepsilon$ so that $C(2C_0\varepsilon)^{p-1}\le\frac{1}{2}$ and $C(2C_0\varepsilon)^p\le C_0\varepsilon$. The bound for the iterates shows that $\Phi$ maps the ball into itself, and the difference estimate makes the map a contraction in $d$. Remark \ref{rmk:low-nonlipschitz} explains why the first-order difference estimate of the same form fails.

\textbf{(2) Completeness and the fixed point.} Let $(v_n)$ be Cauchy in $(\cB(M),d)$. Completeness of the zeroth-order space gives strong convergence of $Wv_n$ in $L^\infty_{t,r}L^q_\omega$. The uniform first-order bound also gives a weak-* convergent subsequence in $L^\infty_{t,r}W^{1,q}_\omega$.
The predual for weak-* convergence is $L^1_{t,r}((W^{1,q}_\omega)^*)$. It is separable, which permits extraction of a subsequence. By $W^{1,q}_\omega\hookrightarrow L^q_\omega$, the limits coincide as distributions and are denoted by $Wv$. Along the subsequence,
\begin{equation*}
Wv_{n}\rightharpoonup^*Wv\quad\text{in }L^\infty_{t,r}W^{1,q}_\omega ,
\quad W(v_n-v)\to0\quad\text{in }L^\infty_{t,r}L^q_\omega .
\end{equation*}
Weak-* lower semicontinuity gives $\|v\|_{\cW_{q,k}}\le M$. Strong convergence in the zeroth-order norm preserves real-valuedness and vanishing almost everywhere outside the closed cone. Hence $v\in\cB(M)$ and the full sequence converges to $v$ in $d$. The Banach fixed-point theorem yields a unique fixed point $v=\Phi v$ in the ball. By the first-order norm bound,
\begin{equation}\label{eq:low-decay}
\|v(t,r\,\cdot)\|_{W^{1,q}(\mathbb S^{d-1})}\le\frac{2C_0\varepsilon\,r^{1-\sigma}}{(t+r+R)(t-r+R)^k},\quad 0<r\le t+R_0 .
\end{equation}

\begin{remark}[Limitation of first-order difference estimates]\label{rmk:low-nonlipschitz}
For $1<p<2$, even on a fixed ball in $W^{1,q}(\mathbb S^{d-1})$, there is no uniform estimate of the form
\begin{equation*}
\||v|^p-|w|^p\|_{W^{1,q'}}\le C_M\|v-w\|_{W^{1,q}},
\quad \|v\|_{W^{1,q}}+\|w\|_{W^{1,q}}\le M .
\end{equation*}
Take a spherical coordinate chart and a smooth cutoff $\chi$ equal to $1$ on a closed rectangle inside the chart. For positive integers $L$, set
\begin{equation*}
 w_L=L^{-1}\chi\sin(Lx_1),\quad
 v_L=w_L+3L^{-1}\chi .
\end{equation*}
The $W^{1,q}$ norms of both families are uniformly bounded, and the $W^{1,q}$ norm of their difference is $3L^{-1}\|\chi\|_{W^{1,q}}$. On the rectangle, differentiate the difference of the nonlinearities in $x_1$ and write $z=\sin(Lx_1)$ to obtain
\begin{equation*}
 pL^{1-p}\big[(3+z)^{p-1}-|z|^{p-1}\operatorname{sgn}z\big]\cos(Lx_1).
\end{equation*}
On the periodic subset where $|z|\le\frac{1}{2}$, the expression in square brackets is at least $(\frac{5}{2})^{p-1}-(\frac{1}{2})^{p-1}>0$, and $|\cos(Lx_1)|\ge\frac{\sqrt3}{2}$. This subset has measure uniformly bounded below within the fixed rectangle, where coordinate and spherical measures are comparable. Thus the left-hand side is at least $cL^{1-p}$, and the ratio of the two sides is bounded below by $cL^{2-p}\to\infty$, since $p<2$. Multiplying both families by the same small constant places them in any prescribed small ball centered at zero.
\end{remark}

\textbf{(3) Identification with the energy solution given by the Duhamel formula.} We show that the source of the fixed point lies in the class needed for the linear energy estimate on finite time intervals. We then compare the two propagation formulas mode by mode.
Fix $0<T<\infty$. In the cone $0<r\le t+R_0$, we have $t+r+R\ge R$ and $t-r+R\ge R-R_0=2$. By Lemma \ref{lem:sphere-interp} and \eqref{eq:low-decay}, for almost every $t\in[0,T]$,
\begin{equation}\label{eq:low-L2p}
\begin{aligned}
 \norm{v(t)}_{L^{2p}_x}^{2p}
 &=\int_0^{t+R_0}r^{d-1}\norm{v(t,r\,\cdot)}_{L^{2p}(\mathbb S^{d-1})}^{2p}\dd r\\
 &\le C M^{2p}\int_0^{t+R_0}
 \frac{r^{d-1-p(d-3)}}{(t+r+R)^{2p}(t-r+R)^{2pk}}\dd r
 \le C M^{2p}\int_0^{T+R_0}r^{d-1-p(d-3)}\dd r .
\end{aligned}
\end{equation}
Since $d\ge4$ and $p<\frac{d+1}{d-1}<\frac{d}{d-3}$, the radial integral converges at the origin, and
\begin{equation}\label{eq:low-integrability}
 \int_0^{T+R_0}r^{d-1-p(d-3)}\dd r
 =\frac{(T+R_0)^{d-p(d-3)}}{d-p(d-3)}<\infty .
\end{equation}
Set $F(t,x)=\la{x}^{-a}(1+t)^{-b}|v(t,x)|^p$. Since both weights are bounded by $1$, combining \eqref{eq:low-L2p} and \eqref{eq:low-integrability} yields
\begin{equation}\label{eq:low-source}
 \norm{F}_{L^1([0,T];L^2_x)}
 \le\int_0^T\norm{v(t)}_{L^{2p}_x}^p\dd t
 \le T\operatorname*{ess\,sup}_{0\le t\le T}\norm{v(t)}_{L^{2p}_x}^p
 \le C_T M^p .
\end{equation}

It follows from \eqref{eq:low-source} that $F\in L^1([0,T];L^2(\R^d))$. Thus $U=u_{\mathrm{free}}+\cT F$ has the prescribed initial data and energy regularity by \eqref{eq:first-derivative-energy-est} and the continuity argument following it.

We show that $v=U$. Fix a real spherical harmonic $Y_{\ell,j}$. For real-valued $\psi\in C_0^\infty((0,\infty))$, set $\phi(r\omega)=\psi(r)Y_{\ell,j}(\omega)$. To interchange the radial variables in the kernel, use \eqref{eq:radial-legendre-kernel} and $2\sigma=d-1$ to obtain, for $\nu=\ell+\sigma-1$,
\begin{equation*}
 r^{d-1}K_\nu(t-\tau;r,\rho)=\rho^{d-1}K_\nu(t-\tau;\rho,r).
\end{equation*}
By \eqref{eq:sh-expansion}, $|F_{\ell,j}(\tau,\rho)|\le C_{\ell,j}\norm{F(\tau,\rho\,\cdot)}_{L^{q'}_\omega}$. Applying \eqref{eq:legendre-lp-gain} to $Y_{\ell,j}$ and using \eqref{eq:sph-source} and \eqref{eq:sph-target} yield, for almost every $(t,r)$ in the cone,
\begin{equation*}
 \int_0^t\!\int_0^{\tau+R_0}
 |K_\nu(t-\tau;r,\rho)F_{\ell,j}(\tau,\rho)|\dd\rho\dd\tau
 \le \frac{C_{\ell,j}M^p}{W(t,r)} .
\end{equation*}
On the support of the source, $\rho\le\tau+R_0$. Thus if $r>t+R_0$, then $\mathbf{x}>1$ and the kernel vanishes. Since $\psi$ is supported away from $r=0$, Fubini's theorem applies after multiplication by $r^{d-1}|\psi(r)|$. Taking this mode in \eqref{eq:sph-T}, interchanging the integrals, and using the symmetry above yields
\begin{equation*}
 \inner{v(t)-u_{\mathrm{free}}(t)}{\phi}
 =\int_0^t\!\int_0^{\tau+R_0} F_{\ell,j}(\tau,\rho)\,\rho^{d-1}
       \bigg(\int_0^\infty K_\nu(t-\tau;\rho,r)\psi(r)\dd r\bigg)\dd\rho\dd\tau .
\end{equation*}
The initial-velocity kernel formula \cite[(2.3)]{Dreher2007} identifies the expression in brackets with the coefficient of this mode in $\cL_d(t-\tau)\phi$. Self-adjointness of $\cL_d(t-\tau)$ on $L^2_x$ yields
\begin{equation*}
 \inner{v(t)-u_{\mathrm{free}}(t)}{\phi}
 =\int_0^t\inner{F(\tau)}{\cL_d(t-\tau)\phi}\dd\tau
 =\inner{U(t)-u_{\mathrm{free}}(t)}{\phi}.
\end{equation*}
By \eqref{eq:low-L2p}, $2p>2$, and finite propagation, $v(t)\in L^2_x$ for almost every $t$. Finite linear combinations of the above test functions are dense in $L^2_x$. Taking a countable dense family gives $v(t)=U(t)$ in $L^2_x$ for almost every $t$.

Thus $U$ is the continuous energy representative of the spherical harmonic fixed point. Since $F=\la{x}^{-a}(1+t)^{-b}|U|^p$ almost everywhere, $U$ satisfies the Duhamel formula for the problem and attains the original data.

\textbf{(4) Uniqueness.}
Fix any finite $T>0$ and let $u,w$ be continuous energy solutions on $[0,T]$ with the same initial data. No support condition is imposed on these solutions. Set $e=u-w$. Since $p<p_{\mathrm{low}}<\frac{d}{d-2}$, the embedding $H^1(\R^d)\hookrightarrow L^{2p}(\R^d)$ gives both sources in $L^1([0,T];L^2(\R^d))$. Subtracting the zero-data Duhamel term of the source difference from $e$ leaves a homogeneous energy solution with zero data, which vanishes by linear uniqueness. The energy estimate and pointwise difference inequality applied to the Duhamel representation of $e$ give
\begin{equation*}
\|e(t)\|_{H^1}\le C\int_0^t\big(\|u\|_{L^{2p}}+\|w\|_{L^{2p}}\big)^{p-1}\|e\|_{L^{2p}}\dd s
\le C\int_0^t\|e(s)\|_{H^1}\dd s ,
\end{equation*}
The second inequality follows from the same Sobolev embedding. The constant depends on the $H^1(\R^d)$ norms of both solutions on $[0,T]$. Applying Gronwall's inequality gives $e=0$ on $[0,T]$. Since $T$ is arbitrary, this completes the proof of Theorem \ref{thm:all-dimensional-low-power}.

\subsection{Intermediate exponents \texorpdfstring{$p_{\mathrm{low}}\le p\le p_{\mathrm{conf}}$}{p\_low <= p <= p\_conf}}\label{subsec:mid-fix}
In dimensions $d\ge4$, we first characterize the exponent conditions for propagation on hyperbolic space. We then construct a global retarded distributional solution of \eqref{eq:hyp-transformed} and establish energy regularity in the original variables.

\textbf{(1) Characterization of the exponent conditions.}
The equivalence in Remark \ref{rmk:hyperbolic-kato-range} concerns only the exponents and holds for $d\ge3$.

\begin{proof}[Proof of Remark \ref{rmk:hyperbolic-kato-range}]
Write $S=a+b$ and define, for $\theta\in[0,\theta_*(p)]$,
\begin{equation*}
\begin{gathered}
q=\frac{p+1}{1-\theta},\quad
\mu(\theta)=(d-1)\Big(\frac{1}{2}-\frac{1}{q}\Big),\quad
\kappa(\theta)=\begin{cases}0,&\theta=0,\\[2pt] \min\limits\{a,d\theta\},&\theta>0,\end{cases}\\
A(\theta)=2-b-\kappa(\theta)-(p-1)\Big(\frac{d-1}{2}+\mu(\theta)\Big).
\end{gathered}
\end{equation*}
For the algebraic comparison we extend $A$ to all $\theta\ge0$ by the formula $A(\theta)=2-b-\min\limits(a,d\theta)-(p-1)\frac{(d-1)(p+\theta)}{p+1}$. In the propagation estimates, $q$ is chosen within its admissible range. Thus (ii) is equivalent to the existence of $\theta\in[0,\theta_*(p)]$ such that $A(\theta)<0$ and, if $\theta>0$, also $\theta<\frac{S}{d-1}$.

\textbf{(a) Strict monotonicity of $A$.}
Substituting $\mu(\theta)=(d-1)\Big(\frac{1}{2}-\frac{1}{p+1}+\frac{\theta}{p+1}\Big)$ gives
\begin{equation*}
A'(\theta)=-\kappa'(\theta)-\frac{(p-1)(d-1)}{p+1}<0,
\end{equation*}
On each affine piece, $\kappa'(\theta)\in\{0,d\}$. Since $p>1$, both slopes are negative. Continuity at the junction gives strict decrease of $\theta\mapsto A(\theta)$ on $[0,\infty)$. In particular, for any admissible $\theta\le\frac{S}{d-1}$,
\begin{equation}\label{eq:kato-compare}
A\Big(\frac{S}{d-1}\Big)\le A(\theta).
\end{equation}

\textbf{(b) Endpoint identity.}
At $\theta=\frac{S}{d-1}$ with $S>0$, one has $d\theta=\frac{dS}{d-1}>S\ge a$, so $\kappa=a$ and $b=S-a$. If $S=0$, then $a=b=0$ and $\kappa(0)=0$ by definition. In both cases,
\begin{equation}\label{eq:kato-endpoint}
(p+1)\,A\Big(\frac{S}{d-1}\Big)
=(p+1)(2-S)-(p+1)(p-1)(d-1)+(p-1)(d-1-S)
=\Gamma_{d,S}(p).
\end{equation}
Thus at the integrability boundary for the coefficient, the time exponent is determined by $\Gamma_{d,S}(p)$.

\textbf{(c) (ii)$\Rightarrow$(i).}
Assume (ii). If $\theta=0$, one has $0\le\frac{S}{d-1}$. If $\theta>0$, then $\theta<\frac{S}{d-1}$. In either case $\theta\le\frac{S}{d-1}$, so combining \eqref{eq:kato-compare} and \eqref{eq:kato-endpoint} yields
\begin{equation}\label{eq:kato-necessity}
\frac{\Gamma_{d,S}(p)}{p+1}=A\Big(\frac{S}{d-1}\Big)\le A(\theta)<0 .
\end{equation}
Hence $\Gamma_{d,S}(p)<0$.

\textbf{(d) The implication (i)$\Rightarrow$(ii).}
Assume $\Gamma_{d,S}(p)<0$.

\emph{Case 1. $S<(d-1)\theta_*(p)$.}
By \eqref{eq:kato-endpoint}, $A(\frac{S}{d-1})=\frac{\Gamma_{d,S}(p)}{p+1}<0$. If $S=0$, take $\theta=0$ in (ii). If $S>0$, continuity allows us to choose $\theta$ sufficiently close to $\frac{S}{d-1}$ so that $0<\theta<\frac{S}{d-1}<\theta_*(p)$ and $A(\theta)<0$. Thus (ii) holds.

\emph{Case 2. $S\ge(d-1)\theta_*(p)$.}
First bound $A$ at $\theta=\theta_*(p)$. There $\mu(\theta_*)=\frac{d-1}{d+1}$, and since $S\ge(d-1)\theta_*(p)$,
\begin{equation}\label{eq:kato-case2}
b+\kappa(\theta_*)=b+\min\limits\{a,d\theta_*\}=\min\limits\{S,\;b+d\theta_*\}\ge(d-1)\theta_* ,
\end{equation}
Thus
\begin{equation}\label{eq:kato-B}
A(\theta_*)\le 2-(d-1)\theta_*-\frac{(p-1)(d-1)(d+3)}{2(d+1)}
=3-d+\frac{(d-1)(d+1-2p)}{d+1}=:B(p).
\end{equation}
Since $B(p_{\mathrm{low}})=0$, $B(p_{\mathrm{conf}})=-\frac{4}{d+1}$, and $B'(p)=\frac{2(1-d)}{d+1}<0$, we have $B(p)<0$ for $p>p_{\mathrm{low}}$. At $p=p_{\mathrm{low}}$, we have $B=0$, but $\Gamma_{d,S}(p)<0$ is then equivalent to $S>(d-1)\theta_*(p)$. Since $d\theta_*>(d-1)\theta_*$, the inequality in \eqref{eq:kato-case2} is strict and still gives $A(\theta_*)<0$. If $\theta_*>0$ and $S>(d-1)\theta_*$, choose $\theta=\theta_*$. If $\theta_*>0$ and $S=(d-1)\theta_*$, continuity and $A(\theta_*)<0$ allow $0<\theta<\theta_*$ with $A(\theta)<0$. If $\theta_*=0$, use the condition at $\theta=0$ directly.

\textbf{(e) The endpoint for strong weights.}
If $S\ge(d-1)\theta_*(p)$, then \eqref{eq:kato-B} and the strictness above give (ii), and then \eqref{eq:kato-necessity} gives (i), except when $p=p_{\mathrm{low}}$ and $S=\frac{d-1}{d+1}$. At this point $\Gamma_{d,S}(p)=0$, and both conditions fail. This proves the equivalence for $d\ge3$.
\end{proof}

Fix an admissible pair $q,\theta$ from Theorem \ref{thm:hyperbolic-criterion}. If $\Gamma_{d,S}(p)<0$, the existence of such a pair follows from Remark \ref{rmk:hyperbolic-kato-range}. The exponent conditions give
\begin{equation*}
p+1\le q\le q_*=\frac{2(d+1)}{d-1}<d .
\end{equation*}

\textbf{(2) Cutoff of the free wave and the initial data.}

Choose $R_0\ge1$ so that $\supp f\cup\supp g\subset B_{R_0}$ and set $R=R_0+2$. Let $u^0$ be the free wave on the full time axis with data $(f,g)$. To write the free term using a hyperbolic Duhamel formula with zero data, choose $\chi\in C^\infty(\R)$ with $\chi=0$ for $t\le-\frac{1}{2}$ and $\chi=1$ for $t\ge0$. Set
\begin{equation*}
U^0(t,x)=\chi(t)u^0(t,x),\quad
F^0(t,x)=\chi''(t)u^0(t,x)+2\chi'(t)\partial_tu^0(t,x).
\end{equation*}
Then $\square U^0=F^0$. Finite propagation of the free wave gives $|x|\le R_0+|t|$, so the smooth source $F^0$ is supported in $-\frac{1}{2}\le t\le0$, $|x|\le R_0+\frac{1}{2}$. On this region,
\begin{equation*}
 (t+R)^2-|x|^2
 \ge\left(R_0+\frac{3}{2}\right)^2-\left(R_0+\frac{1}{2}\right)^2
 =2R_0+2>1 .
\end{equation*}
Thus $G^0(\tau,z,\omega)=e^{(\sigma+2)\tau}F^0(t,x)$ is smooth and compactly supported in $(0,\infty)\times\mathbb H^d$. The preceding bound also applies to the support of $U^0$ for $t\le0$. For $t\ge0$, the support of $U^0$ satisfies
\begin{equation*}
 (t+R)^2-|x|^2\ge(t+R_0+2)^2-(t+R_0)^2=4(t+R_0+1)>1 .
\end{equation*}
Hence the conjugated function $v^0=e^{\sigma\tau}U^0$ vanishes in a neighborhood of $\tau=0$ and satisfies
\begin{equation}\label{eq:hyperbolic-free-duhamel}
v^0(\tau)=\int_0^\tau\mathcal S_d(\tau-\eta)G^0(\eta)\dd\eta.
\end{equation}
It follows that \eqref{eq:hyperbolic-free-duhamel} represents the transform of the cutoff free wave $U^0$. The iteration uses the free term $\varepsilon v^0$.

Choose $M$ so that the time support of $G^0$ is contained in $[0,M]$. By \eqref{eq:hyperbolic-propagator},
\begin{equation}\label{eq:hyperbolic-free-norm}
\sup\limits_{\tau\ge0}(1+\tau)^{-\frac{2}{q}}e^{\mu\tau}
\|\varepsilon v^0(\tau)\|_{L^q(\mathbb H^d)}\le C_{f,g,R,q}\,\varepsilon .
\end{equation}
For $\tau\le M+1$, the local integral required is $\int_0^1 h^{-\mu}\dd h<\infty$. For $\tau>M+1$, applying
\begin{equation*}
\frac{(1+\tau-\eta)^{\frac{2}{q}}}{(\sinh(\tau-\eta))^\mu}
\le C_M(1+\tau)^{\frac{2}{q}}e^{-\mu\tau},\quad 0\le\eta\le M,
\end{equation*}
in \eqref{eq:hyperbolic-free-duhamel} gives \eqref{eq:hyperbolic-free-norm}.

The nonlinear source is kept only for $t\ge0$. By causality, in the original coordinates the part with $t<0$ coincides with the cutoff free wave $\varepsilon U^0$, which preserves the original data at $t=0$. For $t\ge0$, the free term is supported in $|x|\le t+R_0$, and the forward causal cones from this region remain within it. Hence each iterate and its local $L^q$ limit satisfy this support condition.

\textbf{(3) Global retarded distributional solution.}
In $\cX_q$ with norm \eqref{eq:space-Xq}, take the closed ball $\cB_\varepsilon=\{v:\|v\|_{\cX_q}\le2C_0\varepsilon\}$ with the support restriction and the negative-time convention from the preceding step. Define
\begin{equation}\label{eq:mid-Phi}
\Phi v=\varepsilon v^0+\cN v ,
\end{equation}
Set $C_0=C_{f,g,R,q}$. Then \eqref{eq:hyperbolic-free-norm} gives $\|\varepsilon v^0\|_{\cX_q}\le C_0\varepsilon$. For $\cN$ in \eqref{eq:hyp-N}, Proposition \ref{prop:hyp-contraction} gives
\begin{equation}\label{eq:mid-ball}
\|\Phi v\|_{\cX_q}\le C_0\varepsilon+C\|v\|_{\cX_q}^p,\quad
\|\Phi v-\Phi w\|_{\cX_q}\le C\big(\|v\|_{\cX_q}+\|w\|_{\cX_q}\big)^{p-1}\|v-w\|_{\cX_q} .
\end{equation}
Choose $\varepsilon$ so that $C(4C_0\varepsilon)^{p-1}\le\frac{1}{2}$ and $C(2C_0\varepsilon)^p\le C_0\varepsilon$. The contraction theorem gives a unique fixed point $v$ of $\Phi$ in $\cB_\varepsilon$. Returning to the original variables in $v=\Phi v$ yields a global retarded distributional solution attaining the data and having finite propagation speed. By definition of the ball,
\begin{equation*}
\operatorname*{ess\,sup}_{\tau\ge0}(1+\tau)^{-\frac{2}{q}}e^{\mu\tau}\|v(\tau)\|_{L^q(\mathbb H^d)}\le C\varepsilon .
\end{equation*}
For $\theta=0$, \eqref{eq:hyp-source-theta0} requires only the supremum bound on the coefficient. It remains to establish energy regularity of the retarded distributional solution.

\textbf{(4) Energy regularity on finite time intervals.}
\begin{proposition}[Recovery of energy regularity at and below the conformal exponent]\label{prop:first-derivative-energy}
Let $d\ge4$ and suppose that the data and exponents satisfy the assumptions of Theorem \ref{thm:hyperbolic-criterion}. Take $q$ as in that theorem. For sufficiently small $\varepsilon>0$, the retarded distributional solution constructed in the preceding step satisfies, on every finite interval $[0,T]$,
\begin{equation}\label{eq:first-derivative-local-regularity}
u\in L^q([0,T];W^{1,q}(\R^d))
\cap C([0,T];H^1(\R^d))
\cap C^1([0,T];L^2(\R^d)).
\end{equation}
If $p\le\frac{d}{d-2}$, any two continuous energy solutions with finite propagation speed and the same initial data agree on their common interval of existence. The data can be arbitrarily large. If $p>\frac{d}{d-2}$, the solution is unique in the small ball $\cB_\varepsilon=\{v:\|v\|_{\cX_q}\le2C_0\varepsilon\}$ used in the hyperbolic fixed-point construction.
\end{proposition}

\begin{proof}
Keep $R$, $q$, and $\mu$ as in the construction. To apply the linear energy estimate on each finite interval, first bound the first spatial derivatives of the iterates. The exponents satisfy
\begin{equation}\label{eq:first-derivative-q-range}
p+1\le q\le\frac{2(d+1)}{d-1}<d.
\end{equation}
Write $\sigma=\frac{d-1}{2}$. For a function $h$ in the original variables, define the hyperbolic transform of its positive-time part by
\begin{equation*}
h^\sharp(\tau,z,\omega)
=\begin{cases}
e^{\sigma\tau}h(e^\tau\cosh z-R,e^\tau\sinh z\,\omega),&e^\tau\cosh z\ge R,\\
0,&e^\tau\cosh z<R,
\end{cases}
\end{equation*}
where $\tau,z\ge0$ and $\omega\in\mathbb S^{d-1}$. The corresponding norm is
\begin{equation*}
\|h\|_X=\operatorname*{ess\,sup}_{\tau\ge0}
(1+\tau)^{-\frac{2}{q}}e^{\mu\tau}\|h^\sharp(\tau)\|_{L^q(\mathbb H^d)}.
\end{equation*}
Suppose $h$ is supported in $t\ge0$, $|x|\le t+R_0$. On the portion of the cone with $0\le t\le T$, we have $0\le\tau\le\log(T+R)$. Using the volume element from \eqref{eq:hd-box} and $h=e^{-\sigma\tau}h^\sharp$ gives
\begin{equation*}
\begin{aligned}
\norm{h}_{L^q([0,T]\times\R^d)}^q
&\le \int_0^{\log(T+R)} e^{(d+1-\sigma q)\tau}
        \norm{h^\sharp(\tau)}_{L^q(\mathbb H^d)}^q\dd\tau\\
&\le \norm{h}_X^q\int_0^{\log(T+R)}
       (1+\tau)^2 e^{(d+1-\sigma q-\mu q)\tau}\dd\tau
 \le C_T\norm{h}_X^q .
\end{aligned}
\end{equation*}

Set $\frac{1}{m}=\theta$, with $m=\infty$ for $\theta=0$. Since $\frac{1}{q'}=\frac{1}{m}+\frac{p-1}{q}+\frac{1}{q}$, the Hölder estimate in \eqref{eq:hyp-source} applies to $B|v|^{p-1}w$.
Since the product has total degree $p$, the transformed coefficient still satisfies \eqref{eq:hyperbolic-general-coefficient}. For any bounded measurable $B$, the same time integral as in \eqref{eq:hyp-N-bound} yields
\begin{equation}\label{eq:first-derivative-product-bound}
\big\|\cT\big[\langle x\rangle^{-a}(1+t)^{-b}B|v|^{p-1}w\big]\big\|_X
\le C\|B\|_{L^\infty_{t,x}}\|v\|_X^{p-1}\|w\|_X.
\end{equation}

For the iteration \eqref{eq:first-derivative-iteration} in the original variables, \eqref{eq:mid-ball} and the definition of the ball give $u_n\to u$ in $X$ and $\sup\limits_n\|u_n\|_X\le 2C_0\varepsilon$. For each $1\le j\le d$, $\partial_j u^0$ is also a free wave with smooth compactly supported data, so the free-wave estimate above gives $\|\partial_j u^0\|_X<\infty$.

Spatial derivatives commute with $\cL_d(h)$, and
\begin{equation*}
\partial_j\langle x\rangle^{-a}
=\frac{-ax_j}{\langle x\rangle^2}\langle x\rangle^{-a},\quad
\bigg|\frac{ax_j}{\langle x\rangle^2}\bigg|\le a.
\end{equation*}
Since $p>1$, the distributional chain rule gives $\partial_j|u_n|^p=p|u_n|^{p-1}\operatorname{sgn}(u_n)\partial_j u_n$. To justify this identity, first truncate the nonlinearity so that it has bounded derivative, then remove the truncation in $L^{\frac{q}{p}}_{\mathrm{loc}}$ using $u_n,\partial_j u_n\in L^q_{\mathrm{loc}}$ and $q>p$.

Differentiating \eqref{eq:first-derivative-iteration} in space and applying \eqref{eq:first-derivative-product-bound} yield
\begin{equation}\label{eq:first-derivative-iteration-bound}
\|\partial_j u_{n+1}\|_X
\le C_j\varepsilon+C\|u_n\|_X^{p-1}\|\partial_j u_n\|_X+C\|u_n\|_X^p.
\end{equation}
This argument starts with the smooth $u_0$ and gives first weak derivatives of the next iterate at each step. Further decrease $\varepsilon$ so that $C(2C_0\varepsilon)^{p-1}\le\frac{1}{2}$. Then \eqref{eq:first-derivative-iteration-bound} gives
\begin{equation*}
\sup\limits_n\sum_{j=1}^d\|\partial_j u_n\|_X\le C_1\varepsilon.
\end{equation*}
Fix $T<\infty$. The preceding bound and $q>1$ give a weakly convergent subsequence of each $\partial_j u_n$ in $L^q$ on the finite cone segment. Since $u_n\to u$ in $L^q$ there, the weak limit is $\partial_j u$ in the sense of distributions. Therefore
\begin{equation}\label{eq:first-derivative-sobolev-input}
u\in L^q([0,T];W^{1,q}(\R^d)).
\end{equation}

Since $p\ge p_{\mathrm{low}}$, \eqref{eq:first-derivative-q-range} gives $p+1\le q\le2p_{\mathrm{low}}\le2p$. Also, $(d-1)(p-1)\le4$ and $2p(p+1)-(p+3)=(p-1)(2p+3)>0$ give
\begin{equation*}
 d(p-1)\le p+3<2p(p+1),\quad
 \frac{1}{q}-\frac{1}{2p}\le\frac{p-1}{2p(p+1)}<\frac{1}{d} .
\end{equation*}
Hence $q\le2p<\frac{dq}{d-q}$. If $q<2p$, use the Sobolev embedding and interpolation. If $q=2p$, use the $L^q_x$ norm directly. By \eqref{eq:first-derivative-sobolev-input},
\begin{equation*}
 \norm{u}_{L^q([0,T];L^{2p}_x)}
 \le C\norm{u}_{L^q([0,T];W^{1,q}(\R^d))}<\infty .
\end{equation*}
Since $q>p$ and both weights are bounded by $1$, Hölder's inequality gives
\begin{equation}\label{eq:first-derivative-source-energy}
\|\langle x\rangle^{-a}(1+t)^{-b}|u|^p\|_{L^1([0,T];L^2_x)}
\le T^{1-\frac{p}{q}}\|u\|_{L^q([0,T];L^{2p}_x)}^p<\infty.
\end{equation}
Set $F(t,x)=\la{x}^{-a}(1+t)^{-b}|u(t,x)|^p$ and let $U=u_{\mathrm{free}}+\cT F$. Returning to the original variables in the fixed-point identity \eqref{eq:mid-Phi} gives the same retarded Duhamel formula, so $u=U$ as distributions. We can therefore apply energy estimates to $U$ on finite intervals.

By \eqref{eq:first-derivative-source-energy}, the energy estimate \eqref{eq:first-derivative-energy-est} and its continuity conclusion apply to $U$. Combining $u=U$ with \eqref{eq:first-derivative-sobolev-input} gives \eqref{eq:first-derivative-local-regularity}.

For $p\le\frac{d}{d-2}$, let $u,w$ be continuous energy solutions with finite propagation speed and the same data, and set $e=u-w$. By $2\le2p\le\frac{2d}{d-2}$ and $H^1(\R^d)\hookrightarrow L^{2p}(\R^d)$, both sources belong to $L^1([0,T];L^2_x)$.

The difference $e$ satisfies the zero-data Duhamel formula. For $0\le t\le T$, use $\|\cL_d(h)\|_{L^2_x\to L^2_x}\le h$, the homogeneous energy estimate, the pointwise real-power difference estimate, and Hölder's inequality to obtain
\begin{equation}\label{eq:energy-uniqueness}
\begin{aligned}
 \norm{e(t)}_{H^1}
 &\le C_T\int_0^t\norm{|u(s)|^p-|w(s)|^p}_{L^2_x}\dd s\\
 &\le C_T\int_0^t
 \big(\norm{u(s)}_{L^{2p}_x}+\norm{w(s)}_{L^{2p}_x}\big)^{p-1}
 \norm{e(s)}_{L^{2p}_x}\dd s\\
 &\le C_T\bigg(\sup\limits_{0\le s\le T}
 \big(\norm{u(s)}_{H^1}+\norm{w(s)}_{H^1}\big)\bigg)^{p-1}
 \int_0^t\norm{e(s)}_{H^1}\dd s .
\end{aligned}
\end{equation}
By energy continuity, the supremum in \eqref{eq:energy-uniqueness} is finite. Gronwall's inequality then gives $u=w$ on $[0,T]$.

If $p>\frac{d}{d-2}$, let two solutions with the same data have hyperbolic transforms $v_u,v_w$ in $\cB_\varepsilon$. The free term in their fixed-point identities \eqref{eq:mid-Phi} is the same, so the difference estimate \eqref{eq:hyp-N-bound} gives
\begin{equation}\label{eq:energy-uniqueness-ball}
 \norm{v_u-v_w}_{\cX_q}
 \le C(4C_0\varepsilon)^{p-1}\norm{v_u-v_w}_{\cX_q}
 \le \frac{1}{2}\norm{v_u-v_w}_{\cX_q}.
\end{equation}
It follows from \eqref{eq:energy-uniqueness-ball} that $v_u=v_w$. The change back to the original variables establishes uniqueness in the stated ball. This completes the proof of energy regularity and uniqueness in Theorem \ref{thm:hyperbolic-criterion}.
\end{proof}

\subsection{Global existence at and below the conformal exponent}\label{subsec:subconformal-assembly}
\begin{corollary}[Global existence at and below the conformal exponent]\label{cor:all-dimensional-subconformal}
Let $d\ge3$, $a,b\ge0$, $S=a+b$, and $1<p\le p_{\mathrm{conf}}=\frac{d+3}{d-1}$. For the original class of initial data,
\begin{equation*}
\begin{gathered}
S<2,\quad p>p_c(d,S)\ \Longrightarrow\ \text{global energy solutions with finite propagation for general small data},\\
S\ge2\ \Longrightarrow\ \text{the same conclusion holds for every }p\in(1,p_{\mathrm{conf}}].
\end{gathered}
\end{equation*}
Uniqueness holds in the solution classes specified in the respective existence theorems.
\end{corollary}

\begin{proof}
The three-dimensional conclusion follows from Theorem \ref{thm:3d-global}. Now let $d\ge4$. If $1<p<p_{\mathrm{low}}$, apply Theorem \ref{thm:all-dimensional-low-power}. If $p_{\mathrm{low}}\le p\le p_{\mathrm{conf}}$, use Remark \ref{rmk:hyperbolic-kato-range} to verify the exponent conditions and then apply Theorem \ref{thm:hyperbolic-criterion}. As discussed after \eqref{eq:pc}, for $S<2$ the condition $p>p_c(d,S)$ is equivalent to $\Gamma_{d,S}(p)<0$. For $S\ge2$, every $p>1$ satisfies $\Gamma_{d,S}(p)<0$.

At the boundary between the two constructions,
\begin{equation*}
 \Gamma_{d,S}(p_{\mathrm{low}})
   =2-\frac{2(d+1)S}{d-1},\quad
 \Gamma_{d,S}(p_{\mathrm{conf}})\le\Gamma_{d,0}(p_{\mathrm{conf}})=-\frac{8}{d-1}.
\end{equation*}
Thus $p_c(d,S)<p_{\mathrm{conf}}$. The existence range extends below $p_{\mathrm{low}}$ precisely when $S>\frac{d-1}{d+1}$. When $S=\frac{d-1}{d+1}$, we have $p_c(d,S)=p_{\mathrm{low}}$, and existence holds for exponents strictly above that point.
\end{proof}

\subsection{The superconformal range}\label{subsec:super-fix}

\begin{proof}[Proof of Theorem \ref{thm:super-global}]
Let $d\ge4$ and $p>p_{\mathrm{conf}}$, and assume $p\le p_d$ if $d\ge11$. Since $(d-1)p>d+3$ and $S\ge0$,
\begin{equation*}
\Gamma_{d,S}(p)=p\big(d+1-2S-(d-1)p\big)+2<2-(2+2S)p<0 .
\end{equation*}
The three cases of Theorem \ref{thm:super-global} follow from the corresponding estimates below.
\begin{enumerate}[label=\textup{(\roman*)}]
\item \textbf{Integer-order space-time estimate.} If $p_{\mathrm{conf}}<p\le p_d$, then $1\ge\frac{d-1}{2}-\frac{2}{p-1}$. Hence \eqref{eq:integer-spacetime-range} holds with $k=1$, and Theorem \ref{thm:integer-spacetime-global} applies, including at $p=p_d$.
\item \textbf{Homogeneous Besov criterion.} If $4\le d\le9$ and $p>p_d$, or $d=10$ and $p_d<p<2$, the condition \eqref{eq:besov-weighted-piecewise-range} holds, so Theorem \ref{thm:besov-weighted-global} applies. In dimension ten this criterion gives $\frac{11}{7}<p<2$ or $p>3$ and does not cover $2\le p\le3$.
\item \textbf{Localized real-power criterion.} In dimension ten, $p_d=\frac{11}{7}<2$. For $p\ge2$, \eqref{eq:localized-power-dimension-range} ensures that Theorem \ref{thm:localized-power-global} applies. We therefore use the localized real-power criterion for all $p\ge2$, including both endpoints $p=2,3$ and the intermediate exponents not covered by the homogeneous Besov criterion.
\end{enumerate}

These estimates cover the superconformal exponents in the theorem. Each gives finite propagation, \eqref{eq:main-reg}, and the bound and uniqueness assertion in the corresponding part of Theorem \ref{thm:super-global}.
\end{proof}

\subsection{Proof of the main theorem}\label{subsec:assembly}

\begin{proof}[Proof of Theorem \ref{thm:paper-critical}]
Assume $\Gamma_{d,S}(p)<0$. For $1<p\le p_{\mathrm{conf}}$, Corollary \ref{cor:all-dimensional-subconformal} yields a small-data global energy solution with finite propagation speed for every $d\ge3$. For $p>p_{\mathrm{conf}}$, apply Theorem \ref{thm:3d-global} when $d=3$ and Theorem \ref{thm:super-global} when $d\ge4$. In the latter case, if $d\ge11$, the hypothesis $p\le p_d$ puts the exponent in the range of the first-order space-time estimate. Each result yields \eqref{eq:main-reg}.

By \eqref{eq:gamma} and \eqref{eq:pc}, for $p>1$ the inequality $\Gamma_{d,S}(p)<0$ is equivalent to $p>p_c(d,S)$, and for $S\ge2$ we have $p_c(d,S)\le1$. If $S<2$, the blow-up conclusions for nonnegative data in the subcritical range and at the critical endpoint follow from \cite[Theorem~1.1, Case~1, and Theorem~1.2(i), respectively]{ZhouLiChen2027}. To check the hypotheses of the cited results, note that $\eta=d+\frac{a}{p-1}>0$. Set $z=\frac{d+3-2S}{d-1}$. Since $S<2$, $z>1$, and
\begin{equation*}
 \Gamma_{d,S}(z)=2-2z<0,\quad
 p\le p_c(d,S)<z .
\end{equation*}
Consequently, the exponents in the cited theorems satisfy
\begin{equation*}
 \alpha_0=(d-1)\Big(1-\frac{p}{2}\Big)-S+2
 >(d-1)\Big(1-\frac{z}{2}\Big)-S+2
 =\frac{d-1}{2}\ge1 .
\end{equation*}
The nonnegativity of the data, the nonvanishing of the initial velocity, and finite propagation are among the hypotheses of the theorem. The cited blow-up results therefore apply.
\end{proof}

\addvspace{0.2truecm}
\textbf{\textcolor{blue}{Conflict of interest}}\par\nopagebreak
\vspace{0.2truecm}
\textbf{On behalf of all authors, the corresponding author states that there is no conflict of interest.}\par

\addvspace{0.2truecm}
\textbf{\textcolor{blue}{Data availability}}\par\nopagebreak
\vspace{0.2truecm}
\textbf{Data sharing is not applicable to this article as no new data were created.}\par

\addvspace{0.2truecm}
\textbf{\textcolor{blue}{Declaration on the use of AI tools}}\par\nopagebreak
\vspace{0.2truecm}
\textbf{In preparing this manuscript, the authors used ChatGPT and OpenAI Codex to edit the language, format the manuscript, check its conformity with the journal template, and assist in checking mathematical expressions, derivations, and the consistency of proofs. The authors reviewed the suggestions, verified the mathematical arguments, and revised the manuscript as needed. They take full responsibility for the content of the article.}\par

\end{document}